\documentclass[11pt]{amsart}

\usepackage[letterpaper,top=3.5cm,bottom=3.5cm,left=3.5cm,right=3.5cm]{geometry}
\usepackage{amsmath,amssymb,amsthm,mathtools}
\usepackage{microtype}
\usepackage[foot]{amsaddr}
\usepackage{algorithm}
\usepackage{algpseudocode}
\usepackage{bm}
\usepackage{enumitem}
\usepackage{booktabs}
\usepackage{needspace}
\usepackage{graphicx}
\usepackage{subcaption}
\usepackage{placeins}
\usepackage{amsfonts}
\usepackage{mathrsfs}
\usepackage{xcolor}
\usepackage[colorlinks=true,linkcolor=black,citecolor=blue,urlcolor=black]{hyperref}
\usepackage{comment}
\usepackage[nameinlink,capitalize]{cleveref}
\usepackage[numbers,sort&compress]{natbib}
\usepackage{wrapfig}
\usepackage{pgfplots}
\usepgfplotslibrary{groupplots,fillbetween}
\usetikzlibrary{arrows.meta}
\pgfplotsset{compat=1.18}
\definecolor{gviblue}{HTML}{2166AC}
\definecolor{gvired}{HTML}{C04A35}
\definecolor{gvigreen}{HTML}{28856A}
\definecolor{gvipurple}{HTML}{8051A7}

\makeatletter
\providecommand{\theHALG@line}{\thealgorithm.\arabic{ALG@line}}
\makeatother

\makeatletter
\renewcommand{\subsubsection}{%
  \@startsection{subsubsection}{3}%
  {\z@}{.5\linespacing\@plus.7\linespacing}{-.5em}%
  {\normalfont\bfseries}}
\makeatother

\numberwithin{equation}{section}

\graphicspath{{figures/}}

\theoremstyle{plain}
\newtheorem{theorem}{Theorem}[section]
\newtheorem{proposition}[theorem]{Proposition}
\newtheorem{lemma}[theorem]{Lemma}
\newtheorem{corollary}[theorem]{Corollary}
\newtheorem{informaltheorem}[theorem]{Theorem}

\theoremstyle{definition}
\newtheorem{definition}[theorem]{Definition}
\newtheorem{assumption}[theorem]{Assumption}

\theoremstyle{remark}
\newtheorem{remark}[theorem]{Remark}

\newcommand{\R}{\mathbb{R}}
\newcommand{\N}{\mathcal{N}}
\newcommand{\E}{\mathbb{E}}
\newcommand{\KL}{\mathrm{KL}}
\newcommand{\Tr}{\operatorname{Tr}}
\newcommand{\diag}{\operatorname{diag}}
\newcommand{\SPD}{\mathbb{S}_{++}}
\newcommand{\Sym}{\mathbb{S}}
\newcommand{\Id}{I}
\newcommand{\op}{\mathrm{op}}
\newcommand{\Frob}{\mathrm{F}}
\newcommand{\grad}{\operatorname{grad}}
\newcommand{\dd}{\mathrm{d}}
\newcommand{\inner}[2]{\left\langle #1,#2\right\rangle}
\newcommand{\norm}[1]{\left\lVert #1\right\rVert}
\newcommand{\abs}[1]{\left\lvert #1\right\rvert}

\newcommand{\Aspace}{\mathcal{A}}

\newcommand{\argmin}{\operatorname*{arg\,min}}

\title[Affine invariant convergence for Fisher--Rao natural gradients]
{Affine invariant convergence of Fisher--Rao\\
gradient flows and their discretizations\\
for Gaussian variational inference\vspace{-0.25em}}
\author[Zheyuan Lai]{Zheyuan Lai$^\dagger$}
\address{$^\dagger$Department of Statistics and Data Science,
National University of Singapore}
\email{zheyuan\_lai@u.nus.edu}
\author[Yifan Chen]{Yifan Chen$^\ddagger$\vspace{-0.25em}}
\address{$^\ddagger$Department of Mathematics,
University of California, Los Angeles}
\email{yifanchen@math.ucla.edu}
\date{}

\allowdisplaybreaks[1]

\begin{document}
\begin{abstract}
Gradient flows provide a common geometric approach to sampling and
variational inference. We study the Fisher--Rao gradient flow, also known as
the natural-gradient flow, for Gaussian variational inference.
In addition to the often-quoted invariance under reparameterization of the variational family, the flow
is \emph{affine invariant}: applying an invertible affine map to the
target and the initial Gaussian transforms the whole trajectory
accordingly, unlike standard Wasserstein gradient flows in optimal
transport geometry.
For smooth, strongly log-concave targets, we first prove global convergence
of the flow at a rate that depends only on the condition number in the best
linear coordinates. We derive two natural affine-invariant discretizations using
Riemannian gradient descent and Bregman proximal methods. Both have global
convergence guarantees with exact or sampled Gaussian expectations, and
variance reduction improves the sampling bounds.
Near the optimum, the convergence rate of the flow exhibits \textit{logarithmic} rather than linear
dependence on the condition number in fixed dimension, and we also provide
sharp rates when the dimension and condition number grow together in
different scaling regimes.
Experiments on synthetic targets and Bayesian logistic regression
illustrate the theory and show practical advantages of the Fisher--Rao
methods.
\end{abstract}

\vspace*{-1em}
\maketitle
\vspace{-2em}
\tableofcontents
\clearpage

\section{Introduction}
\label{sec:introduction}

Sampling from and approximating probability distributions are fundamental
tasks in Bayesian inverse problems and machine learning
\citep{stuart2010inverse,blei2017variational}.
Variational inference (VI) approximates a target distribution by minimizing
the reverse Kullback--Leibler (KL) divergence, or relative entropy, over a
tractable family. At the level of probability distributions, sampling admits the
same variational formulation, with minimization over all probability
measures. Gradient flows provide a unified geometric approach to both, and
the choice of metric determines the direction of steepest descent and
affects convergence. Two widely used geometric frameworks are optimal
transport and information geometry.

Optimal transport and Wasserstein geometry have been particularly
influential in the development of sampling algorithms.
The Jordan--Kinderlehrer--Otto (JKO) formulation identifies the law of
overdamped Langevin dynamics as the $2$-Wasserstein gradient flow of
relative entropy with respect to the target distribution
\citep{jordan1998variational,ambrosio2007gradient}.
This perspective has led to sampling algorithms and convergence analyses
using ideas from convex optimization
\citep{wibisono2018sampling,durmus2019analysis,bonet2024mirror}.
Recent work also treats VI as constrained optimization in Wasserstein space,
developing algorithms for Gaussian
approximations in Bures--Wasserstein geometry
\citep{lambert2022variational,diao2023forward}, Gaussian mixtures
\citep{huix2024theoretical},
and mean-field families \citep{yao2025meanfield}.
Their convergence guarantees often rely on geodesic convexity in
Wasserstein geometry.

Information geometry offers a different approach through the
Fisher--Rao metric \citep{rao1945information}, the local quadratic
form associated with relative entropy \citep{amari2016information}.
Recent work uses Fisher--Rao gradient flows to improve convergence in
sampling, notably through birth--death dynamics
\citep{lu2019accelerating,lu2023birth}.
At the continuous-time level, the Fisher--Rao gradient flow of relative entropy
on the space of densities admits a universal exponential decay rate,
independent of the target distribution
\citep{lu2023birth,carrillo2026fisher}.
Turning these continuous-time properties into algorithms remains challenging.
Birth--death schemes, for example, require numerical approximations whose
convergence is less well understood. For parametric approximations such as
Gaussians and mixtures, convergence analyses often focus on
continuous-time flows \citep{liero2025evolution}, Gaussian targets \citep{che2026adaptive}, conjugate models \citep{pmlr-v235-wu24f}, or modified schemes \citep{kumar2025square,sun2025natural,guilmeau2026projected}.

The primary goal of this paper is to develop a principled algorithmic understanding of Fisher--Rao methods in VI, focusing on full-covariance Gaussian VI (GVI).
Given a target density
\(\pi(\theta)=\mathcal Z^{-1}e^{-V(\theta)}\), consider full-covariance
Gaussian measures \(\rho_a=\N(m,C)\), with
\(a=(m,C)\in\Aspace:=\R^d\times\SPD(d)\).
In GVI, we minimize
\(\mathcal E(a):=\KL(\rho_a\|\pi)\) to obtain a Gaussian approximation of $\pi$.

On this variational family, the Fisher--Rao metric is represented
by the Fisher information matrix. The resulting Fisher--Rao gradient flow
is also known as the \emph{natural-gradient} flow: the inverse
Fisher information preconditions the Euclidean parameter gradient
\citep{amari1998natural,malago2015information}.
For GVI, the flow takes the following explicit form
\citep{chen2023sampling,liero2025evolution}:
\begin{equation}
\label{eqn-gaussian-fisher-rao}
    \dot m_t=-C_t\E_{\rho_{a_t}}[\nabla V],\qquad
    \dot C_t=C_t-C_t\E_{\rho_{a_t}}[\nabla^2V]C_t.
\end{equation}
In short, the covariance acts as an adaptive preconditioner for the mean, while
its inverse tracks the average Hessian:
\(\frac{\dd}{\dd t}C_t^{-1}
=\E_{\rho_{a_t}}[\nabla^2V]-C_t^{-1}\).

These natural-gradient methods are often motivated by invariance under
reparameterization of the variational family. However, this property is shared
by other intrinsic gradient flows, including Bures--Wasserstein flows
\citep{takatsu2011wasserstein,chen2020optimal}.
Here we instead highlight a different invariance property: \emph{affine invariance}.
If the target and initial Gaussian are transformed by an invertible
affine map $T(\theta)=A\theta+b$, the entire Fisher--Rao trajectory
transforms as
\[
    (m_t,C_t)\longmapsto(Am_t+b,AC_tA^\top),
\]
with unchanged objective values \citep{chen2023sampling}.
Thus ill-conditioning caused solely by a change of coordinates does
not slow the flow.
The standard Bures--Wasserstein flow does not share this property. This affine invariance property has been emphasized in affine-invariant
ensemble MCMC samplers \citep{goodman2010ensemble, chen2025new}.

Although natural-gradient methods for Gaussian and Gaussian mixture VI have been
studied extensively \citep{lin2021structured,liero2025evolution,che2026adaptive}, existing
guarantees do not fully capture this affine invariance beyond Gaussian targets.
In this paper, we develop a principled affine-invariant convergence theory for smooth, strongly
log-concave targets, covering the flow and two discretizations.

For this purpose, we introduce
\(\kappa_{\mathrm{aff}}\), the smallest condition number of uniform
Hessian bounds after a linear change of variables. More precisely,
\[
    \kappa_{\mathrm{aff}}
    :=\inf_{P\succ0}\frac{\beta_P}{\alpha_P},
    \qquad
    \alpha_PP^{-1}\preceq\nabla^2V(\theta)\preceq\beta_PP^{-1}
    \quad\text{for every }\theta,
\]
where \(\alpha_P,\beta_P\) are the best curvature bounds for each \(P\).
The condition number \(\kappa_{\mathrm{aff}}\) is affine invariant and
equals one for every Gaussian target, regardless of covariance anisotropy.
A large $\kappa_{\mathrm{aff}}$ reflects curvature variation that
no fixed linear change of variables can remove. Our convergence bounds
use this number rather than the condition number in the original coordinates.

\subsection{Main results}
\label{subsec:intro-main-results}

Throughout this paper, $V\in C^2(\R^d)$ satisfies
$\alpha\Id\preceq\nabla^2V(\theta)\preceq\beta\Id$ for every $\theta$,
with $0<\alpha\leq\beta<\infty$
as stated in Assumption~\ref{assump:logconcave-smooth}.
Let
\begin{equation}
\label{eq:intro-objective}
    a_\star=(m_\star,C_\star):=\argmin_{a\in\Aspace}\mathcal E(a),
    \qquad
    \Delta(a):=\mathcal E(a)-\mathcal E(a_\star),
    \qquad \Delta_0:=\Delta(a_0),
\end{equation}
where $a_0$ denotes the initialization.
We begin with global convergence of the continuous flow, then develop two
discretizations from its Riemannian and Bregman structures. We next analyze
stochastic updates that estimate the Gaussian expectations by sampling.
Finally, we give refined sharp local rates once the covariance has adapted to
the target.

\subsubsection{Continuous flow}
\label{subsec:intro-three-phases}

Our first result concerns convergence of the flow \eqref{eqn-gaussian-fisher-rao}.
\begin{informaltheorem}[Informal]
\label{thm:intro-flow}
Choose any \(m_0\) and initialize \(C_0=(\nabla^2V(m_0))^{-1}\).
Then, for every \(t\geq0\),
\[
    \Delta(a_t)\leq e^{-2t/\kappa_{\mathrm{aff}}}\Delta_0.
\]
Thus a gap of \(0<\varepsilon<\Delta_0\) is reached within time
\(\frac{\kappa_{\mathrm{aff}}}{2}\log(\Delta_0/\varepsilon)\).
\end{informaltheorem}

The bound depends on $\kappa_{\mathrm{aff}}$, the condition number under
the best linear coordinates, although the flow is not given these
coordinates. The proof combines covariance bounds with gradient
domination, rather than geodesic convexity, which can fail in Fisher--Rao
geometry even for a Gaussian target. The full estimate is given in Theorem~\ref{thm:continuous-best-fixed}.

The inverse-Hessian initialization in the above theorem leads to a clean bound but it is not
essential. We can also quantify the effect of initialization and the sharpness
of the conditioning dependence, with results summarized below.
\begin{enumerate}[label=\textup{(\arabic*)},leftmargin=*,itemsep=.4em]
    \item \emph{Arbitrary initial covariance.}
    For any $C_0\succ0$, the time to reach a gap of
    $0<\varepsilon<\Delta_0$ is at most
    \[
        \log_+\frac1{\lambda_{0,\star}}
        +\frac{\kappa_{\mathrm{aff}}}{2}
           \log\frac{\Delta_0}{\varepsilon}+\frac12,
        \qquad
        \lambda_{0,\star}
        :=\lambda_{\min}(C_\star^{-1/2}C_0C_\star^{-1/2}),
    \]
    where $\log_+x:=\max\{\log x,0\}$. The precision equation
    bounds the time needed for an initially small covariance to grow.
    This logarithmic delay is unavoidable even for a Gaussian target,
    as shown in Remark~\ref{rem:covariance-recovery-init}.
    \item \emph{Sharpness.}
    The companion note \citep{lai2026covariance} constructs a family
    of two-dimensional logarithmic-spiral examples showing that the
    linear dependence on $\kappa_{\mathrm{aff}}$ is sharp for general
    initial covariances.
\end{enumerate}

\subsubsection{Discretizations}
\label{subsec:intro-algorithms}

We discretize the flow in two canonical ways in the Fisher--Rao geometry: Riemannian gradient descent using a
retraction, and a Bregman proximal-gradient step based on the KL divergence,
closely related to mirror descent
\citep{amari2016information,raskutti2015information,khan2015klprox}.
The derivations are given in Section~\ref{sec:setup}, and we present the formulas below.

For a step size $\Delta t >0$, write $H_n:=\E_{\rho_{a_n}}[\nabla^2V]$.
Our two discretization updates share the mean step and differ in their covariance steps:
\begin{equation}
\label{eq:intro-updates}
\begin{aligned}
    m_{n+1}&=m_n-\Delta t \,C_n\E_{\rho_{a_n}}[\nabla V],\\
    C_{n+1}&=
    \begin{cases}
    C_n^{1/2}\exp(\Delta t[\Id-C_n^{1/2}H_nC_n^{1/2}])C_n^{1/2},
        &\text{Riemannian},\\
    (1+\Delta t)(C_n^{-1}+ \Delta t \, H_n)^{-1},&\text{Bregman}.
    \end{cases}
\end{aligned}
\end{equation}
Both preserve positive definiteness and affine invariance and agree
with the flow to first order. The Riemannian update recovers the
full-covariance update of \citet[Section~3.1]{lin2021structured}.
The Bregman step instead averages the current precision with the expected
Hessian and avoids a matrix exponential. 

We show both updates satisfy the following convergence bound.
\begin{informaltheorem}[Informal]
\label{thm:intro-discrete}
From any mean $m_0$, initialize \(C_0=(\nabla^2V(m_0))^{-1}\) and compute the Gaussian
expectations exactly. Either update in \eqref{eq:intro-updates}, with
step size \(\Delta t = 1/(2\kappa_{\mathrm{aff}})\), satisfies
\[
    \Delta(a_n)\leq
    \left(1-\frac{2}{9 \kappa_{\mathrm{aff}}^2}\right)^n\Delta_0.
\]
Thus \(O(\kappa_{\mathrm{aff}}^2\log(\Delta_0/\varepsilon))\)
iterations suffice to reach a gap of \(0<\varepsilon<\Delta_0\).
\end{informaltheorem}

Theorem~\ref{cor:deterministic-prescribed} gives the full statement.
Here, the prescribed step in the theorem uses $\kappa_{\mathrm{aff}}$, but a constant-factor
upper bound gives the same iteration order.
Section~\ref{sec:deterministic} also treats arbitrary initial covariances.
For the prescribed step size, the quadratic dependence on
$\kappa_{\mathrm{aff}}$ is sharp.
Theorem~\ref{thm:disc-global-sharp} gives examples requiring
$\Omega(\kappa_{\mathrm{aff}}^2)$ iterations for a fixed relative gap
reduction.
On the other hand, a fixed positive step size independent of conditioning need not be locally stable for either update; see Remark~\ref{rem:constant-step-stability}.

\subsubsection{Stochastic algorithms}

In practice, Gaussian expectations are usually estimated by Monte Carlo
sampling. Replacing the expectations in \eqref{eq:intro-updates} by sample
averages from the current Gaussian gives stochastic updates. Under the
same curvature assumptions, we bound the total number of sampled gradient
and Hessian evaluations needed to reach a prescribed accuracy.

\begin{informaltheorem}[Informal]
\label{thm:intro-stochastic}
Choose any mean $m_0$ and initialize $C_0=(\nabla^2V(m_0))^{-1}$.
Use the Riemannian or Bregman update in \eqref{eq:intro-updates},
replacing the gradient and Hessian expectations by averages over
independent samples from the current Gaussian.
For $0<\varepsilon<\Delta_0$, a suitable fixed step size and
batch size give
$\E[\Delta(a_N)]\leq\varepsilon$ using
\[
    O\!\left[\left(\kappa_{\mathrm{aff}}^3
             +\frac{\kappa_{\mathrm{aff}}^4d}{\varepsilon}\right)
                 \log\frac{2\Delta_0}{\varepsilon}\right]
\]
evaluations of $\nabla V$ and $\nabla^2V$.
\end{informaltheorem}

Theorem~\ref{thm:stochastic-fixed-batch} gives the precise step and batch
size. 
We also study variance reduction using sticking the landing (STL)
\citep{roeder2017sticking},
which uses the known Gaussian score to correct the sampled gradients
without changing their expectation.
This improves our sampling bound and, for Gaussian targets with the
above initialization, removes the noise in the mean update entirely.
We discuss these variations in Section~\ref{sec:stochastic}.

\subsubsection{Local convergence}

The preceding results give affine-invariant global convergence guarantees, so that the algorithmic behavior is insensitive to linear anisotropy of the target. This is reminiscent of Newton's method in optimization, which is also
affine invariant. On the other hand, Newton's method has faster
\textit{local} convergence once the iterates are close to the minimizer.
We show that the analogy extends to the
Fisher--Rao methods for GVI.

To this end, we view the Fisher--Rao flow as
gradient descent with a covariance preconditioner that adapts
along the trajectory. At equilibrium,
$C_\star^{-1}=\E_{\rho_{a_\star}}[\nabla^2V]$, so the covariance
reflects the average target curvature under the optimal Gaussian.
We compare the Fisher--Rao flow with Bures--Wasserstein flow supplied
with the fixed preconditioner $C_\star$. The latter is also affine
invariant since this preconditioner is transformed with the coordinates.
Near the optimum, we show that the linearized rates of the two flows are within a
factor of two (Remark~\ref{rem:local-BW-comparison}). Fisher--Rao
therefore achieves comparable local rates without requiring $C_\star$
as an input.

To quantify the resulting local rates, we work in the coordinates
$z=C_\star^{-1/2}(\theta-m_\star)$, in which the optimal Gaussian is
standard normal. Let $\kappa_\star:=\beta_{C_\star}/\alpha_{C_\star}$ be the
condition number of the uniform Hessian bounds in these coordinates.
These condition numbers satisfy
$\kappa_{\mathrm{aff}}\leq\kappa_\star\leq\kappa_{\mathrm{aff}}^2$; see \eqref{eq:best-fixed-optimizer-comparison}.
Through a spectral analysis of the linearized flow, we obtain the following local
convergence bounds.
\begin{informaltheorem}[Informal]
\label{thm:intro-local}
For a sufficiently small initial gap $\Delta_0$, the flow satisfies
\[
    \Delta(a_t)\leq
    \exp\!\left[
        -\frac{ct}{\min\{\sqrt{\kappa_\star},\,
            \log(e\kappa_\star)+\sqrt{d\log(e\kappa_\star)}\}}
    \right]\Delta_0,
    \qquad t\geq0.
\]
Under the same small-gap condition, the Riemannian and Bregman
iterations with exact Gaussian expectations and a suitable local step
satisfy
\[
    \Delta(a_n)\leq
    \exp\!\left[
        -\frac{cn}{\min\{\kappa_\star,\,
            \log^2(e\kappa_\star)+d\log(e\kappa_\star)\}}
    \right]\Delta_0,
    \qquad n\geq0.
\]
Here $c>0$ is a numerical constant, independent of dimension and
conditioning.
\end{informaltheorem}

The theorem implies that in fixed dimension, a fixed relative reduction of the objective gap
near equilibrium takes $O(\log(e\kappa_\star))$ time for the flow
and $O(\log^2(e\kappa_\star))$ iterations for the discretizations.
Thus, even for severely ill-conditioned targets, the local convergence
time and iteration counts depend only polylogarithmically on 
conditioning, in contrast to the linear and quadratic dependence of the 
respective global bounds. This generalizes the 
one-dimensional logarithmic result of \citet{chen2023sampling}.
The details are presented in Section~\ref{sec:local}, where we also show that the optimal local rate
strictly improves the previous global rate for every non-Gaussian target.
Moreover, a sufficient
condition for the small initial gap is $\Delta_0\leq c_1\kappa_\star^{-5/2}$ for a
numerical constant $c_1>0$; see Proposition~\ref{lem:local-quantitative-threshold}.

When dimension grows with the condition number, this logarithmic 
dependence interpretation may not hold. Our bounds quantify this precisely and 
are sharp in different regimes of joint growth of dimension and 
condition numbers. In particular, for the convergence of the continuous flow,
in Theorem~\ref{thm:local-joint-sharp} we show that the dimension-dependent term
$\log(e\kappa_\star)+\sqrt{d\log(e\kappa_\star)}$ is attained for examples with $d\asymp\kappa_\star^{1-\delta}$, for every
fixed $\delta\in(0,1)$. The other term, $\sqrt{\kappa_\star}$, is
attained for examples with $d=\Theta(\kappa_\star)$.
In these regimes, the local iteration bounds are also sharp; see Corollary~\ref{cor:local-fixed-step-sharp}.

Finally, in Section~\ref{sec:numerics}, we present numerical experiments on synthetic
targets and Bayesian logistic regression to illustrate covariance
adaptation and compare the algorithms in practice.

\subsection{Related work}
\label{subsec:intro-related}
In mean and Cholesky-factor coordinates, the Gaussian VI objective is convex for
log-concave targets, and its expected potential inherits smoothness
from the target \citep{challis2013gaussian,domke2020smoothness}.
Together with variance bounds, these properties yield convergence
guarantees for proximal and projected stochastic methods
\citep{domke2023provable,kim2023convergence}.
The approximation error of the best Gaussian is a separate question
\citep{katsevich2024accuracy}.

Wasserstein geometry provides another approach.
\citet{lambert2022variational} derive the Bures--Wasserstein flow for
Gaussian VI, and \citet{diao2023forward} develop forward--backward
algorithms using the potential--entropy splitting.
Adaptive methods can relax global smoothness assumptions
\citep{park2026adaptive}.
This approach also extends to mean-field families
\citep{yao2025meanfield,jiang2026algorithms} and Gaussian mixtures \citep{lambert2022variational, huix2024theoretical, petittalamon2025variational}.

Wasserstein--Fisher--Rao (WFR), or Hellinger--Kantorovich, geometry
combines transport with mass reweighting
\citep{chizat2018interpolating,liero2018optimal}.
\citet{yan2024learning} use WFR flows for nonparametric
maximum-likelihood estimation of Gaussian mixtures, updating mixing
locations and weights.
For VI, \citet{nguyen2025wasserstein} combine transport over variational
parameters with entropic updates of mixture weights.
WFR flows also underlie sequential Monte Carlo sampling methods
\citep{crucinio2025sequential}.

These geometric approaches connect to a broader literature on
optimization over measures.
Mirror-descent analyses cover Sinkhorn and EM
\citep{aubinfrankowski2022mirror} and tempering
\citep{chopin2024connection}. \citet{bonet2024mirror} study both mirror
descent and preconditioned gradient descent in Wasserstein space.
Stein variational methods instead use kernel-based particle transport
\citep{liu2016stein}.

Natural-gradient VI can be formulated using Fisher--Rao geometry.
\citet{khan2015klprox} use the KL divergence between successive
variational distributions as a proximal penalty. For conditionally
conjugate exponential-family models, they show that the resulting
update is a natural-gradient step. Natural-gradient VI also has
connections to mirror descent and the Bayesian learning rule
\citep{raskutti2015information,khan2023bayesian}.
For Gaussians, natural-gradient formulas \citep{malago2015information},
positive-definite and structured updates
\citep{lin2020positive,lin2021structured}, and analytic Cholesky-factor
updates \citep{tan2025analytic} make these methods tractable.

The Gaussian Fisher--Rao flow and its affine invariance are studied by
\citet{chen2023sampling}.
\citet{liero2025evolution} prove exponential convergence for strongly
log-concave targets, with rates depending on the initial sublevel and
covariance bounds.
\citet{kumar2025square} analyze the natural-gradient flow and a
square-root discretization using bounds on the iterates and covariances.
We obtain explicit affine-invariant covariance estimates and convergence
guarantees for the flow and both discretizations, including guarantees
for sampled updates and sharper local rates.

Existing stochastic natural-gradient guarantees cover conjugate models
\citep{pmlr-v235-wu24f} and projected methods under additional assumptions
\citep{sun2025natural,guilmeau2026projected}.
STL and related Gaussian-score control variates can reduce the variance of
stochastic gradients \citep{roeder2017sticking,kim2024stl,luu2025variance}.
The estimator also matters in comparing geometries:
\citet{kim2026price} obtain matching iteration bounds in
Bures--Wasserstein and parameter spaces with the same Hessian-based
estimator.
\citet{park2026acceleration} distinguish accelerated iterations with
exact expectations from total point-query complexity.
Our stochastic bounds count all sampled gradient and Hessian evaluations.

For Gaussian mixtures, natural-gradient and information-geometric
trust-region methods update the components and weights
\citep{lin2019natural,arenz2020trust,arenz2023unified}.
Fisher--Rao-based methods also provide derivative-free approximations for
multimodal Bayesian inverse problems
\citep{chen2024efficient,che2025stable}.
\citet{che2026adaptive} develop an affine-invariant exponential integrator for Gaussian mixture VI, with convergence guarantees for Gaussian targets.

\subsubsection{Affine-invariant methods}
\label{subsubsec:intro-affine-methods}

Affine invariance is a guiding principle in ensemble sampling
\citep{goodman2010ensemble}.
Ensemble Kalman and interacting Langevin methods use the ensemble
covariance to adapt to the target
\citep{garbuno2020interacting,garbuno2020affine}.
Recent work studies dimensional scaling, geometric ergodicity, and mean-field convergence
\citep{chen2025new,tan2026geometric,tan2026affine}, as well as kinetic variants \citep{tan2026pickles}.
These methods approximate the target with particles, whereas GVI
optimizes within a Gaussian family. Both evolve a preconditioner from
the current approximation, but have different approximation errors and
convergence questions.

Affine invariance is also classical in optimization.
Newton's direction transforms with the coordinates, while its decrement
is unchanged. Self-concordant analysis gives affine-invariant convergence bounds
\citep{nesterov1994interior}.
For conditional-gradient and accelerated methods, affine-invariant
guarantees depend on the geometry of the feasible set
\citep{jaggi2013revisiting,daspremont2018optimal}.
The Gaussian Fisher--Rao flow studied in this paper uses its evolving covariance,
whose inverse tracks the average target Hessian.

\subsection{Organization}
The rest of the paper is organized as follows.
Section~\ref{sec:setup} introduces the geometry, the flow and its
discretizations, and the affine-invariant condition numbers.
Sections~\ref{sec:continuous}--\ref{sec:stochastic} give global
convergence bounds for the flow and discrete updates, including
updates with sampled expectations.
Section~\ref{sec:local} develops the local refinements, and
Section~\ref{sec:numerics} tests the theory and compares the methods
on synthetic targets and Bayesian logistic regression.
The appendices contain the detailed proofs and sharp examples.

\section{Preliminaries: geometry, flows, discretizations, and invariance}
\label{sec:setup}

This section introduces the Gaussian VI objective, the Fisher--Rao gradient flow,
and the Riemannian and Bregman updates. We then establish affine
equivariance and define the affine invariant condition numbers used in the convergence
bounds. The final subsection explains the coordinates in which the
analysis will be carried out.

\subsection{Setting}
\label{subsec:prelim-setting}

Throughout, the target density is denoted by $\pi=\mathcal Z^{-1}e^{-V}$.

\begin{assumption}[Uniform curvature]
\label{assump:logconcave-smooth}
The potential \(V\in C^2(\R^d)\) satisfies, for some
\(0<\alpha\leq\beta<\infty\),
\begin{equation}
\label{eq:informal-curvature}
    \alpha\Id\preceq\nabla^2V(\theta)\preceq\beta\Id
    \qquad\text{for every }\theta\in\R^d.
\end{equation}
\end{assumption}

We work under Assumption~\ref{assump:logconcave-smooth} throughout,
taking $\alpha,\beta$ to be the best curvature bounds, and write
$\kappa_I:=\beta/\alpha$ for the condition number in the original coordinates.

For $a=(m,C)\in\Aspace$, the Gaussian VI objective is
\begin{equation}
\label{eq:GVI-objective}
    \mathcal E(a)=\KL(\rho_a\|\pi)
    =\E_{\rho_a}[V]-\frac12\log\det C+\mathrm{const}.
\end{equation}
Under the uniform curvature assumption, $\mathcal E$ has a unique
minimizer $a_\star=(m_\star,C_\star)$ and compact sublevel sets
\citep[Proposition~5.10]{liero2025evolution}. As in
\eqref{eq:intro-objective}, $\Delta(a)=\mathcal E(a)-\mathcal E(a_\star)$
denotes the objective gap. The flow and both algorithms access the
target through the Gaussian averages of its score and Hessian,
\begin{equation}
\label{eq:gH}
    \begin{aligned}
        g(a)
        &:=\E_{\rho_a}[\nabla_\theta\log\pi(\theta)]
        =-\E_{\rho_a}[\nabla V(\theta)],
        \\
        H(a)
        &:=-\E_{\rho_a}[\nabla_\theta\nabla_\theta\log\pi(\theta)]
        =\E_{\rho_a}[\nabla^2V(\theta)],
    \end{aligned}
\end{equation}
which satisfy $\alpha\Id\preceq H(a)\preceq\beta\Id$.

\subsection{The Fisher--Rao gradient flow}
\label{subsec:prelim-flow}
We derive the flow from the Fisher--Rao metric on the Gaussian family.
For its relation to the flow on the full space of densities and other
interpretations, see for example \citet{chen2023sampling}.

At $a=(m,C)$, identify the tangent space with
$\R^{d}\times\Sym(d)$. For tangent vectors
$(u,U)$ and $(v,W)$, the Fisher--Rao metric~\citep{skovgaard1984riemannian} is
\begin{equation}
\label{eq:FR-metric}
    \begin{aligned}
        \inner{(u,U)}{(v,W)}_a
        &:=u^\top C^{-1}v+\frac12\Tr(C^{-1}UC^{-1}W),
        \\
        \norm{(u,U)}_a^2
        &:=u^\top C^{-1}u
        +\frac12\norm{C^{-1/2}UC^{-1/2}}_{\Frob}^2.
    \end{aligned}
\end{equation}
Bonnet's and Price's identities
\citep{price1958useful,opper2009variational} give the derivative
\[
    \mathrm D\mathcal E(a)[(u,U)]
    =-g(a)^\top u+\frac12\Tr\bigl((H(a)-C^{-1})U\bigr).
\]
Representing it in the metric \eqref{eq:FR-metric} gives the
Fisher--Rao gradient and its squared norm:
\begin{equation}
\label{eq:FR-gradient-norm}
\begin{aligned}
    \grad\mathcal E(a)&=\bigl(-Cg(a),\,CH(a)C-C\bigr), \\
    \norm{\grad\mathcal E(a)}_a^2
    &=g(a)^\top Cg(a)
    +\frac12\norm{\Id-C^{1/2}H(a)C^{1/2}}_{\Frob}^2.
\end{aligned}
\end{equation}
The Fisher--Rao gradient flow $\dot a_t=-\grad\mathcal E(a_t)$ is
therefore
\begin{equation}
\label{ODEs:NG}
    \dot m_t=C_tg(a_t),
    \qquad
    \dot C_t=C_t-C_tH(a_t)C_t,
\end{equation}
which is \eqref{eqn-gaussian-fisher-rao}. Along the flow,
\[
    \frac{\dd}{\dd t}\Delta(a_t)
    =-\norm{\grad\mathcal E(a_t)}_{a_t}^2.
\]
The Gaussian averages $g$ and $H$ are smooth on $\Aspace$ by Gaussian
smoothing, so the flow admits a unique local solution.
The dissipation identity confines the trajectory to the compact
sublevel set determined by $\mathcal E(a_0)$, and hence the solution
extends to all $t\geq0$.
By strong convexity in square-root coordinates, the standard Gaussian
variational stationarity conditions characterize the optimizer
\citep{opper2009variational}
\begin{equation}
\label{eq:optimality-conditions}
    \E_{\rho_{a_\star}}[\nabla V(\theta)]=0,
    \qquad
    C_\star^{-1}=\E_{\rho_{a_\star}}[\nabla^2V(\theta)]=H(a_\star).
\end{equation}

Geodesic convexity is central to the Bures--Wasserstein analysis of
Gaussian VI \citep{lambert2022variational}. In Fisher--Rao geometry,
however, the objective need not be geodesically convex even for a
Gaussian target \citep[Proposition~4.2]{liero2025evolution}.
This is reminiscent of the analogous full-space result \citep{carrillo2026fisher}. We present a simple example in the following remark to illustrate this point.

\begin{remark}[The objective need not be geodesically convex]
\label{rmk:obj-non-geo-convex}
    For the one-dimensional standard Gaussian target, write $c>0$
    for the variance. The objective is
    $\mathcal E(m,c)=(m^2+c-1-\log c)/2$, and the metric is
    $\dd m^2/c+\dd c^2/(2c^2)$. Its Riemannian Hessian bilinear form, in the
    coordinate tangent components $(u,v)$, has matrix $\partial_i\partial_j\mathcal E-\Gamma_{ij}^k\partial_k\mathcal E$,
    where the nonzero Christoffel symbols of this metric are
    $\Gamma^m_{mc}=\Gamma^m_{cm}=-1/(2c)$, $\Gamma^c_{mm}=1$, and
    $\Gamma^c_{cc}=-1/c$. This gives
    \[
        \frac{1}{2c}
        \begin{pmatrix}c+1&m\\m&1\end{pmatrix}.
    \]
    This matrix is indefinite whenever $m^2>c+1$, so $\mathcal E$
    is not geodesically convex.
\end{remark}

\subsection{Two natural discretizations}
\label{subsec:prelim-discretizations}

We derive two discrete updates from the Fisher--Rao flow: Riemannian gradient
descent with a retraction, and a Bregman proximal step based on the KL
divergence between Gaussians. Write $s\in\{\mathrm R,\mathrm{KL}\}$
for the method and $\Delta t>0$ for the step size.
The connection between them is the local expansion of KL:
for $a\in\Aspace$ and a tangent vector $\xi$,
\begin{equation}
\label{eq:KL-local-metric}
    \KL(\rho_{a+\varepsilon\xi}\|\rho_a)
    =\frac{\varepsilon^2}{2}\norm{\xi}_a^2+O(\varepsilon^3),
    \qquad \varepsilon\to0.
\end{equation}
The Riemannian update uses the metric given by this quadratic term,
while the Bregman update uses the full divergence
\citep{raskutti2015information,khan2023bayesian}.

\subsubsection{Riemannian update}
For a tangent vector $(u,U)$ at $(m,C)$, define the retraction
\[
    \operatorname{Retr}_{(m,C)}(u,U)
    :=
    \left(
        m+u,\,
        C^{1/2}
        \exp\left(
            C^{-1/2}UC^{-1/2}
        \right)
        C^{1/2}
    \right).
\]
It fixes $(m,C)$ at the zero tangent vector and has identity derivative
there. With the mean held fixed, its covariance component is the
Riemannian exponential map of the covariance part of
\eqref{eq:FR-metric}. The step
$a_{n+1}=\operatorname{Retr}_{a_n}(-\Delta t\,\grad\mathcal E(a_n))$
reads
\begin{equation}
\label{upd:Riem}
    \begin{aligned}
        m_{n+1}&=m_n+\Delta t\,C_ng(a_n),\\
        C_{n+1}&=C_n^{1/2}
        \exp\left(\Delta t
        [\Id-C_n^{1/2}H(a_n)C_n^{1/2}]\right)C_n^{1/2}.
    \end{aligned}
\end{equation}
The matrix exponential keeps $C_{n+1}$ positive definite. This update
coincides with the full-covariance Gaussian update that
\citet[Section~3.1]{lin2021structured} derive through local
parameterizations; see also \cite{che2026adaptive}. Exponential covariance updates also appear in
natural evolution strategies \citep{glasmachers2010exponential}.

\subsubsection{Bregman update}
For a differentiable convex function $\psi$, write
$D_\psi(x,y)=\psi(x)-\psi(y)-\mathrm D\psi(y)[x-y]$
for its Bregman divergence. At the current iterate $a=(m,C)$, the
mirror map
\begin{equation}
\label{eq:Gaussian-KL-mirror-map}
    \psi_a(\mu,\Sigma)
    :=\frac12\mu^\top C^{-1}\mu-\frac12\log\det\Sigma
\end{equation}
has Bregman divergence $D_{\psi_a}(a',a)=\KL(\rho_{a'}\|\rho_a)$, and
its Hessian at $a$ is the Fisher--Rao metric. Following the
KL-proximal splitting of \citet{khan2015klprox}, we linearize the
expected potential $\E_{\rho_a}[V]$, keep the entropy term exactly, and
penalize by this divergence. With $a=a_n$, the update minimizes, over
$m'\in\R^d$ and $C'\succ0$,
\[
    -g(a)^\top(m'-m)+\frac12\Tr(H(a)(C'-C)) -\frac12\log\det(C'C^{-1}) +\frac{1}{\Delta t}\KL \left(\N(m',C')\,\|\,\N(m,C)\right).
\]
This function is strictly convex: the KL term is a positive definite quadratic in $m'$, and the remaining dependence on $C'$ is linear plus a positive multiple of $-\log\det C'$. Its unique stationary point is therefore the minimizer, and the first-order conditions, $C^{-1}(m'-m)=\Delta t\,g(a)$ and $(1+\Delta t)C'^{-1}=C^{-1}+\Delta t\,H(a)$, give
\begin{equation}
\label{upd:KL}
    \begin{aligned}
        m_{n+1}&=m_n+\Delta t\,C_ng(a_n),\\
        C_{n+1}&=(1+\Delta t)
        \left(C_n^{-1}+\Delta t\,H(a_n)\right)^{-1}.
    \end{aligned}
\end{equation}

\subsubsection{Comparison}
Let $\Phi_{s,\Delta t}:\Aspace\to\Aspace$ denote the one-step map
of \eqref{upd:Riem} or \eqref{upd:KL}, with
$s\in\{\mathrm R,\mathrm{KL}\}$, respectively.
The two updates share the mean step and differ only in the covariance.
With $M=C_n^{1/2}H(a_n)C_n^{1/2}$, both covariance
steps have the form $C_{n+1}=C_n^{1/2}f_s(M)C_n^{1/2}$, where
\[
    f_{\mathrm R}(\lambda)=e^{\Delta t (1-\lambda)},
    \qquad
    f_{\mathrm{KL}}(\lambda)=\frac{1+\Delta t}{1+\Delta t \,\lambda}.
\]
For $\lambda>0$, both factors are positive for every $\Delta t > 0$ and agree to first order with
the explicit Euler factor $1 + \Delta t(1-\lambda)$. Equivalently, the Bregman
update averages curvature in precision coordinates:
$C_{n+1}^{-1}=(C_n^{-1}+ \Delta t \,H(a_n))/(1+\Delta t)$.
Both updates are affine equivariant
(Proposition~\ref{prop:affine-equivariance}) and use the same Gaussian
expectations $g(a_n)$ and $H(a_n)$.
The Riemannian covariance step requires a matrix exponential, while
the Bregman step uses a positive-definite linear solve.
Once the expectations are available, standard dense implementations
use $O(d^3)$ matrix algebra and $O(d^2)$ storage per iteration.

For nonconvex potentials, the Riemannian covariance step still preserves
positive definiteness for every $\Delta t >0$, whereas the Bregman step requires
$C_n^{-1}+\Delta t\,H(a_n)\succ0$.

\subsection{Affine equivariance and condition numbers}
\label{sec:affine-normalization}

An invertible affine change of variables preserves the above objective and
transforms the flow and both updates in the same way. We can use this
property to analyze convergence in transformed coordinates, without
changing the algorithms.

\begin{proposition}[Affine equivariance]
\label{prop:affine-equivariance}
    Let $\theta=b+Sz$, where $S\in\R^{d\times d}$ is invertible, and define
    \[
        \begin{aligned}
            \widehat\pi(z)&:=|\det S| \pi(b+Sz),
            &\widehat V(z)&:=V(b+Sz),
            \\
            \widehat m&:=S^{-1}(m-b),
            &\widehat C&:=S^{-1}CS^{-\top}.
        \end{aligned}
    \]
    The objective and Fisher--Rao metric are invariant, and the flow \eqref{ODEs:NG} and both updates \eqref{upd:Riem} and \eqref{upd:KL} commute with this transformation.
\end{proposition}

\begin{proof}[Proof]
    Change of variables preserves KL, and the chain rule gives
    $\widehat g(\widehat a)=S^\top g(a)$ and
    $\widehat H(\widehat a)=S^\top H(a)S$. Tangent vectors transform
    like the parameters, $(u,U)\mapsto(S^{-1}u,S^{-1}US^{-\top})$, and
    substitution in
    \eqref{eq:FR-metric} shows that the metric is invariant. Since
    the objective is also invariant, so is its gradient flow; see also 
    \citet[Section~5.4.1]{chen2023sampling}.

    The mean updates transform directly by the formula for $\widehat g$.
    For the Riemannian covariance step, the identity
    $C^{1/2}\exp(X)C^{-1/2}=\exp(C^{1/2}XC^{-1/2})$ lets us write
    $C_{n+1}=\exp(\Delta t[\Id-C_nH(a_n)])C_n$.
    Since $\widehat C_n\widehat H(\widehat a_n)=S^{-1}C_nH(a_n)S$,
    invariance of the matrix exponential under similarity gives
    \[
        \exp (\Delta t[\Id-\widehat C_n\widehat H(\widehat a_n)])
            \widehat C_n
        =S^{-1}C_{n+1}S^{-\top}.
    \]
    For the Bregman step,
    \[
        \widehat C_n^{-1}+\Delta t\,\widehat H(\widehat a_n)
        =S^\top(C_n^{-1}+\Delta t\,H(a_n))S.
    \]
    Inverting this identity and multiplying by $1+\Delta t$ gives
    the same covariance transformation.
\end{proof}

For any reference covariance $P\succ0$, let $\alpha_P$ and $\beta_P$ be the best constants such that
\[
    \alpha_P P^{-1}
    \preceq\nabla^2V(\theta)
    \preceq\beta_P P^{-1}
    \qquad\text{for every }\theta,
\]
and set $\kappa_P:=\beta_P/\alpha_P$. Equivalently, $\kappa_P$ is the
Hessian condition number in coordinates $z=S^{-1}(\theta-b)$ with
$SS^\top=P$: in these coordinates,
$\alpha_P\Id\preceq\nabla^2\widehat V\preceq\beta_P\Id$.
We call these $P$-normalized coordinates; the condition number does not
depend on the choice of factor $S$. The number $\kappa_P$ is affine
invariant whenever the rule selecting $P$ transforms as a covariance.
Examples include the inverse Hessian at the target mode, the covariance of the target distribution, and $C_\star$. These choices generally differ for non-Gaussian targets and may yield different condition numbers.

\begin{definition}[Affine-invariant condition number]
\label{def:affine-condition-number}
    The affine-invariant condition number of the potential $V$ is
    \begin{equation}
    \label{eq:best-fixed-condition-number}
        \kappa_{\mathrm{aff}}
        :=\inf_{P\succ0}\kappa_P
        =\inf_{P\succ0}\frac{\beta_P}{\alpha_P}.
    \end{equation}
\end{definition}

Thus $\kappa_{\mathrm{aff}}$ is the smallest uniform Hessian
condition number obtainable by an invertible linear change
of coordinates.

\begin{proposition}
\label{prop:affine-condition-number}
    Under Assumption~\ref{assump:logconcave-smooth},
    $\kappa_{\mathrm{aff}}$ is invariant under invertible affine
    changes of coordinates, and the infimum in
    \eqref{eq:best-fixed-condition-number} is attained.
\end{proposition}

\begin{proof}
    Under the change of variables $\theta=b+Sz$, the curvature bounds
    $\alpha_PP^{-1}\preceq\nabla^2V(\theta) \preceq\beta_PP^{-1}$
    become
    \[
        \alpha_P\widehat P^{-1}
        \preceq\nabla^2\widehat V(z)
        \preceq\beta_P\widehat P^{-1},
        \qquad \widehat P=S^{-1}PS^{-\top}.
    \]
    Since $P\mapsto\widehat P$ is a bijection on $\SPD(d)$,
    taking the infimum over all reference covariances proves
    affine invariance.

    To prove that the minimizer is attained, note that $\kappa_P$ is unchanged
    under positive scalar multiplication of $P$, so we may
    restrict to $\Tr P=1$ without loss of generality. The original curvature bounds give
    \[
        \alpha_P\leq\beta\lambda_{\min}(P),
        \quad
        \beta_P\geq\alpha\lambda_{\max}(P) \Longrightarrow
        \kappa_P\geq
        \frac{\lambda_{\max}(P)}
             {\kappa_I \lambda_{\min}(P)}.
    \]
    Any minimizing sequence $P$ with unit trace therefore has
    uniformly bounded condition numbers $\frac{\lambda_{\max}(P)}
             {\lambda_{\min}(P)}$, and in particular its smallest
    eigenvalue is bounded away from zero.

    Moreover, $\alpha_P$ and $\beta_P$ are the infimum and
    supremum, respectively, of the extreme eigenvalues of
    $(\nabla^2V(\theta))^{1/2} P(\nabla^2V(\theta))^{1/2}$.
    By Weyl's inequality and the uniform upper curvature bound for $V$,
    \[
        \max\{|\alpha_P-\alpha_Q|,|\beta_P-\beta_Q|\}
        \leq\beta\norm{P-Q}_{\op}.
    \]
    Thus $\kappa_P$ is continuous on $\SPD(d)$.
    Passing to a convergent subsequence of the minimizing sequence
    gives a positive definite minimizer.
\end{proof}

\subsection{Normalized coordinates}
\label{subsec:normalized-coordinates}

Let $P_{\mathrm{aff}}$ be a minimizer in
\eqref{eq:best-fixed-condition-number}.
We will use $P_{\mathrm{aff}}$-normalized coordinates for the global analysis
and $C_\star$-normalized coordinates for the local analysis.
The latter make the optimal Gaussian standard normal.

For this latter choice, take $b=m_\star$ and $S=C_\star^{1/2}$ in
Proposition~\ref{prop:affine-equivariance}. In this subsection, we keep
hats on the transformed quantities to distinguish them from the original ones:
\[
    \widehat V(z)=V(m_\star+C_\star^{1/2}z), \qquad
    \widehat m=C_\star^{-1/2}(m-m_\star),\qquad
    \widehat C=C_\star^{-1/2}CC_\star^{-1/2}.
\]
Then $\widehat a_\star=(0,\Id)$, and the optimality conditions
\eqref{eq:optimality-conditions} become
\[
    \E[\nabla\widehat V(Z)]=0,
    \qquad
    \E[\nabla^2\widehat V(Z)]=\Id,
    \qquad Z\sim\N(0,\Id).
\]
Write $(\alpha_\star,\beta_\star,\kappa_\star)
:=(\alpha_{C_\star},\beta_{C_\star},\kappa_{C_\star})$ for the
curvature constants of $\widehat V$. The second identity gives
$\alpha_\star\leq1\leq\beta_\star$. Here $\kappa_\star$ is affine invariant. So are the
extreme eigenvalues of the transformed initial covariance $\widehat C_0$,
\begin{equation}
\label{eq:star-initial-covariance}
    \lambda_{0,\star}
    :=\lambda_{\min}\bigl(C_\star^{-1/2}C_0C_\star^{-1/2}\bigr),
    \qquad
    \lambda_{0,\star}^{\max}
    :=\lambda_{\max}\bigl(C_\star^{-1/2}C_0C_\star^{-1/2}\bigr).
\end{equation}

The condition numbers $\kappa_\star$ and $\kappa_{\mathrm{aff}}$ are
comparable. For every $P\succ0$, the optimality condition
$C_\star^{-1}=\E_{\rho_{a_\star}}[\nabla^2V]$ gives
$\beta_P^{-1}P\preceq C_\star\preceq\alpha_P^{-1}P$, so
$C_\star^{1/2}\nabla^2V\,C_\star^{1/2}$ lies between
$\kappa_P^{-1}\Id$ and $\kappa_P\Id$. Taking $P=P_{\mathrm{aff}}$ (Proposition~\ref{prop:affine-condition-number}) gives
\begin{equation}
\label{eq:best-fixed-optimizer-comparison}
    1\leq\kappa_{\mathrm{aff}}
      \leq\kappa_\star\leq\kappa_{\mathrm{aff}}^2.
\end{equation}
Every Gaussian target has $\kappa_\star=1$ and thus $\kappa_{\mathrm{aff}} = \kappa_\star$ in this case. In
Theorem~\ref{thm:local-joint-sharp}, we give examples attaining the upper bound above up
to constants as the dimension grows. This shows that $C_\star$ need not be the best
fixed preconditioner.

The target covariance $\Sigma_\pi:=\operatorname{Cov}_\pi(\theta)$ is
another natural reference. Write $\kappa_\pi:=\kappa_{\Sigma_\pi}$.
For every $P\succ0$, we have
\begin{equation*}
    \beta_P^{-1}P
    \preceq\bigl(\E_\pi[\nabla^2V]\bigr)^{-1}
    \preceq\Sigma_\pi
    \preceq\E_\pi\bigl[(\nabla^2V)^{-1}\bigr]
    \preceq\alpha_P^{-1}P.
\end{equation*}
The first and last inequalities follow from the curvature bounds.
The second follows from matrix Cauchy--Schwarz with
$\E_\pi[(\theta-\E_\pi\theta)\nabla V^\top]=\Id$ and
$\E_\pi[\nabla V\nabla V^\top]=\E_\pi[\nabla^2V]$, and the third is
the Brascamp--Lieb inequality \citep{brascamp1976extensions}.
As for $C_\star$, this gives $\kappa_\pi\leq\kappa_P^2$.
In particular
$\kappa_\pi\leq\kappa_I^2$, $\kappa_\pi\leq\kappa_\star^2$, and
$\kappa_\star\leq\kappa_\pi^2$. Specifically, for Gaussian targets, 
$\kappa_\pi = \kappa_\star = 1$.

In each normalized-coordinate argument below, we drop the hats on
the transformed quantities for simplicity of notation.

\section{Global convergence of the Fisher--Rao flow}
\label{sec:continuous}
This section presents the proof of Theorem~\ref{thm:intro-flow}. The precision equation characterizes covariance adaptation. Combining the resulting covariance bounds with gradient domination gives the affine-invariant convergence rate. We conclude by discussing sharpness of the condition number dependence.

\subsection{Covariance bounds along the flow}
\label{subsec:continuous-global}

\begin{lemma}[Continuous-time covariance bounds]
\label{lem:continuous-covariance}
    Fix $P\succ0$ and work in $P$-normalized coordinates.
    Under Assumption~\ref{assump:logconcave-smooth},
    the covariance along \eqref{ODEs:NG} satisfies
    \[
        \left(e^{-t}C_0^{-1}+\beta_P(1-e^{-t})\Id\right)^{-1}
        \preceq C_t
        \preceq
        \left(e^{-t}C_0^{-1}+\alpha_P(1-e^{-t})\Id\right)^{-1}.
    \]
    In particular, if
    $\beta_P^{-1}\Id\preceq C_0\preceq\alpha_P^{-1}\Id$,
    then
    \[
        \beta_P^{-1}\Id\preceq C_t
        \preceq\alpha_P^{-1}\Id,\qquad t\geq0.
    \]
\end{lemma}

\begin{proof}
    Differentiating the precision and using \eqref{ODEs:NG} gives
    \[
        \frac{\dd}{\dd t}C_t^{-1}=H(a_t)-C_t^{-1},
    \]
    and hence
    \begin{equation}
    \label{eq:continuous-precision-average}
        C_t^{-1}
        =e^{-t}C_0^{-1}
        +\int_0^t e^{-(t-s)}H(a_s)\,\dd s.
    \end{equation}
    Inserting $\alpha_P\Id\preceq H(a_s)\preceq\beta_P\Id$
    and inverting the resulting inequalities proves the first assertion.
    The second follows from the bounds on $C_0$.
\end{proof}

\begin{remark}[Covariance recovery from small initial covariance]
\label{rem:covariance-recovery-init}
    In $C_\star$-normalized coordinates,
    Lemma~\ref{lem:continuous-covariance} gives
    \[
        C_t\succeq
        \frac{\lambda_{0,\star}e^t}
             {1+\beta_\star\lambda_{0,\star}(e^t-1)}\Id.
    \]
    In particular, $C_t\succeq(2\beta_\star)^{-1}\Id$ for
    $t\geq\log_+(1/(\beta_\star\lambda_{0,\star}))$.

    This logarithmic recovery time is sharp even for Gaussian targets.
    In these coordinates, the covariance equation becomes
    $\dot C_t=C_t-C_t^2$, and its eigenvalues satisfy
    \[
        \lambda_i(t)=
        \frac{\lambda_i(0)e^t}
             {1+\lambda_i(0)(e^t-1)}.
    \]
    If $\lambda_{0,\star}<1/2$, the smallest eigenvalue first reaches
    $1/2$ at time
    \[
        \log\frac{1-\lambda_{0,\star}}{\lambda_{0,\star}}
        =\log\frac1{\lambda_{0,\star}}+o(1),
        \qquad \lambda_{0,\star}\downarrow0.
    \]

    The same delay occurs in objective convergence.
    For the one-dimensional standard Gaussian target, initialize
    $m_0=0$ and $c_0\in(0,1)$. Since $c_t\leq c_0e^t$,
    \[
        \Delta(a_t)
        =\frac12(c_t-1-\log c_t)
        \geq\frac12\left(\log\frac1{c_0}-t-1\right).
    \]
    Thus reaching $\Delta(a_t)\leq\varepsilon$ requires
    \[
        t\geq\log\frac1{c_0}-1-2\varepsilon.
    \]
    This logarithmic covariance recovery delay motivates the switched-geometry algorithm of
    \citet{wu2026switched}, which uses Wasserstein dynamics for
    covariance recovery before switching to Fisher--Rao.
\end{remark}

\subsection{Global objective decay}

Although the objective need not be geodesically convex in Fisher--Rao
geometry (Remark~\ref{rmk:obj-non-geo-convex}), its strong convexity in 
mean and square-root covariance coordinates yields the following 
gradient-domination inequality.

\begin{lemma}[Gradient domination]
\label{lem:FR-weighted-gradient-domination}
    Fix $P\succ0$ and work in $P$-normalized coordinates. Under Assumption~\ref{assump:logconcave-smooth}, suppose that $a=(m,C)\in\Aspace$ satisfies $\ell\Id\preceq C\preceq \Lambda \Id$, where $\ell>0$ and
    $\Lambda \geq\alpha_P^{-1}$. Then
    \begin{equation}
    \label{eq:FR-weighted-gradient-domination}
        \norm{\grad\mathcal E(a)}_a^2
        \geq \ell(\alpha_P + \Lambda^{-1})\Delta(a).
    \end{equation}
    In particular, if $\ell\Id\preceq C\preceq\alpha_P^{-1}\Id$, then
    \[
        \norm{\grad\mathcal E(a)}_a^2
        \geq 2\alpha_P\ell\,\Delta(a).
    \]
\end{lemma}

\begin{proof}
    Write $R=C^{1/2}$ and $R_\star=C_\star^{1/2}$, where both
    square roots are symmetric positive definite, and consider
    \[
        f(m,R):=\E[V(m+RZ)]-\log\det R,
        \qquad Z\sim\N(0,\Id).
    \]
    Up to an additive constant, $f(m,R)=\mathcal E(m,R^2)$.
    In these coordinates the optimizer is $(m_\star,R_\star)$.
    Moreover, the first-order optimality condition
    $C_\star^{-1}=H(a_\star)$ implies
    $C_\star\preceq\alpha_P^{-1}\Id$. Thus both $R$ and
    $R_\star$ belong to the convex set
    $\{R\in\SPD(d):R\preceq\sqrt \Lambda \Id\}$.

    For $u\in\R^d$ and $D\in\Sym(d)$, differentiation along
    $(m+su,R+sD)$ gives
    \begin{align*}
        \mathrm D^2f(m,R)[(u,D),(u,D)]
        & = \E\!\left[(u+DZ)^\top\nabla^2V(m+RZ)(u+DZ)\right] +\Tr(R^{-1}DR^{-1}D).
    \end{align*}
    The curvature lower bound and $\E[ZZ^\top]=\Id$ give
    \[
        \E\!\left[(u+DZ)^\top\nabla^2V(m+RZ)(u+DZ)\right]
        \geq\alpha_P\bigl(\norm u^2+\norm D_{\Frob}^2\bigr).
    \]
    Since $R\preceq\sqrt \Lambda \Id$, we also have
    \[
        \Tr(R^{-1}DR^{-1}D)
        =\norm{R^{-1/2}DR^{-1/2}}_{\Frob}^2
        \geq \Lambda^{-1}\norm D_{\Frob}^2.
    \]
    Therefore
    \begin{equation}
    \label{eq:FR-root-strong-convexity}
        \mathrm D^2f(m,R)[(u,D),(u,D)]
        \geq\alpha_P\norm u^2
        +(\alpha_P+ \Lambda^{-1})\norm D_{\Frob}^2.
    \end{equation}

    The line segment from $(m,R)$ to $(m_\star,R_\star)$ stays in the same convex set. Applying \eqref{eq:FR-root-strong-convexity}
    along this segment, and setting
    $u=m-m_\star$, $D=R-R_\star$, gives
    \begin{align*}
        \Delta(a)
        &\leq \nabla_m f(m,R)^\top u
           +\Tr\bigl(\nabla_R f(m,R)D\bigr) -\frac{\alpha_P}{2}\norm u^2
           -\frac{\alpha_P+ \Lambda^{-1}}{2}\norm D_{\Frob}^2.
    \end{align*}
    Here $\nabla_m f(m,R)=-g(a)$. Completing squares separately
    in $u$ and $D$ yields
    \begin{equation}
    \label{eq:continuous-root-PL}
        \Delta(a)
        \leq\frac{\norm{g(a)}^2}{2\alpha_P}
          +\frac{\norm{\nabla_R f(m,R)}_{\Frob}^2}
                 {2(\alpha_P+ \Lambda^{-1})}.
    \end{equation}
    As $\Lambda \geq\alpha_P^{-1}$, we have
    $\alpha_P+ \Lambda^{-1}\leq2\alpha_P$. Consequently,
    \begin{equation}
    \label{eq:FR-root-weighted-PL}
        (\alpha_P+\Lambda^{-1})\Delta(a)
        \leq\norm{g(a)}^2
             +\frac12\norm{\nabla_R f(m,R)}_{\Frob}^2.
    \end{equation}

    It remains to compare the right-hand side with the Fisher--Rao
    gradient norm. Gaussian integration by parts gives
    \[
        \nabla_R f(m,R)
        =\frac12\bigl(H(a)R+RH(a)\bigr)-R^{-1}.
    \]
    Writing $M=RH(a)R$, this becomes
    \[
        \nabla_R f(m,R)
        =\frac12\left[R^{-1}(M-\Id)+(M-\Id)R^{-1}\right].
    \]
    Thus $\nabla_R f$ is the symmetric part of
    $R^{-1}(M-\Id)$, and
    \[
        \norm{\nabla_R f(m,R)}_{\Frob}^2
        \leq\norm{R^{-1}(M-\Id)}_{\Frob}^2
        \leq\ell^{-1}\norm{M-\Id}_{\Frob}^2.
    \]
    The bound $C\succeq\ell\Id$ also gives
    $\norm{g(a)}^2\leq\ell^{-1}g(a)^\top Cg(a)$.
    Combining these estimates with \eqref{eq:FR-root-weighted-PL}
    and the Fisher--Rao gradient formula \eqref{eq:FR-gradient-norm},
    we obtain
    \begin{align*}
        (\alpha_P+ \Lambda^{-1})\Delta(a)
        &\leq\ell^{-1}\left[
            g(a)^\top Cg(a)+\frac12\norm{M-\Id}_{\Frob}^2
            \right] =\ell^{-1}\norm{\grad\mathcal E(a)}_a^2.
    \end{align*}
    This proves \eqref{eq:FR-weighted-gradient-domination}.
\end{proof}

Combining the covariance bounds with Lemma~\ref{lem:FR-weighted-gradient-domination} gives the following convergence estimate.

\begin{theorem}[Global convergence of the flow]
\label{thm:continuous-best-fixed}
    Under Assumption~\ref{assump:logconcave-smooth}, let $m_0$ be arbitrary.
    If $C_0=(\nabla^2V(x_{\mathrm{init}}))^{-1}$ for any point
    $x_{\mathrm{init}}$, then
    \begin{equation}
    \label{eq:continuous-Hessian-init-rate}
        \Delta(a_t)\leq e^{-2t/\kappa_{\mathrm{aff}}}\Delta(a_0),
        \qquad t\geq0.
    \end{equation}
    More generally, for any $C_0\succ0$, let
    $\zeta_0:=\min\{1,\lambda_{0,\star}\}$. Then
    \begin{equation}
    \label{eq:continuous-best-fixed-rate}
        \Delta(a_t)
        \leq e^{1/\kappa_{\mathrm{aff}}}\Delta(a_0)
        \left[1+\zeta_0(e^t-1)\right]^{-2/\kappa_{\mathrm{aff}}},
        \qquad t\geq0.
    \end{equation}
    Consequently, for $0<\varepsilon<\Delta(a_0)$, the first time
    $T_{\mathrm{glob}}(\varepsilon)$ at which $\Delta(a_t)\leq\varepsilon$ satisfies
    \begin{equation}
    \label{eq:continuous-best-fixed-time}
        T_{\mathrm{glob}}(\varepsilon)
        \leq
        \log_+\frac1{\lambda_{0,\star}}
        +\frac{\kappa_{\mathrm{aff}}}{2}
             \log\frac{\Delta(a_0)}{\varepsilon}
        +\frac12.
    \end{equation}
\end{theorem}

\begin{proof}[Proof for inverse-Hessian initialization]
    Work in $P$-normalized coordinates with $P=P_{\mathrm{aff}}$.
    The initialization satisfies
    $\beta_P^{-1}\Id\preceq C_0\preceq\alpha_P^{-1}\Id$,
    and Lemma~\ref{lem:continuous-covariance} preserves these bounds
    along the flow. By Lemma~\ref{lem:FR-weighted-gradient-domination}
    with $\ell=\beta_P^{-1}$ and $\Lambda=\alpha_P^{-1}$,
    \[
        \frac{\dd}{\dd t}\Delta(a_t)
        =-\norm{\grad\mathcal E(a_t)}_{a_t}^2
        \leq-\frac2{\kappa_{\mathrm{aff}}}\Delta(a_t).
    \]
    Gr\"onwall's inequality therefore gives
    \eqref{eq:continuous-Hessian-init-rate}.
\end{proof}

For an arbitrary initial covariance, the precision equation gives time-dependent covariance bounds. Combining these with gradient domination and integrating yields \eqref{eq:continuous-best-fixed-rate} and \eqref{eq:continuous-best-fixed-time}; the details are in
Appendix~\ref{app:flow-global}. The proof builds on earlier work of the second author and collaborators \citep[Proposition~4.13]{chen2023gradient}, whose global bound uses curvature constants in the original Euclidean coordinates. Here we refine the covariance estimates and use affine invariance to obtain the stronger bounds above.

\subsection{Sharpness of the conditioning dependence}
\label{subsec:continuous-slow-adaptation}

 The companion note
\citep{lai2026covariance} constructs a two-dimensional target whose
curvature directions rotate as the mean approaches the origin.
The covariance turns much of a radial gradient into tangential motion,
so inward progress occurs at a rate of order
$\kappa_{\mathrm{aff}}^{-1}$. A fixed relative reduction of the
objective gap requires time of order $\kappa_{\mathrm{aff}}$. Thus the 
linear conditioning dependence is sharp for general initial covariances.

\section{Global convergence of discrete Fisher--Rao updates}
\label{sec:deterministic}

We now establish global convergence of the Riemannian and Bregman
updates with exact Gaussian expectations. The analysis uses
gradient domination of Section~\ref{sec:continuous},
together with covariance bounds and one-step descent estimates
for the two schemes.

\subsection{Convergence with Hessian initialization}
\label{subsec:deterministic-prescribed}

\begin{theorem}[Convergence with Hessian initialization]
\label{cor:deterministic-prescribed}
    Under Assumption~\ref{assump:logconcave-smooth}, use either update \eqref{upd:Riem} or \eqref{upd:KL}
    with exact Gaussian gradient and Hessian expectations. Initialize
    $C_0=(\nabla^2V(x_{\mathrm{init}}))^{-1}$ and fix
    $\Delta t=(2\kappa_{\mathrm{aff}})^{-1}$. Then
    \[
        \Delta(a_n)\leq
        \left(1-\frac{2}{9 \kappa_{\mathrm{aff}}^2}\right)^n\Delta(a_0),
        \qquad n\geq0.
    \]
\end{theorem}

\begin{proof}
    Work in $P$-normalized coordinates with $P=P_{\mathrm{aff}}$.
    The initialization satisfies
    $\beta_P^{-1}\Id\preceq C_0\preceq\alpha_P^{-1}\Id$.
    With $\Delta t=(2\kappa_{\mathrm{aff}})^{-1}$,
    Lemma~\ref{lem:prescribed-covariance-descent} gives
    \[
        \begin{aligned}
            (2\beta_P)^{-1}\Id
            &\preceq C_n\preceq\alpha_P^{-1}\Id
            &&\text{for \eqref{upd:Riem}},\\
            \beta_P^{-1}\Id
            &\preceq C_n\preceq\alpha_P^{-1}\Id
            &&\text{for \eqref{upd:KL}}.
        \end{aligned}
    \]
    It follows from Lemma~\ref{lem:FR-weighted-gradient-domination} that,
    \[
        \norm{\grad\mathcal E(a_n)}_{a_n}^2 \geq
        \begin{cases}
            \kappa_{\mathrm{aff}}^{-1}\Delta(a_n),
                &\text{for \eqref{upd:Riem}},\\
            2\kappa_{\mathrm{aff}}^{-1}\Delta(a_n),
                &\text{for \eqref{upd:KL}}.
        \end{cases}
    \]

    For the Riemannian update,
    Lemma~\ref{lem:Riemannian-descent} yields
    \[
        \Delta(a_{n+1})
        \leq\Delta(a_n)-\frac{\Delta t}{2} \norm{\grad\mathcal E(a_n)}_{a_n}^2
        \leq\left(1-\frac{1}{4\kappa_{\mathrm{aff}}^2}\right)
            \Delta(a_n).
    \]
    For the Bregman update, Lemmas~\ref{lem:KL-descent}
    and~\ref{lem:KL-step-size} give
    \begin{align*}
        \Delta(a_{n+1})
        &\leq\Delta(a_n)
            -\frac1{\Delta t}
                \KL(\rho_{a_{n+1}}\|\rho_{a_n}),\\
        \KL(\rho_{a_{n+1}}\|\rho_{a_n})
        &\geq
            \frac{\Delta t^2}
                 {2(1+\Delta t\, \kappa_{\mathrm{aff}})^2} \norm{\grad\mathcal E(a_n)}_{a_n}^2
         =\frac{2\Delta t^2}{9} \norm{\grad\mathcal E(a_n)}_{a_n}^2.
    \end{align*}
    Consequently, the Bregman update satisfies
    \[
        \Delta(a_{n+1})
        \leq\left(1-\frac{2}{9\kappa_{\mathrm{aff}}^2}\right)
             \Delta(a_n).
    \]
    Since $1/4>2/9$, both updates satisfy
    \[
        \Delta(a_n)
        \leq\left(1-\frac{2}{9\kappa_{\mathrm{aff}}^2}\right)^n
             \Delta(a_0).
    \]
\end{proof}

The quadratic conditioning dependence comes from the gradient-domination
constant and the admissible step size, both of order
$\kappa_{\mathrm{aff}}^{-1}$.
In Remark~\ref{rem:constant-step-stability}, we show that numerical stability can indeed
require a smaller step size as this condition number grows.

\subsection{Convergence from arbitrary initialization}
\label{subsec:discrete-global-init}

For an arbitrary initial covariance, the lower covariance bound
need not be on the curvature scale from the first iteration.
As in the continuous-time analysis, we quantify the time needed
for the covariance to reach this scale.

\begin{theorem}[Convergence from an arbitrary covariance]
\label{thm:deterministic-global}
    Under Assumption~\ref{assump:logconcave-smooth}, start from any
    $a_0\in\Aspace$ and use a fixed step size satisfying
    \[
        0<\Delta t\leq
        \begin{cases}
            (2\kappa_{\mathrm{aff}}
                \max\{1,\lambda_{0,\star}^{\max}\})^{-1},
                &\text{for \eqref{upd:Riem}},\\
            (\kappa_{\mathrm{aff}}
                \max\{1,\lambda_{0,\star}^{\max}\})^{-1},
                &\text{for \eqref{upd:KL}}.
        \end{cases}
    \]
    For $s\in\{\mathrm R,\mathrm{KL}\}$ and
    $0<\varepsilon<\Delta(a_0)$, define
        $N_{\mathrm{glob}}^s(\varepsilon)
        :=\inf\{n\geq0:\Delta(a_n)\leq\varepsilon\}$. Then
    \[
        N_{\mathrm{glob}}^s(\varepsilon)
        =O\left(
            1+\frac1{\Delta t}\log_+\frac1{\lambda_{0,\star}}
            +\frac{\kappa_{\mathrm{aff}}}{\Delta t}
                \log\frac{\Delta(a_0)}{\varepsilon}
        \right).
    \]
\end{theorem}

The smallest initial covariance eigenvalue relative to $C_\star$
determines the logarithmic recovery term, while the largest
relative eigenvalue enters the step size restriction.
In particular, if $\lambda_{0,\star}^{\max}=O(1)$,
a step of order $\kappa_{\mathrm{aff}}^{-1}$ is admissible.
The proof is given in Appendix~\ref{app:proofs-global};
see also \citet{wu2026switched} for covariance recovery under
Wasserstein and Fisher--Rao geometries.

\subsection{Sharpness of the iteration bound}
\label{subsec:deterministic-sharpness}

We give a one-dimensional example attaining the quadratic conditioning
dependence in Theorem~\ref{cor:deterministic-prescribed}
for the prescribed fixed steps, showing the sharpness of the iteration bound.

\begin{theorem}[Sharpness for prescribed fixed steps]
\label{thm:disc-global-sharp}
Fix $\eta\in(0,1/2]$ and $L_0>0$.
There exist constants $T>0$ and $q\in(0,1)$ such that,
for all sufficiently large $\kappa$, there exists
an even potential $V_\kappa\in C^\infty(\R)$ satisfying
\[
    1\leq V_\kappa''\leq\kappa,\qquad
    \|V_\kappa'''\|_\infty\leq L_0,\qquad
    \kappa_{\mathrm{aff}}=\kappa_\star=\kappa.
\]
Moreover, there exists an initial mean $m_0$ such that,
when initialized with
$c_0=[V_\kappa''(m_0)]^{-1}=\kappa^{-1}$,
both the Riemannian \eqref{upd:Riem} and Bregman
\eqref{upd:KL} updates with exact Gaussian expectations
and the fixed step size $\Delta t=\eta/\kappa$ satisfy
\begin{equation}
\label{eq:disc-gap-lower-all}
    \Delta(a_n)\geq q\Delta(a_0),
    \qquad
    0\leq n\leq
    \left\lfloor\frac{T\kappa^2}{\eta}\right\rfloor.
\end{equation}
Thus both schemes require $\Omega(\kappa^2/\eta)$
iterations to reduce the objective gap below
a fixed fraction $q'<q$ of its initial value.
\end{theorem}

The potential has high-curvature regions along a prescribed
mean trajectory, separated by regions of curvature one.
The centers of these regions are chosen so that both updates
with pointwise gradients and Hessians follow the prescribed
trajectory exactly, with covariance $\kappa^{-1}$.
Gaussian concentration ensures that the actual iterates
remain close to these states. The gradient remains of the
same order as the mean, so the relative displacement of
the mean per iteration is of order $\eta/\kappa^2$.
The construction and proof are given in
Appendix~\ref{sec:disc-sharp}, with an illustration in
Figure~\ref{fig:sharp-discrete}.

\section{Global convergence of stochastic Fisher--Rao updates}
\label{sec:stochastic}

We now replace the Gaussian expectations in the Riemannian and Bregman updates by Monte Carlo estimates. The additional ingredient in the convergence analysis is a
bound on the sampling variance in the Fisher--Rao metric.

\subsection{Stochastic updates}
\label{subsec:monte-carlo-updates}

At $a=(m,C)$, draw $B\in\mathbb N$ independent samples $\xi_j\sim\N(0,\Id)$ and set $X_j=m+C^{1/2}\xi_j$.
We consider the plain Monte Carlo estimator and the sticking-the-landing (STL) estimator
\citep{roeder2017sticking} for the mean update, together with the sample average of the Hessian:
\begin{equation}
\label{eq:stochastic-estimators}
    \begin{aligned}
        \widehat g_{\mathrm{plain}} &=-\frac1B\sum_{j=1}^B\nabla V(X_j), \qquad
        \widehat H=\frac1B\sum_{j=1}^B\nabla^2V(X_j), \\
        \widehat g_{\mathrm{STL}} &=-\frac1B\sum_{j=1}^B\left[\nabla V(X_j)-C^{-1/2}\xi_j\right].
    \end{aligned}
\end{equation}
The STL estimator subtracts the Gaussian score $\nabla\log\rho_a(X_j)=-C^{-1/2}\xi_j$ from the target
score. Both mean estimators are unbiased since the Gaussian score has zero expectation. The sampled
Hessian also satisfies the curvature bounds $\alpha_PP^{-1}\preceq\widehat H\preceq\beta_PP^{-1}$ for
every $P\succ0$ and every sample realization.

Replacing the exact expectations in \eqref{upd:Riem} and \eqref{upd:KL} by these estimates gives
Algorithm~\ref{alg:stochastic-Riem}. Both sampled updates remain affine equivariant in distribution
(Proposition~\ref{prop:stochastic-affine-equivariance}).

\begin{algorithm}[ht]
\caption{Monte Carlo Fisher--Rao updates}
\label{alg:stochastic-Riem}
\begin{algorithmic}[1]
\Require Riemannian or Bregman update, plain or STL mean estimator, initial mean $m_0$, step size $\Delta t>0$, batch size $B\in\mathbb N$, iteration count $N$.
\State Initialize $C_0=(\nabla^2V(m_0))^{-1}$.
\For{$n=0,\ldots,N-1$}
    \State Draw $B$ fresh independent samples from $\N(m_n,C_n)$.
    \State Compute $\widehat g_n$ and $\widehat H_n$ using \eqref{eq:stochastic-estimators}.
    \State Apply \eqref{upd:Riem} or \eqref{upd:KL}, replacing $g(a_n)$ and $H(a_n)$ by $\widehat g_n$ and $\widehat H_n$.
\EndFor
\Ensure $(m_N,C_N)$.
\end{algorithmic}
\end{algorithm}

\subsection{Sampling variance}
\label{subsec:stl-variance}

For either mean estimator, the sampled Fisher--Rao gradient is
$\widehat{\grad}\mathcal E(a)=(-C\widehat g,C\widehat HC-C)$. Define its variance and the Hessian
variation by
\begin{equation*}
        \mathsf V(a):=\E\left[\norm{\widehat{\grad}\mathcal E(a)-\grad\mathcal E(a)}_a^2\right],\quad
        \Psi(a):=\E_{\rho_a}\left[\norm{C^{1/2}(\nabla^2V(X)-H(a))C^{1/2}}_{\Frob}^2\right].
\end{equation*}
We use the subscripts $\mathrm{plain}$ and $\mathrm{STL}$ on $\mathsf V$ to distinguish the two
estimators. By \eqref{eq:FR-metric}, the covariance component contributes exactly $\Psi(a)/(2B)$ to the
variance for both estimators. The contribution of the mean component is bounded using the Gaussian Poincar\'e inequality. We have the following final result for the variance bound.

\begin{proposition}[Sampling variance]
\label{prop:mean-estimator-variance}
    For $a=(m,C)\in\Aspace$, write $M=C^{1/2}H(a)C^{1/2}$. Then
    \begin{equation}
    \label{eq:plain-STL-variance}
            \mathsf V_{\mathrm{plain}}(a)\leq\frac1B\left(\norm M_{\Frob}^2+\frac32\Psi(a)\right),\qquad
            \mathsf V_{\mathrm{STL}}(a) \leq\frac1B\left(\norm{\Id-M}_{\Frob}^2+\frac32\Psi(a)\right).
    \end{equation}
    Moreover,
    \begin{equation*}
        \mathsf V_{\mathrm{plain}}(a)-\mathsf V_{\mathrm{STL}}(a)=\frac{2\Tr M-d}{B}.
    \end{equation*}
\end{proposition}

At the optimizer, $M=\Id$ by \eqref{eq:optimality-conditions}, so the plain variance exceeds the STL
variance by $d/B$. Away from equilibrium, STL need not reduce the variance: for a standard Gaussian
target with $C=c\Id$, the plain and STL variances are $c^2d/B$ and $(1-c)^2d/B$, respectively.

The following bound on $\Psi(a)$ uses the affine invariant condition number.

\begin{proposition}[Hessian variance under curvature bounds]
\label{prop:sharp-Hessian-variance}
    Let $v_{\mathrm{aff}}=(\kappa_{\mathrm{aff}}-1)^2/(4\kappa_{\mathrm{aff}})$. For any $a\in\Aspace$,
    $W\succ0$, and $X\sim\rho_a$,
    \begin{equation*}
        \E\left[\norm{W^{1/2}(\nabla^2V(X)-H(a))W^{1/2}}_{\Frob}^2\right]\leq v_{\mathrm{aff}}\norm{W^{1/2}H(a)W^{1/2}}_{\Frob}^2.
    \end{equation*}
    In particular,
    \begin{equation}
    \label{eq:sharp-Psi-curvature}
        \Psi(a)\leq v_{\mathrm{aff}}\norm{C^{1/2}H(a)C^{1/2}}_{\Frob}^2\leq 2v_{\mathrm{aff}}d+4v_{\mathrm{aff}}\norm{\grad\mathcal E(a)}_a^2.
    \end{equation}
    At the optimizer,
    \begin{equation*}
        \Psi(a_\star)\leq d v_{\mathrm{aff}},\qquad \frac{\Psi(a_\star)}{2B}\leq\mathsf V_{\mathrm{STL}}(a_\star)\leq\frac{3\Psi(a_\star)}{2B}.
    \end{equation*}
    Moreover, the bound $\Psi(a_\star)\leq d v_{\mathrm{aff}}$ is sharp: for every $d\geq1$ and $\kappa>1$, there
    is a family of smooth strongly convex potentials with $a_\star=(0,\Id)$ and
    $\kappa_{\mathrm{aff}}=\kappa$ for which $\Psi(a_\star)$ approaches $d(\kappa-1)^2/(4\kappa)$.
\end{proposition}

The proofs of Propositions~\ref{prop:mean-estimator-variance} and~\ref{prop:sharp-Hessian-variance} are
given in Appendix~\ref{app:stochastic-variance}.
As a particular example, consider a Gaussian target with mean $\mu$ and precision $Q$. For this example, the Hessian variation vanishes. The
initialization in Algorithm~\ref{alg:stochastic-Riem} gives $C_0=Q^{-1}$. Whenever $C_n=Q^{-1}$, each
sampled Hessian equals $Q$ and each STL mean sample equals $-Q(X_j-\mu)+Q(X_j-m_n)=-Q(m_n-\mu)$. Both STL
updates therefore preserve $C_n=Q^{-1}$ and satisfy $m_{n+1}-\mu=(1-\Delta t)(m_n-\mu)$ independently of
the samples. There is no variance. For non-Gaussian targets, the two-sided estimate in
Proposition~\ref{prop:sharp-Hessian-variance} relates the remaining STL variance at equilibrium to the
Hessian variation.

\subsection{Global convergence and oracle complexity}
\label{subsec:stochastic-global}

\begin{theorem}[Convergence with a fixed batch size]
\label{thm:stochastic-fixed-batch}
    Under Assumption~\ref{assump:logconcave-smooth}, use Algorithm~\ref{alg:stochastic-Riem} with either
    update and either mean estimator. Set $\Delta t=(8\kappa_{\mathrm{aff}})^{-1}$ and take a fixed
    integer batch size $B\geq4\kappa_{\mathrm{aff}}$. Then
    \begin{equation}
    \label{eq:stochastic-fixed-batch-rate}
        \E[\Delta(a_n)]\leq e^{-n/(16\kappa_{\mathrm{aff}}^2)}\Delta_0+\frac{7d}{32B}
        \begin{cases}
            (\kappa_{\mathrm{aff}}+1)^2,&\text{plain},\\
            (\kappa_{\mathrm{aff}}-1)^2,&\text{STL},
        \end{cases}
        \qquad n\geq0.
    \end{equation}
    In particular, for $0<\varepsilon<\Delta_0$, choosing
    \begin{equation*}
        B=\left\lceil4\kappa_{\mathrm{aff}}\left(1+\frac{\kappa_{\mathrm{aff}}d}{2\varepsilon}\right)\right\rceil,\qquad
        N=\left\lceil16\kappa_{\mathrm{aff}}^2\log\frac{2\Delta_0}{\varepsilon}\right\rceil
    \end{equation*}
    gives $\E[\Delta(a_N)]\leq\varepsilon$. Counting the initial Hessian evaluation as one
    gradient--Hessian evaluation pair, the total number of pairs is $1+NB$, of order
    \begin{equation*}
        O\left[\left(\kappa_{\mathrm{aff}}^3+\frac{\kappa_{\mathrm{aff}}^4d}{\varepsilon}\right)\log\frac{2\Delta_0}{\varepsilon}\right].
    \end{equation*}
\end{theorem}

\begin{proof}
    Let $(\mathcal F_n)_{n\geq0}$ be the filtration generated by
    the initialization and all Gaussian samples drawn before iteration 
    $n$. Then $a_n$ is $\mathcal F_n$-measurable.
    By Proposition~\ref{prop:stochastic-affine-equivariance},
    we work in $P$-normalized coordinates with $P=P_{\mathrm{aff}}$.
    The sampled Hessians satisfy the uniform curvature bounds for every
    sample realization. Since the initialization satisfies
    $\beta_P^{-1}\Id\preceq C_0\preceq\alpha_P^{-1}\Id$ and
    $\Delta t=(8\kappa_{\mathrm{aff}})^{-1}$,
    Lemma~\ref{lem:prescribed-covariance-descent} gives
    $(2\beta_P)^{-1}\Id\preceq C_n\preceq\alpha_P^{-1}\Id$.
    By Lemma~\ref{lem:FR-weighted-gradient-domination},
    \begin{equation}
    \label{eq:stochastic-main-gradient-domination}
        \norm{\grad\mathcal E(a_n)}_{a_n}^2
        \geq\kappa_{\mathrm{aff}}^{-1}\Delta(a_n).
    \end{equation}

    Applying Lemma~\ref{lem:sampled-one-step} conditionally on
    $\mathcal F_n$ with $\kappa_P=\kappa_{\mathrm{aff}}$ and
    $\kappa_{\mathrm{aff}}\Delta t=1/8$ gives, for either update,    \begin{equation}
    \label{eq:stochastic-main-descent}
            \E[\Delta(a_{n+1})\mid\mathcal F_n]\leq \Delta(a_n)-\frac{3\Delta t}{4}\norm{\grad\mathcal E(a_n)}_{a_n}^2 +\kappa_{\mathrm{aff}}\Delta t^2\left(\mathsf V(a_n)+\frac{\Psi(a_n)}{4B}\right).
    \end{equation}
    Write $M_n=C_n^{1/2}H(a_n)C_n^{1/2}$. By \eqref{eq:FR-gradient-norm},
    \[
            \norm{\Id-M_n}_{\Frob}^2
            \leq2\norm{\grad\mathcal E(a_n)}_{a_n}^2,\quad
            \norm{M_n}_{\Frob}^2
            \leq2d+2\norm{\Id-M_n}_{\Frob}^2
            \leq2d+4\norm{\grad\mathcal E(a_n)}_{a_n}^2.
    \]
    Together with \eqref{eq:plain-STL-variance} and \eqref{eq:sharp-Psi-curvature}, this gives
    \begin{equation*}
        B\mathsf V(a_n)+\frac14\Psi(a_n)\leq(4+7v_{\mathrm{aff}})\norm{\grad\mathcal E(a_n)}_{a_n}^2+\frac{7d}{2}
        \begin{cases}
            1+v_{\mathrm{aff}},&\text{plain},\\
            v_{\mathrm{aff}},&\text{STL}.
        \end{cases}
    \end{equation*}
    Since $v_{\mathrm{aff}}\leq\kappa_{\mathrm{aff}}/4$ and $B\geq4\kappa_{\mathrm{aff}}$, we have
    \begin{equation*}
        \frac{\kappa_{\mathrm{aff}}\Delta t(4+7v_{\mathrm{aff}})}{B}\leq\frac1{8\kappa_{\mathrm{aff}}}+\frac7{128}<\frac14.
    \end{equation*}
    Substituting into \eqref{eq:stochastic-main-descent} and using
    \eqref{eq:stochastic-main-gradient-domination} gives
    \begin{equation*}
        \E[\Delta(a_{n+1})\mid\mathcal F_n]\leq\left(1-\frac1{16\kappa_{\mathrm{aff}}^2}\right)\Delta(a_n)+\frac{7d}{128\kappa_{\mathrm{aff}}B}
        \begin{cases}
            1+v_{\mathrm{aff}},&\text{plain},\\
            v_{\mathrm{aff}},&\text{STL}.
        \end{cases}
    \end{equation*}
    Taking expectations and summing the geometric series, the residual term is at most
    $7\kappa_{\mathrm{aff}}d(1+v_{\mathrm{aff}})/(8B)$ for plain sampling and
    $7\kappa_{\mathrm{aff}}d v_{\mathrm{aff}}/(8B)$ for STL. Substituting the definition of
    $v_{\mathrm{aff}}$ proves \eqref{eq:stochastic-fixed-batch-rate}. The prescribed $N$ makes its first
    term at most $\varepsilon/2$, while $B\geq2\kappa_{\mathrm{aff}}^2d/\varepsilon$ and
    $(\kappa_{\mathrm{aff}}+1)^2\leq4\kappa_{\mathrm{aff}}^2$ make the second term at most
    $7\varepsilon/16$, which proves the claimed oracle complexity.
\end{proof}

The exponential decay term in \eqref{eq:stochastic-fixed-batch-rate} has the same quadratic dependence on \(\kappa_{\mathrm{aff}}\) as in the exact-expectation analysis. STL improves the fixed-batch guarantee through the residual floor: it replaces \((\kappa_{\mathrm{aff}}+1)^2\) by \((\kappa_{\mathrm{aff}}-1)^2\). For Gaussian targets where $\kappa_\mathrm{aff} = 1$, the STL residual term vanishes.

\section{Refined local convergence estimates}
\label{sec:local}

In this section, we study the Fisher--Rao flow near the optimal Gaussian through
its linearization. The resulting spectral bounds give local
convergence rates for the flow and both discretizations. We
then establish a sufficient neighborhood for the nonlinear
rates and construct examples showing sharp dependence on
conditioning and dimension.

\subsection{Local spectral bounds}
\label{subsec:local-linearization}

Throughout this section, we work in $C_\star$-normalized
coordinates, so that $a_\star=(0,\Id)$. For perturbations
$(u,X),(v,Y)\in\R^d\times\Sym(d)$, the Fisher--Rao inner
product at the optimizer is
\begin{equation}
\label{eq:local-equilibrium-norms}
    \inner{(u,X)}{(v,Y)}_\star
    :=u^\top v+\frac12\Tr(XY),
    \qquad
    \norm{(u,X)}_\star^2
    =\norm u^2+\frac12\norm X_{\Frob}^2.
\end{equation}
Write the flow as $\dot a_t=\mathcal F(a_t)$, where
\[
    \mathcal F(m,C)
    =\bigl(Cg(m,C),\,C-CH(m,C)C\bigr),
\]
and define $\mathcal L_\star:=-\mathrm D\mathcal F(a_\star)$.
The linearized equation is hence
$\dot\xi_t=-\mathcal L_\star\xi_t$.

At the optimizer, the generator is the Hessian of
$\mathcal E$ represented in the fixed inner product
\eqref{eq:local-equilibrium-norms}. Its quadratic form is
\begin{equation}
\label{eq:local-quadratic-form-mechanism}
\begin{aligned}
    Q_\star(u,X)
    &:=\inner{\mathcal L_\star(u,X)}{(u,X)}_\star\\
    &=\frac14\E\left[
        (2u+XZ)^\top\nabla^2V(Z)(2u+XZ)
      \right]+\frac14\norm X_{\Frob}^2, \qquad Z\sim\N(0,\Id).
\end{aligned}
\end{equation}

Let $\gamma_\star$ and $\Lambda_\star$ denote the smallest
and largest eigenvalues of $\mathcal L_\star$, respectively. The former determines
the slowest decay of the linearized flow, while the latter
restricts stable step sizes for the discretizations.

\begin{theorem}[Local spectral bounds]
\label{thm:local-linearized-generator}
Set $L_\star=\log(e\kappa_\star)$. The operator $\mathcal{L}_\star$ is positive definite and self-adjoint in $\langle\cdot, \cdot\rangle_\star$, and its extreme eigenvalues satisfy
\begin{equation}
\label{eq:local-gap-complexity}
    \gamma_\star^{-1}
    \lesssim
    \min\left\{
        \sqrt{\kappa_\star},
        L_\star+\sqrt{dL_\star}
    \right\},
    \qquad
    \Lambda_\star
    \lesssim
    \min\left\{
        \beta_\star,
        L_\star+\sqrt{dL_\star}
    \right\}.
\end{equation}
Moreover,
\begin{equation}
\label{eq:local-global-spectral-comparison}
    \gamma_\star\geq\alpha_\star
    \geq\kappa_{\mathrm{aff}}^{-1},
    \qquad
    \Lambda_\star\leq\beta_\star
    \leq\kappa_{\mathrm{aff}}.
\end{equation}
For every non-Gaussian target, $\gamma_\star>\alpha_\star$.
For a Gaussian target, $\mathcal L_\star=\Id$.
\end{theorem}

Consequently, the local spectral condition number satisfies
\begin{equation}
\label{eq:local-spectral-condition}
    \chi_\star:=\frac{\Lambda_\star}{\gamma_\star}
    \lesssim\min\{\kappa_\star,L_\star^2+dL_\star\}.
\end{equation}

The proof of Theorem~\ref{thm:local-linearized-generator} is given in
Appendix~\ref{app:local-spectrum}. Since $\mathcal L_\star$ is
self-adjoint in $\inner{\cdot}{\cdot}_\star$ with smallest eigenvalue
$\gamma_\star$, every solution of the linearized flow
$\dot\xi_t=-\mathcal L_\star\xi_t$ satisfies
$\norm{\xi_t}_\star\leq e^{-\gamma_\star t}\norm{\xi_0}_\star$.
The quadratic part of $\Delta(a_\star+\xi)$, namely
$\Delta_{\mathrm{lin}}(\xi):=\frac12\inner{\mathcal L_\star\xi}{\xi}_\star$,
satisfies
$\Delta_{\mathrm{lin}}(\xi_t)\leq e^{-2\gamma_\star t}\Delta_{\mathrm{lin}}(\xi_0)$.
Section~\ref{subsec:local-deterministic} establishes corresponding rates
for the nonlinear flow and its discretizations.

\begin{remark}[Comparison with preconditioned Bures--Wasserstein flow]
\label{rem:local-BW-comparison}
In the original coordinates, the Bures--Wasserstein flow with
fixed preconditioner $C_\star$ is
\[
        \frac{\dd m_t}{\dd t}=C_\star g(a_t),\qquad
        \frac{\dd C_t}{\dd t} =2C_\star-C_\star H(a_t)C_t
                         -C_tH(a_t)C_\star,
\]
which is the standard Bures--Wasserstein gradient flow in
$C_\star$-normalized coordinates.
The linearized eigenvalues of the two flows, ordered increasingly,
satisfy
\[
    \lambda_j^{\mathrm{FR}}
    \leq\lambda_j^{\mathrm{BW},C_\star}
    \leq2\lambda_j^{\mathrm{FR}},
    \qquad j=1,\ldots,d+\frac{d(d+1)}2.
\]
Thus Fisher--Rao achieves comparable local rates without requiring
$C_\star$ as an input.
The proof is given in Appendix~\ref{app:local-spectrum}.
\end{remark}

\subsection{Local convergence of the flow and discretizations}
\label{subsec:local-deterministic}

The linearized rates carry over to the nonlinear flow and both
discretizations once the objective gap is small. A sufficient
condition is
\begin{equation}
\label{eq:local-main-threshold}
    \Delta(a_0)\leq\delta_{\mathrm q},
    \qquad
    \delta_{\mathrm q}
    :=c_0\frac{\alpha_\star\gamma_\star^2}{\beta_\star^2},
\end{equation}
where $c_0>0$ is a numerical constant. The sublevel set
$\{\Delta\leq\delta_{\mathrm q}\}$ is forward invariant under the flow
and under both updates with the step size below; see
Appendix~\ref{app:local-objective-proof}.

\begin{corollary}[Local convergence of the flow]
\label{cor:local-continuous-linearized}
If \eqref{eq:local-main-threshold} holds, then
\[
    \Delta(a_t)\leq e^{-\gamma_\star t}\Delta(a_0),
    \qquad t\geq0.
\]
Moreover, for every $0<\rho<2\gamma_\star$, there exists
a target-dependent $\delta(\rho)>0$ such that
$\Delta(a_0)\leq\delta(\rho)$ implies
\[
    \Delta(a_t)\leq e^{-\rho t}\Delta(a_0),
    \qquad t\geq0.
\]
\end{corollary}

The first bound holds on the explicit sublevel set
\eqref{eq:local-main-threshold}, but its exponent $\gamma_\star$ is half
the linearized exponent $2\gamma_\star$. The second recovers every
exponent below $2\gamma_\star$ on a smaller, target-dependent sublevel
set, and no larger exponent is possible
(Appendix~\ref{app:local-joint-proof}). By
Theorem~\ref{thm:local-linearized-generator}, every non-Gaussian target
has $2\gamma_\star>2\alpha_\star\geq2/\kappa_{\mathrm{aff}}$, so the
asymptotic local exponent strictly improves the global exponent in
\eqref{eq:continuous-Hessian-init-rate}. For Gaussian targets,
$\kappa_{\mathrm{aff}}=\gamma_\star=\Lambda_\star=1$, and both exponents
equal $2$.

\begin{corollary}[Local convergence of the updates]
\label{cor:deterministic-prescribed-local}
Use either update \eqref{upd:Riem} or \eqref{upd:KL}
with exact Gaussian expectations and
$\Delta t=(2\Lambda_\star)^{-1}$.
If \eqref{eq:local-main-threshold} holds, then
\[
    \Delta(a_n)
    \leq\left(1-\frac1{8\chi_\star}\right)^n
        \Delta(a_0),
    \qquad n\geq0.
\]
\end{corollary}

The explicit bounds in both corollaries follow from
Proposition~\ref{lem:local-quantitative-threshold}, and the second
assertion of Corollary~\ref{cor:local-continuous-linearized} follows
from a second-order expansion at $a_\star$; the proofs are in
Appendix~\ref{app:local-objective-proof}. The threshold
\eqref{eq:local-main-threshold} holds whenever
$\Delta(a_0)\leq c_1\kappa_\star^{-5/2}$, and hence whenever
$\Delta(a_0)\leq c_1\kappa_{\mathrm{aff}}^{-5}$, for a numerical
constant $c_1>0$. Since $\Lambda_\star\leq\kappa_{\mathrm{aff}}$, the
local step size $(2\Lambda_\star)^{-1}$ is no smaller than the global
step size $(2\kappa_{\mathrm{aff}})^{-1}$ of
Theorem~\ref{cor:deterministic-prescribed}.

Combining the corollaries with \eqref{eq:local-gap-complexity} and
\eqref{eq:local-spectral-condition} proves
Theorem~\ref{thm:intro-local}. At fixed dimension, a fixed-factor
reduction of the objective gap takes $O(L_\star)$ time for the flow and
$O(L_\star^2)$ iterations for the updates.

\subsection{Sharpness of the local rates}
\label{subsec:local-sharpness}

The following theorem shows that the spectral bounds in
Theorem~\ref{thm:local-linearized-generator} are sharp
in two regimes of joint growth of dimension and conditioning.

\begin{theorem}[Sharp local spectral rates]
\label{thm:local-joint-sharp}
Let $K\geq1$ and write $L_K=\log(eK)$.
In both parts below, the potentials belong to
$C^\infty(\R^d)$, satisfy
Assumption~\ref{assump:logconcave-smooth}, and have
$a_\star=(0,\Id)$ and $\kappa_\star\leq K$.

\begin{enumerate}[label=\textup{(\roman*)},leftmargin=*]
    \item \emph{Dimension-dependent bounds.}
    For every fixed $\delta\in(0,1)$, all sufficiently
    large $K$, and every $1\leq d\leq K^{1-\delta}$,
    there exists a potential such that
    \[
        \gamma_\star^{-1}\asymp_\delta\Lambda_\star
        \asymp_\delta L_K+\sqrt{dL_K}.
    \]
    Moreover, $L_\star\asymp_\delta L_K$.

    \item \emph{Dimension-independent bounds.}
    There exists a numerical constant $c_{\mathrm{dim}}>0$
    such that, for all sufficiently large $K$ and every
    $d\geq c_{\mathrm{dim}}K$, there exists a potential
    such that
    \[
        \gamma_\star^{-1}\asymp\Lambda_\star
        \asymp\beta_\star\asymp\sqrt{\kappa_\star},
        \qquad
        \kappa_\star\asymp\kappa_{\mathrm{aff}}^2
        \asymp K.
    \]
\end{enumerate}
\end{theorem}

For small dimensions in part (i), we adapt the
one-dimensional curvature bump of
\citet[Theorem~5.7]{chen2023sampling} and extend it
by independent standard Gaussian coordinates.
For larger dimensions in part (i) and for part (ii),
we construct potentials with curvature concentrated
near a shell in the tail of the optimal Gaussian.
A covariance-only perturbation moves samples across
the shell, while a suitable accompanying mean perturbation
nearly cancels the normal component of this displacement.
The corresponding Rayleigh quotients of
\eqref{eq:local-quadratic-form-mechanism} are comparable
to $\Lambda_\star$ and $\gamma_\star$, respectively.
The shell construction is illustrated in
Figure~\ref{fig:sharp-local} in
Appendix~\ref{app:local-joint-proof}.

The Riemannian update linearizes in the Fisher--Rao inner product
\eqref{eq:local-equilibrium-norms}, whereas the Bregman update
linearizes in the weighted inner product
\begin{equation}
\label{eq:local-KL-inner-product}
    \inner{(u,X)}{(v,Y)}_{\star,\Delta t}
    :=u^\top v+\frac{1+\Delta t}{2}\Tr(XY),
\end{equation}
with induced norm $\norm{\cdot}_{\star,\Delta t}$.
The linearized maps and their spectral properties are given in
Proposition~\ref{thm:local-asymptotic-rates}.

\begin{corollary}[Sharp local fixed-step iteration counts]
\label{cor:local-fixed-step-sharp}
For the examples constructed in the proof of
Theorem~\ref{thm:local-joint-sharp}, write
\[
    \tau=
    \begin{cases}
        L_K+\sqrt{dL_K},&\text{in the first range (i)},\\
        \sqrt{\kappa_\star},&\text{in the second range (ii)}.
    \end{cases}
\]
For either update $s\in\{\mathrm R,\mathrm{KL}\}$,
let $J_{s,\Delta t}
=\mathrm D\Phi_{s,\Delta t}(a_\star)$,
and write $\operatorname{spr}$ for spectral radius.
Then
\[
    1-
    \inf_{\substack{\Delta t>0\\
         \operatorname{spr}(J_{s,\Delta t})<1}}
    \operatorname{spr}(J_{s,\Delta t})
    \asymp\tau^{-2}.
\]
Thus, for the linearized iteration, the best stable constant step 
requires $\Theta(\tau^2\log(1/\varepsilon))$ iterations in
the worst initial direction for a norm reduction
by $\varepsilon\in(0,1/2]$.
The norms are $\norm{\cdot}_\star$ for the Riemannian
update and $\norm{\cdot}_{\star,\Delta t}$ for the
Bregman update. In the first range, the implicit constants may depend on $\delta$.
In the second range, the count is
$\Theta(\kappa_{\mathrm{aff}}^2 \log(1/\varepsilon))$.
\end{corollary}

The proofs of Theorem~\ref{thm:local-joint-sharp} and
Corollary~\ref{cor:local-fixed-step-sharp} are given in
Appendix~\ref{app:local-joint-proof}.

\begin{remark}[Step size and stability]
\label{rem:constant-step-stability}
For the examples in Corollary~\ref{cor:local-fixed-step-sharp},
stability of either linearized
update requires $\Delta t = O(\tau^{-1})$.
Hence no positive step size independent of conditioning
is locally stable uniformly over these examples.
\end{remark}

\section{Numerical experiments}
\label{sec:numerics}

We first examine the effect of coordinate anisotropy on the Fisher--Rao
flow and its two discretizations. We then consider an intrinsically
ill-conditioned target to illustrate the difference between the global
and local convergence rates. Finally, we compare the two stochastic
updates, with and without STL, in terms of convergence and
computational cost. Throughout, we measure convergence to the optimal
Gaussian by the objective gap $\Delta(a)$. The simulation code is available at
\url{https://github.com/zheyuanlai/gvi-fisher-rao}.

\subsection{Affine invariance}

We first consider Gaussian targets, for which the anisotropy can be
removed entirely by an affine transformation. This allows us to isolate
the effect of coordinate anisotropy on the Fisher--Rao and
Bures--Wasserstein (BW) flows. Let
\[
    V_\kappa(x)=\tfrac12 x^\top Q_\kappa x,\qquad
    Q_\kappa=\diag(\kappa^{-1},1),\qquad \kappa\geq1.
\]
The optimal covariance is $C_\star=Q_\kappa^{-1}$. Thus the condition
number in the original coordinates is $\kappa_I=\kappa$, whereas
$\kappa_{\mathrm{aff}}=\kappa_\star=1$ for every $\kappa$.
To compare the covariance dynamics, we initialize both flows with
\[
    m_0=0,\qquad C_0=\diag(\kappa/2,1).
\]
In $C_\star$-normalized coordinates, the initial mean is zero and the
initial covariance is $\diag(1/2,1)$, independently of $\kappa$.
By affine invariance (Proposition~\ref{prop:affine-equivariance}),
the Fisher--Rao trajectories for different $\kappa$ therefore coincide
in these coordinates.

For both flows, $m_t=0$ and $C_t=\diag(\kappa r_t,1)$ for a scalar
$r_t$ with $r_0=1/2$.
The solutions for the Fisher--Rao flow \eqref{ODEs:NG} and the standard BW flow $\dot m_t=g(a_t)$,
$\dot C_t=2\Id-H(a_t)C_t-C_tH(a_t)$ \citep{lambert2022variational} are
\[
    r_t^{\mathrm{FR}}=\frac{1}{1+e^{-t}},\qquad
    r_t^{\mathrm{BW}}=1-\frac12e^{-2t/\kappa},
\]
and the normalized objective gap in either case is
\[
    \frac{\Delta(a_t)}{\Delta_0}
    =\frac{r_t-1-\log r_t}{\log 2-\frac12}.
\]
Since $r-1-\log r\sim(r-1)^2/2$ as $r\to1$, the asymptotic decay
exponents of the objective gap are $2$ and $4/\kappa$, respectively.
Figure~\ref{fig:numerics-synthetic}(a) shows the trajectories for
$\kappa=1,10,100$. For the isotropic target ($\kappa=1$), the BW flow has twice the
asymptotic decay exponent of the Fisher--Rao flow for this covariance
perturbation, consistent with the factor two in
Remark~\ref{rem:local-BW-comparison}. As $\kappa$ increases, however, the BW flow slows down,
while the Fisher--Rao trajectory remains unchanged.

We next examine the same property for non-Gaussian targets and after
time discretization. We consider the separable potential
\begin{equation}
\label{eq:numerics-logcosh-potential}
    V_0(z)=\sum_{i=1}^d\left[
        \frac{\nu_i}{2}z_i^2+\log\cosh(z_i-b_i)\right],
\end{equation}
where $d=50$, the $\nu_i$ are geometrically spaced between $10^{-2}$ and
$1$, and the $b_i$ are equally spaced in $[-1/2,1/2]$.
This potential satisfies Assumption~\ref{assump:logconcave-smooth},
and its separable structure permits accurate evaluation of the Gaussian
expectations by one-dimensional quadrature.

Let $(\bar m,\bar C)$ denote its optimal Gaussian and set
\[
    V_A(x)=V_0(\bar m+\bar C^{1/2}U^\top A^{-1}x),
\]
where $U$ is a fixed orthogonal matrix obtained by QR factorization of
a standard Gaussian random matrix, and $A$ is diagonal with entries
geometrically spaced from $s$ to $1$, for $s\in\{1,10,100\}$.
The transformation mixes the separable coordinates and varies their
scaling without changing either $\kappa_{\mathrm{aff}}$ or $\kappa_\star$.
The optimal Gaussian for $V_A$ is $\N(0,AA^\top)$. We initialize
all methods at $(m_0,C_0)=(2Ae_1,AA^\top)$, which is $(2e_1,\Id)$
in $C_\star$-normalized coordinates for every $s$, and compare the two
Fisher--Rao updates with the Bures--Wasserstein forward--backward
scheme (BW--FB) of \citet{diao2023forward}. We use the same step size
$\Delta t=0.5$ for all methods and all $s$, and evaluate the Gaussian expectations using
192-point Gauss--Hermite quadrature for each coordinate $z_i$, which
is a scalar Gaussian under $\rho_a$.

Figure~\ref{fig:numerics-synthetic}(b) shows that the normalized
objective gaps for each Fisher--Rao update coincide across the three
transformations to numerical precision, as predicted by
Proposition~\ref{prop:affine-equivariance}. In contrast, BW--FB
converges increasingly slowly as $s$ grows. For $s=1$, we have
$C_\star=\Id$, so BW--FB is already preconditioned by $C_\star$ and
converges at a rate comparable to the Riemannian update. At this step
size, the Bregman update is slightly slower than the Riemannian update.
The affine invariance of the
flow is thus retained by both Fisher--Rao discretizations, which is
advantageous when the ill-conditioning comes from coordinate
anisotropy.

\pgfplotsset{
  gviRiemannian/.style={gviblue,solid,mark=none,line width=1.05pt},
  gviBregman/.style={gvired,dashed,mark=none,line width=1.05pt},
  gviBWFB/.style={gvigreen,densely dotted,mark=none,line width=1.1pt},
  gviPlain/.style={mark=o,mark size=1.5pt,
    mark options={solid,fill=white}},
  gviCompact/.style={
    width=0.36\linewidth,height=4.25cm,scale only axis,
    xlabel style={font=\footnotesize},ylabel style={font=\footnotesize},
    tick label style={font=\scriptsize},title style={font=\footnotesize},
    legend style={font=\scriptsize,draw=none,fill=white,
      fill opacity=0.94,text opacity=1,inner sep=2pt,
      cells={anchor=west}},
    grid=major,grid style={black!10},
    axis line style={black!60},tick style={black!60},
    line width=0.85pt,unbounded coords=jump,
    ymode=log,log basis y=10,
    xmin=0,enlargelimits=false,
  },
}

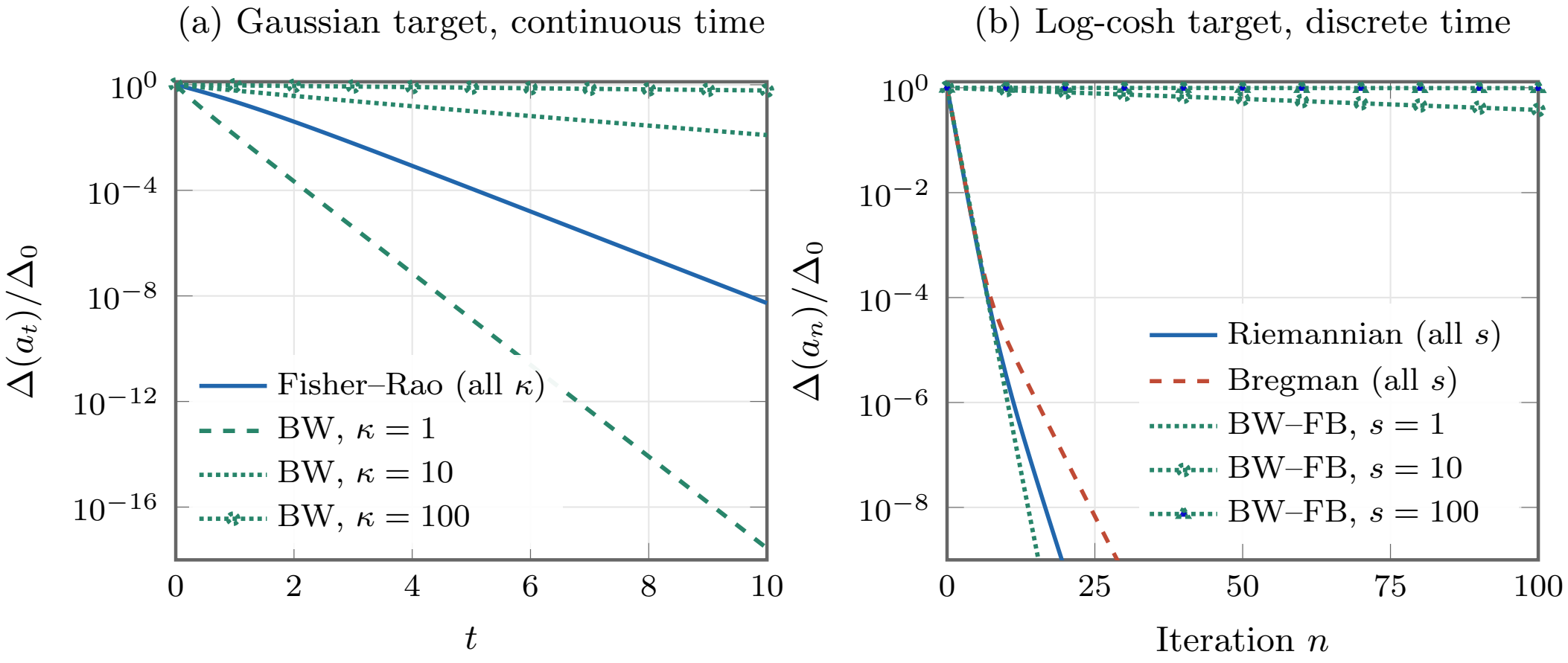
\begin{figure}[!htbp]
    \centering
    \pgfplotstableread[col sep=comma]{figures/affine_invariance_a.csv}\gviGaussian
    \pgfplotstableread[col sep=comma]{figures/affine_invariance_b.csv}\gviLogcosh
    \begin{tikzpicture}
    \begin{groupplot}[
        group style={group size=2 by 1,horizontal sep=16mm},gviCompact]
    \nextgroupplot[
        title={(a) Gaussian target, continuous time},xlabel={$t$},
        ylabel={$\Delta(a_t)/\Delta_0$},
        xmax=10,ymin=1e-18,ymax=1.3,
        xtick={0,2,4,6,8,10},ytick={1e-16,1e-12,1e-8,1e-4,1},
        legend style={at={(0.02,0.02)},anchor=south west}]
    \addplot+[gviRiemannian] table[x=t,y=fr] {\gviGaussian};
    \addlegendentry{Fisher--Rao (all $\kappa$)}
    \addplot+[gviBWFB,dashed] table[x=t,y=bw_kappa1] {\gviGaussian};
    \addlegendentry{BW, $\kappa=1$}
    \addplot+[gviBWFB] table[x=t,y=bw_kappa10] {\gviGaussian};
    \addlegendentry{BW, $\kappa=10$}
    \addplot+[gviBWFB,mark=o,mark size=1.3pt,mark repeat=50]
        table[x=t,y=bw_kappa100] {\gviGaussian};
    \addlegendentry{BW, $\kappa=100$}

    \nextgroupplot[
        title={(b) Log-cosh target, discrete time},xlabel={Iteration $n$},
        ylabel={$\Delta(a_n)/\Delta_0$},
        xmax=100,ymin=1e-9,ymax=1.3,
        xtick={0,25,50,75,100},ytick={1e-8,1e-6,1e-4,1e-2,1},
        legend style={at={(0.97,0.03)},anchor=south east}]
    \addplot+[gviRiemannian] table[x=n,y=riemannian] {\gviLogcosh};
    \addlegendentry{Riemannian (all $s$)}
    \addplot+[gviBregman] table[x=n,y=bregman] {\gviLogcosh};
    \addlegendentry{Bregman (all $s$)}
    \addplot+[gviBWFB] table[x=n,y=bwfb_s1] {\gviLogcosh};
    \addlegendentry{BW--FB, $s=1$}
    \addplot+[gviBWFB,mark=o,mark size=1.3pt,mark repeat=10]
        table[x=n,y=bwfb_s10] {\gviLogcosh};
    \addlegendentry{BW--FB, $s=10$}
    \addplot+[gviBWFB,mark=triangle*,mark size=1.4pt,mark repeat=10]
        table[x=n,y=bwfb_s100] {\gviLogcosh};
    \addlegendentry{BW--FB, $s=100$}
    \end{groupplot}
    \end{tikzpicture}
    \caption{Effect of coordinate anisotropy on the normalized objective gap.
    (a) Fisher--Rao and BW flows for Gaussian targets with $\kappa=1,10,100$.
    (b) Riemannian, Bregman, and BW--FB updates for affine transformations
    of \eqref{eq:numerics-logcosh-potential} with $s=\operatorname{cond}(A)=1,10,100$.}
    \label{fig:numerics-synthetic}
\end{figure}

\subsection{Global and local convergence rates}

The preceding examples vary target anisotropy to illustrate the benefits of affine invariance. We now consider an intrinsically
ill-conditioned target, with large $\kappa_{\mathrm{aff}}$,
to illustrate the separation between the global rate of
Section~\ref{sec:continuous} and the local rate of
Section~\ref{sec:local}.
We use a Gaussian-shaped variant of the one-dimensional curvature bump
in Appendix~\ref{app:local-joint-proof}, for which the Gaussian expectations
and the local spectral gap can be computed analytically. For $b>1$,
define $V_b$ by
\begin{equation}
\label{eq:numerics-bump-potential}
    V_b''(x)=b^{-2}+A_b e^{-b^2(x-b)^2/2},\qquad
    A_b=(1-b^{-2})\sqrt{1+b^2}\cdot
        e^{b^4/[2(1+b^2)]}.
\end{equation}
By construction, $\E[V_b''(Z)]=1$ for $Z\sim\N(0,1)$. Choosing the
linear term of $V_b$ so that $\E[V_b'(Z)]=0$ gives $a_\star=(0,1)$ by
\eqref{eq:optimality-conditions}. The curvature bounds are
$\alpha_\star=b^{-2}$ and $\beta_\star=b^{-2}+A_b$, so
\[
    \kappa_{\mathrm{aff}}=\kappa_\star
    =1+b^2A_b\asymp b^3e^{b^2/2}.
\]
In the orthonormal tangent coordinates $(u,X/\sqrt2)$,
\eqref{eq:local-quadratic-form-mechanism} gives
\[
    \mathcal L_\star=\begin{pmatrix}
        1 & M_1/\sqrt2\\
        M_1/\sqrt2 & (1+M_2)/2
    \end{pmatrix},\qquad M_j=\E[Z^jV_b''(Z)],\quad j=1,2.
\]
Completing the square in the product of the Gaussian density and the
curvature bump gives
\[
    M_1=(1-b^{-2})\frac{b^3}{1+b^2},\qquad
    M_2=b^{-2}+(1-b^{-2})
        \left[\frac{b^6}{(1+b^2)^2}+\frac1{1+b^2}\right].
\]
It follows that $\Tr(\mathcal L_\star)\sim b^2/2$ and
$\det(\mathcal L_\star)\to1$ as $b\to\infty$. Hence
\[
    \gamma_\star^{-1}\sim\Lambda_\star\sim\log\kappa_\star,
    \qquad \chi_\star\sim\log^2\kappa_\star.
\]
Thus, in dimension one, this family attains the logarithmic
dependence on $\kappa_\star$ in Theorem~\ref{thm:intro-local}.

We take $b=4$ and integrate \eqref{ODEs:NG} from $m_0=b$ (at the
curvature bump) and
$m_0=-3b\sqrt{\kappa_\star}$ (far from equilibrium), with $c_0=\beta_\star^{-1}$ in both cases.
This covariance equals $[V_b''(b)]^{-1}$, so the bound
\eqref{eq:continuous-Hessian-init-rate} applies to both initializations.
Here $\kappa_{\mathrm{aff}}=\kappa_\star\approx1.15\times10^5$.
The Gaussian expectations are evaluated analytically, and the flow is
integrated in $(m,\log c)$ using the DOP853 solver in SciPy with relative and
absolute tolerances $10^{-12}$ and $10^{-14}$, respectively, and a maximum
integration step of $0.5$. In addition to the objective gap, we plot
its instantaneous decay exponent
\[
    -\frac{\dd}{\dd t}\log\Delta(a_t)
    =\frac{\norm{\grad\mathcal E(a_t)}_{a_t}^2}{\Delta(a_t)}.
\]

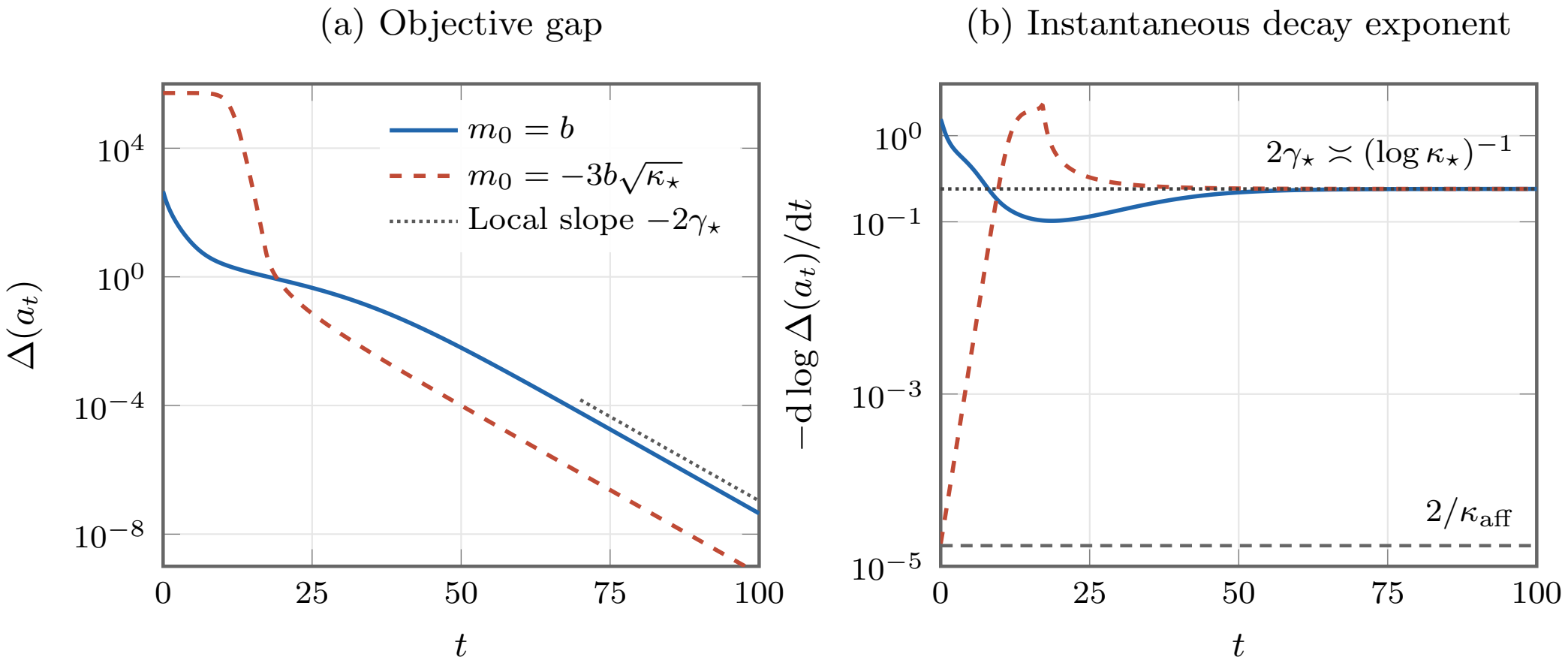
\begin{figure}[!htbp]
    \centering
    \pgfplotstableread[col sep=comma]{figures/global_local_rates.csv}\gviRates
    \begin{tikzpicture}
    \begin{groupplot}[
        group style={group size=2 by 1,horizontal sep=16mm},gviCompact]
    \nextgroupplot[
        title={(a) Objective gap},xlabel={$t$},ylabel={$\Delta(a_t)$},
        xmax=100,ymin=1e-9,ymax=1e6,
        xtick={0,25,50,75,100},ytick={1e-8,1e-4,1,1e4},
        legend style={at={(0.97,0.97)},anchor=north east}]
    \addplot+[gviRiemannian] table[x=t,y=gap_near] {\gviRates};
    \addlegendentry{$m_0=b$}
    \addplot+[gviBregman] table[x=t,y=gap_far] {\gviRates};
    \addlegendentry{$m_0=-3b\sqrt{\kappa_\star}$}
    \addplot+[black!65,densely dotted,mark=none]
        table[x=t,y=local_slope] {\gviRates};
    \addlegendentry{Local slope $-2\gamma_\star$}

    \nextgroupplot[
        title={(b) Instantaneous decay exponent},xlabel={$t$},
        ylabel={$-\dd\log\Delta(a_t)/\dd t$},
        xmax=100,ymin=1e-5,ymax=4,
        xtick={0,25,50,75,100},ytick={1e-5,1e-3,1e-1,1}]
    \addplot+[gviRiemannian] table[x=t,y=rate_near] {\gviRates};
    \addplot+[gviBregman] table[x=t,y=rate_far] {\gviRates};
    \addplot+[black!60,densely dashed,mark=none]
        table[x=t,y=global_exponent] {\gviRates};
    \addplot+[black!75,densely dotted,mark=none]
        table[x=t,y=local_exponent] {\gviRates};
    \node[font=\scriptsize,anchor=south east,inner sep=2pt]
        at (axis cs:98,2.1e-5) {$2/\kappa_{\mathrm{aff}}$};
    \node[font=\scriptsize,anchor=south east,inner sep=2pt]
        at (axis cs:98,0.31) {$2\gamma_\star\asymp(\log\kappa_\star)^{-1}$};
    \end{groupplot}
    \end{tikzpicture}
    \caption{Global and local convergence for
    \eqref{eq:numerics-bump-potential} with $b=4$.
    (a) Objective gaps for the two initializations and the reference slope
    $-2\gamma_\star$. (b) Instantaneous decay exponents, with the global
    lower bound $2/\kappa_{\mathrm{aff}}$ and the local linearized
    exponent $2\gamma_\star$.}
    \label{fig:numerics-global-local}
\end{figure}

As shown in Figure~\ref{fig:numerics-global-local}, the trajectory
initialized far from equilibrium has an initial decay exponent of
$1.83\times10^{-5}$, close to the global lower bound
$2/\kappa_{\mathrm{aff}}\approx1.74\times10^{-5}$ on the instantaneous
exponent, which holds along the whole trajectory by the proof of
Theorem~\ref{thm:continuous-best-fixed}. As the trajectories approach equilibrium, both observed
exponents approach $2\gamma_\star\approx0.241$, in agreement with the
local analysis in Corollary~\ref{cor:local-continuous-linearized}.
The local exponent is more than four orders of magnitude larger than
the global bound in this example.

\subsection{Bayesian logistic regression}

The preceding experiments use exact or numerically evaluated Gaussian
expectations. We now test the stochastic updates in
Algorithm~\ref{alg:stochastic-Riem} on Bayesian logistic regression.

For binary observations $(x_i,y_i)$, $y_i\in\{0,1\}$ and $x_i\in\R^d$,
we consider $\mathbb P(y_i=1\mid\theta)=(1+e^{-x_i^\top\theta})^{-1}$.
Under the standard Gaussian prior on $\theta$, the posterior potential is
\[
    V(\theta)=\tfrac12\norm{\theta}^2+
    \sum_{i=1}^N\big[\log(1+e^{x_i^\top\theta})-y_i x_i^\top\theta\big].
\]
Writing $X$ for the design matrix, we have
\[
    I\preceq\nabla^2V(\theta)\preceq I+\tfrac14X^\top X.
\]
The posterior thus satisfies Assumption~\ref{assump:logconcave-smooth}.
Moreover, each linear predictor $x_i^\top\theta$ is Gaussian when
$\theta\sim\rho_a$, so the Gaussian expectations in the objective and its derivatives
reduce to one-dimensional integrals. We evaluate these integrals by
Gauss--Legendre quadrature to compute the reference optimal Gaussian and
the objective gaps of the stochastic iterates accurately.

We use the Ionosphere dataset from OpenML \citep{vanschoren2014openml},
with $N=281$ training observations and $d=34$ parameters including the
intercept, after removing the constant covariate, taking an $80/20$
stratified split, and standardizing the covariates using training statistics.
All methods start from the inverse-Hessian initialization
\[
    m_0=0,\qquad C_0=(\nabla^2V(0))^{-1}
    =\left(I+\frac14X^\top X\right)^{-1}.
\]
We compare the Riemannian and Bregman updates with either the plain or
the STL mean estimator in \eqref{eq:stochastic-estimators}, using the
same Hessian estimator in all four configurations. We use a common batch
size $B=16$ and a fixed step size $\Delta t=1/16$. 
These parameters are chosen empirically rather than according to the
sufficient conditions in Theorem~\ref{thm:stochastic-fixed-batch}.
Each configuration is run for 500 iterations with 20 seeds, using 
common standard Gaussian draws across the four
configurations within each seed.

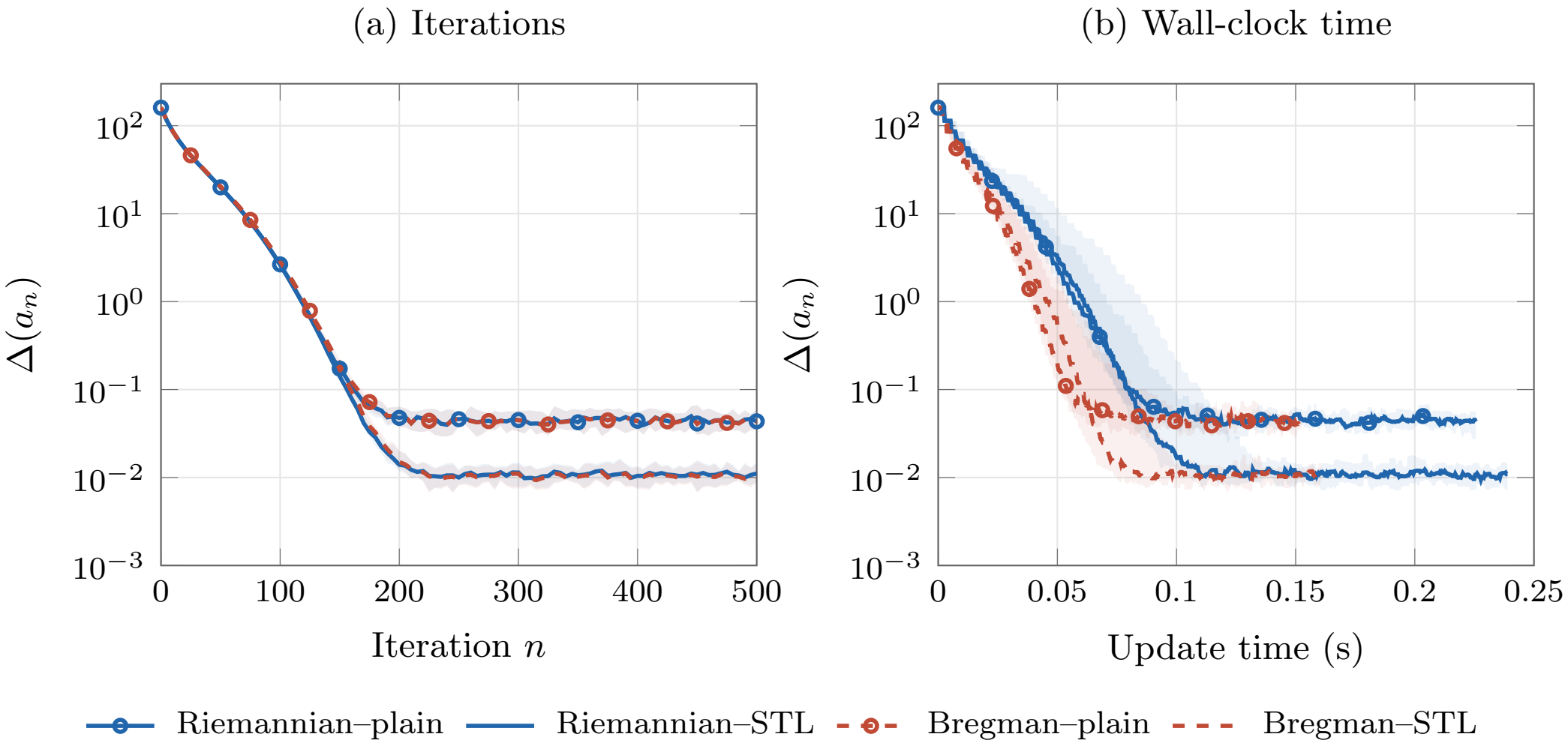
\begin{figure}[!htbp]
    \centering
    \pgfplotstableread[col sep=comma]{figures/logistic_regression_iteration.csv}\gviIter
    \pgfplotstableread[col sep=comma]{figures/logistic_regression_time.csv}\gviTime
    \begin{tikzpicture}
    \begin{groupplot}[
        group style={group size=2 by 1,horizontal sep=16mm},gviCompact,
        ymin=1e-3,ymax=3e2,ytick={1e-3,1e-2,1e-1,1,10,100}]
    \nextgroupplot[
        title={(a) Iterations},xlabel={Iteration $n$},
        ylabel={$\Delta(a_n)$},xmax=500,xtick={0,100,200,300,400,500},
        legend to name=gviBenchmarkLegend,legend columns=4,
        legend style={column sep=3pt,draw=none,fill=none}]
    \addplot[draw=none,mark=none,forget plot,name path=iter0p10]
        table[x=n,y=riemannian_plain_p10] {\gviIter};
    \addplot[draw=none,mark=none,forget plot,name path=iter0p90]
        table[x=n,y=riemannian_plain_p90] {\gviIter};
    \addplot[draw=none,fill=gviblue,fill opacity=0.08,forget plot]
        fill between[of=iter0p10 and iter0p90];
    \addplot[draw=none,mark=none,forget plot,name path=iter1p10]
        table[x=n,y=riemannian_stl_p10] {\gviIter};
    \addplot[draw=none,mark=none,forget plot,name path=iter1p90]
        table[x=n,y=riemannian_stl_p90] {\gviIter};
    \addplot[draw=none,fill=gviblue,fill opacity=0.08,forget plot]
        fill between[of=iter1p10 and iter1p90];
    \addplot[draw=none,mark=none,forget plot,name path=iter2p10]
        table[x=n,y=bregman_plain_p10] {\gviIter};
    \addplot[draw=none,mark=none,forget plot,name path=iter2p90]
        table[x=n,y=bregman_plain_p90] {\gviIter};
    \addplot[draw=none,fill=gvired,fill opacity=0.08,forget plot]
        fill between[of=iter2p10 and iter2p90];
    \addplot[draw=none,mark=none,forget plot,name path=iter3p10]
        table[x=n,y=bregman_stl_p10] {\gviIter};
    \addplot[draw=none,mark=none,forget plot,name path=iter3p90]
        table[x=n,y=bregman_stl_p90] {\gviIter};
    \addplot[draw=none,fill=gvired,fill opacity=0.08,forget plot]
        fill between[of=iter3p10 and iter3p90];

    \addplot+[gviRiemannian,gviPlain,mark repeat=10,mark phase=1]
        table[x=n,y=riemannian_plain_median] {\gviIter};
    \addlegendentry{Riemannian--plain}
    \addplot+[gviRiemannian]
        table[x=n,y=riemannian_stl_median] {\gviIter};
    \addlegendentry{Riemannian--STL}
    \addplot+[gviBregman,gviPlain,mark repeat=10,mark phase=6]
        table[x=n,y=bregman_plain_median] {\gviIter};
    \addlegendentry{Bregman--plain}
    \addplot+[gviBregman]
        table[x=n,y=bregman_stl_median] {\gviIter};
    \addlegendentry{Bregman--STL}

    \nextgroupplot[
        title={(b) Wall-clock time},xlabel={Update time (s)},
        ylabel={$\Delta(a_n)$},xmax=0.25,xtick={0,0.05,0.10,0.15,0.20,0.25},
        xticklabel style={/pgf/number format/fixed,/pgf/number format/precision=2},
        scaled x ticks=false]
    \addplot[draw=none,mark=none,forget plot,name path=time0p10]
        table[x=riemannian_plain_time,y=riemannian_plain_p10] {\gviTime};
    \addplot[draw=none,mark=none,forget plot,name path=time0p90]
        table[x=riemannian_plain_time,y=riemannian_plain_p90] {\gviTime};
    \addplot[draw=none,fill=gviblue,fill opacity=0.08,forget plot]
        fill between[of=time0p10 and time0p90];
    \addplot[draw=none,mark=none,forget plot,name path=time1p10]
        table[x=riemannian_stl_time,y=riemannian_stl_p10] {\gviTime};
    \addplot[draw=none,mark=none,forget plot,name path=time1p90]
        table[x=riemannian_stl_time,y=riemannian_stl_p90] {\gviTime};
    \addplot[draw=none,fill=gviblue,fill opacity=0.08,forget plot]
        fill between[of=time1p10 and time1p90];
    \addplot[draw=none,mark=none,forget plot,name path=time2p10]
        table[x=bregman_plain_time,y=bregman_plain_p10] {\gviTime};
    \addplot[draw=none,mark=none,forget plot,name path=time2p90]
        table[x=bregman_plain_time,y=bregman_plain_p90] {\gviTime};
    \addplot[draw=none,fill=gvired,fill opacity=0.08,forget plot]
        fill between[of=time2p10 and time2p90];
    \addplot[draw=none,mark=none,forget plot,name path=time3p10]
        table[x=bregman_stl_time,y=bregman_stl_p10] {\gviTime};
    \addplot[draw=none,mark=none,forget plot,name path=time3p90]
        table[x=bregman_stl_time,y=bregman_stl_p90] {\gviTime};
    \addplot[draw=none,fill=gvired,fill opacity=0.08,forget plot]
        fill between[of=time3p10 and time3p90];

    \addplot+[gviRiemannian,gviPlain,mark repeat=60,mark phase=1]
        table[x=riemannian_plain_time,y=riemannian_plain_median] {\gviTime};
    \addplot+[gviRiemannian]
        table[x=riemannian_stl_time,y=riemannian_stl_median] {\gviTime};
    \addplot+[gviBregman,gviPlain,mark repeat=60,mark phase=31]
        table[x=bregman_plain_time,y=bregman_plain_median] {\gviTime};
    \addplot+[gviBregman]
        table[x=bregman_stl_time,y=bregman_stl_median] {\gviTime};
    \end{groupplot}
    \end{tikzpicture}
    \par\smallskip
    \pgfplotslegendfromname{gviBenchmarkLegend}
    \caption{Stochastic Gaussian VI for Bayesian logistic regression on
    Ionosphere ($N=281$, $d=34$), with batch size $B=16$ and step size
    $\Delta t=1/16$. Objective gap against (a) iteration and (b) cumulative update time.
    Curves show medians over 20 seeds, with shaded regions between
    the 10th and 90th percentiles.}
    \label{fig:numerics-benchmark}
\end{figure}

Figure~\ref{fig:numerics-benchmark}(a) shows nearly identical convergence
per iteration for the two covariance updates when the same mean estimator
is used. Both updates benefit from STL: for each seed, we average the
objective gap over the last 200 iterations, recorded every five
iterations. The median of this average over seeds decreases from $4.63\times10^{-2}$ to
$1.10\times10^{-2}$ for the Riemannian update and from
$4.59\times10^{-2}$ to $1.07\times10^{-2}$ for the Bregman update.
The approximately fourfold reduction in the residual objective gap is
consistent with Proposition~\ref{prop:mean-estimator-variance}: at
the optimizer, plain sampling has an additional variance $d/B$ compared
with STL.

The difference between the covariance updates becomes more apparent
when convergence is measured against wall-clock time, as shown in
Figure~\ref{fig:numerics-benchmark}(b). Timings are measured on a MacBook
Air with an Apple M2 processor and 8\,GB of memory. With STL, the median update time
per iteration is $0.510$\,ms for the Riemannian update and $0.364$\,ms
for the Bregman update. The latter achieves comparable convergence per
iteration at about $29\%$ lower cost in this example, consistent
with avoiding the matrix exponential in the covariance step.

\section{Discussion}
\label{sec:conclusion}

We have studied how affine invariance and covariance adaptation affect the
convergence of Fisher--Rao methods for Gaussian VI. Our global estimates
use $\kappa_{\mathrm{aff}}$ to measure the curvature variation that no fixed
linear change of variables can remove. Our local analysis quantifies the
benefit of covariance adaptation: near the optimal Gaussian, the linearized
rates are comparable to those of Bures--Wasserstein flow preconditioned by
the unknown covariance $C_\star$.

We derived two affine-invariant updates from Riemannian and Bregman
formulations of the flow. The covariance estimates underlying the flow
analysis also give convergence guarantees for these updates with exact or
sampled expectations. For sampled updates, we quantified the benefit of STL
and related the remaining noise at the optimum to Hessian variation.
Our experiments illustrate the convergence behavior of the updates on synthetic targets and Bayesian logistic regression.

Our results suggest a broader study of adaptive preconditioning in variational inference and sampling.
A natural next step is to explore affine-invariant algorithms beyond
Fisher--Rao and establish sharp convergence guarantees in terms of
$\kappa_{\mathrm{aff}}$. Such guarantees would give a common basis for
comparing different adaptive preconditioning and geometric approaches.

\section*{Acknowledgments}

We are grateful to OpenAI's GPT-5.6 and GPT-6.1 Sol for many helpful
conversations, especially about the construction of critical examples
for lower bounds, the numerical experiments, and for help polishing
the writing. We also thank Daniel Zhengyu Huang for useful conversations.
This work is supported by National Science Foundation grant DMS-2608264.

\appendix

\section{Technical details for global convergence of the flow}
\label{app:flow-global}

We prove the remaining claim in
Theorem~\ref{thm:continuous-best-fixed}, which concerns arbitrary
initial covariance.

\begin{proof}[Proof of Theorem~\ref{thm:continuous-best-fixed} for arbitrary initialization]
    Write $\zeta_0=\min\{1,\lambda_{0,\star}\}$ and take $P = P_{\rm aff}$. By the definition of $\lambda_{0,\star}$ and
    the optimality condition \eqref{eq:optimality-conditions},
    \[
        C_0\succeq\zeta_0C_\star
        \succeq\frac{\zeta_0}{\beta_P}P.
    \]
    We work in $P$-normalized coordinates for the rest of the proof. In these coordinates,
    $C_0^{-1}\preceq\beta_P\zeta_0^{-1}\Id$, and
    $\alpha_P\Id\preceq H(a_t)\preceq\beta_P\Id$.
    Lemma~\ref{lem:continuous-covariance} gives, for every $t>0$,
    \begin{equation}
    \label{eq:continuous-arbitrary-covariance}
        \frac{q(t)}{\beta_P}\Id
        \preceq C_t
        \preceq\frac1{\alpha_P(1-e^{-t})}\Id,
        \qquad
        q(t):=\frac{\zeta_0e^t}{1+\zeta_0(e^t-1)}.
    \end{equation}
    
    Applying Lemma~\ref{lem:FR-weighted-gradient-domination} with the covariance bounds in
    \eqref{eq:continuous-arbitrary-covariance} yields
    \[
        \norm{\grad\mathcal E(a_t)}_{a_t}^2
        \geq
        \frac{(2-e^{-t})q(t)}{\kappa_{\mathrm{aff}}}\Delta(a_t).
    \]
    Together with the energy dissipation identity, this implies
    \[
        \frac{\dd}{\dd t}\Delta(a_t)
        \leq
        -\frac{(2-e^{-t})q(t)}{\kappa_{\mathrm{aff}}}\Delta(a_t).
    \]

    To integrate this inequality, observe that
    \[
        q(t)=\frac{\dd}{\dd t}
        \log\left[1+\zeta_0(e^t-1)\right],
        \qquad 0<q(t)\leq1.
    \]
    Consequently,
    \begin{align*}
        \int_0^t(2-e^{-s})q(s) \dd s
        =2\log\left[1+\zeta_0(e^t-1)\right]
          -\int_0^t e^{-s}q(s) \dd s \geq
          2\log\left[1+\zeta_0(e^t-1)\right]-1.
    \end{align*}
    Gr\"onwall's inequality, applied first on a positive-time interval and then extended to $t=0$ by continuity, gives
    \[
        \Delta(a_t)
        \leq e^{1/\kappa_{\mathrm{aff}}}\Delta(a_0)
        \left[1+\zeta_0(e^t-1)\right]^{-2/\kappa_{\mathrm{aff}}}.
    \]
    This proves \eqref{eq:continuous-best-fixed-rate}.

    Finally, using $1+\zeta_0(e^t-1)\geq\zeta_0e^t$,
    we obtain
    \[
        \Delta(a_t)
        \leq\Delta(a_0)
        \exp\left[
            -\frac2{\kappa_{\mathrm{aff}}}
            \left(t-\log\frac1{\zeta_0}-\frac12\right)
        \right].
    \]
    Thus $\Delta(a_t)\leq\varepsilon$ whenever
    \[
        t\geq
        \log\frac1{\zeta_0}
        +\frac{\kappa_{\mathrm{aff}}}{2}
            \log\frac{\Delta(a_0)}{\varepsilon}
        +\frac12.
    \]
    Since $\log(1/\zeta_0)=\log_+(1/\lambda_{0,\star})$,
    this proves \eqref{eq:continuous-best-fixed-time}.
\end{proof}

\section{Technical details for discrete Fisher--Rao updates}
\label{app:proofs-global}

We establish the covariance and descent estimates used in
Section~\ref{sec:deterministic}. The covariance bounds also apply
when the Hessian expectation is replaced by a sample average
satisfying the uniform curvature bounds.

\subsection{Covariance estimates}
\label{app:deterministic-prescribed}

\begin{lemma}[Covariance bounds for the discrete updates]
\label{lem:prescribed-covariance-descent}
    Fix $P\succ0$ and work in $P$-normalized coordinates.
    Suppose that the matrices $\widetilde H_n$ supplied to the
    covariance update satisfy
    $\alpha_P\Id\preceq\widetilde H_n\preceq\beta_P\Id$,
    and let $\Lambda\geq\max\{\norm{C_0}_{\op},\alpha_P^{-1}\}$.
    For the Riemannian update, assume
    $0<\Delta t \leq(\beta_P\Lambda)^{-1}$.
    For the Bregman update, allow any $\Delta t>0$.
    Then both updates satisfy
        $C_n\preceq\Lambda\Id$ for $n\geq0$.
    In particular, if
    $\beta_P^{-1}\Id\preceq C_0\preceq\alpha_P^{-1}\Id$
    and we take $\Lambda=\alpha_P^{-1}$, then
    \begin{equation}
    \label{eq:prescribed-simultaneous-bands}
        \begin{aligned}
            (2\beta_P)^{-1}\Id
            &\preceq C_n\preceq\alpha_P^{-1}\Id
                &&\text{for \eqref{upd:Riem}},\\
            \beta_P^{-1}\Id
            &\preceq C_n\preceq\alpha_P^{-1}\Id
                &&\text{for \eqref{upd:KL}}.
        \end{aligned}
    \end{equation}
\end{lemma}

\begin{proof}
    For the Bregman update, the precision satisfies
    \[
        C_{n+1}^{-1}
        =\frac{C_n^{-1}+\Delta t\,\widetilde H_n}
               {1+\Delta t}.
    \]
    Since $\widetilde H_n\succeq\alpha_P\Id
    \succeq\Lambda^{-1}\Id$, the bound
    $C_n^{-1}\succeq\Lambda^{-1}\Id$ is preserved.
    If $\Lambda=\alpha_P^{-1}$ and
    $C_0^{-1}\preceq\beta_P\Id$, the upper precision bound
    is also preserved.

    For the Riemannian update, put
    $M_n=C_n^{1/2}\widetilde H_nC_n^{1/2}$.
    The inequality $e^X\succeq\Id+X$ for symmetric $X$ gives
    \begin{equation}
    \label{eq:discrete-precision-lower}
            C_{n+1}^{-1}
            =C_n^{-1/2}e^{\Delta t (M_n-\Id)}C_n^{-1/2}
            \succeq(1-\Delta t)C_n^{-1}
                +\Delta t\, \widetilde H_n.
    \end{equation}
    Since $\beta_P\Lambda\geq1$, we have $\Delta t\leq1$.
    Together with $\widetilde H_n\succeq\Lambda^{-1}\Id$,
    this preserves $C_n^{-1}\succeq\Lambda^{-1}\Id$ by induction.
    Consequently,
    \[
        0\preceq\Delta t\, M_n
        \preceq\Delta t\, \beta_P\Lambda\Id
        \preceq\Id.
    \]
    Applying $e^x\leq1+(e-1)x$ on $[0,1]$ gives
    \begin{equation}
    \label{eq:discrete-precision-upper}
        C_{n+1}^{-1}
        \preceq e^{-\Delta t}
            \left(C_n^{-1}+(e-1)\Delta t\, \widetilde H_n\right).
    \end{equation}
    Under the additional initialization bounds, we have
    $C_0^{-1}\preceq\beta_P\Id$. Whenever
    $C_n^{-1}\preceq2\beta_P\Id$, the last inequality yields
    \[
        C_{n+1}^{-1}
        \preceq\beta_Pe^{-\Delta t}
            [2+(e-1)\Delta t]\Id
        \preceq2\beta_P\Id,
    \]
    where the last step follows from $e^x\geq1+x$ and $e-1<2$.
    This proves \eqref{eq:prescribed-simultaneous-bands}.
\end{proof}

\subsection{One-step descent estimates}

\begin{lemma}[Retraction smoothness]
\label{lem:retraction-smoothness}
    Fix $P\succ0$ and work in $P$-normalized coordinates.
    Suppose $a=(m,C)$ satisfies $C\preceq\Lambda\Id$, and
    put $L_\Lambda=\beta_P\Lambda\geq1$. For
    $\zeta=(u,U)\in T_a\Aspace$, let
    $W=C^{-1/2}UC^{-1/2}$. If $\norm W_{\op}\leq1$, then
    \begin{equation*}
        \mathcal E(\operatorname{Retr}_a(\zeta))
        \leq\mathcal E(a)
            +\inner{\grad\mathcal E(a)}{\zeta}_a
            +L_\Lambda \norm{\zeta}_a^2.
    \end{equation*}
\end{lemma}

\begin{proof}
    Let $Z\sim\N(0,\Id)$ and couple the Gaussian measures
    at $a$ and $\operatorname{Retr}_a(\zeta)$ by
    \[
        X=m+C^{1/2}Z,
        \qquad
        Y=m+u+C^{1/2}e^{W/2}Z.
    \]
    Write $D=e^{W/2}-\Id$ and
    $M=C^{1/2}H(a)C^{1/2}\preceq L_\Lambda \Id$.
    By the smoothness of $V$ and Gaussian integration by parts,
    \begin{align*}
        \mathcal E(\operatorname{Retr}_a(\zeta))
            -\mathcal E(a)
        &\leq -g(a)^\top u+\Tr(MD)-\frac12\Tr W +\frac{\beta_P}{2}\norm u^2
               +\frac{L_\Lambda}{2}\norm D_{\Frob}^2.
    \end{align*}
    Since
    \[
        \inner{\grad\mathcal E(a)}{\zeta}_a
        =-g(a)^\top u+\frac12\Tr((M-\Id)W),
    \]
    the remainder is bounded by
    \[
        \Tr\left(M\left(D-\frac12W\right)\right)
        +\frac{L_\Lambda}{2}\norm D_{\Frob}^2
        +\frac{\beta_P}{2}\norm u^2.
    \]
    Now $D-W/2\succeq0$, and
    $2D+D^2=e^W-\Id$. Therefore the first two terms
    are at most
    \[
        \frac{L_\Lambda}{2} \Tr(e^W-\Id-W)
        \leq \frac{L_\Lambda}{2}\norm W_{\Frob}^2,
    \]
    where we used the scalar inequality $e^w-1-w\leq w^2$ when $|w|\leq1$.
    Finally, $C\preceq\Lambda\Id$ gives
    $\beta_P\norm u^2\leq L_\Lambda u^\top C^{-1}u$.
    The conclusion follows from the Fisher--Rao norm
    \eqref{eq:FR-metric}.
\end{proof}

\begin{lemma}[Descent of the Riemannian update]
\label{lem:Riemannian-descent}
    Fix $P\succ0$ and work in $P$-normalized coordinates.
    Suppose $C_n\preceq\Lambda\Id$, where
    $L_\Lambda :=\beta_P\Lambda\geq1$. If
    $0<\Delta t\leq(2L_\Lambda)^{-1}$, then
    \[
        \mathcal E(a_{n+1})
        \leq\mathcal E(a_n)
           -\frac{\Delta t}{2}
            \norm{\grad\mathcal E(a_n)}_{a_n}^2.
    \]
\end{lemma}

\begin{proof}
    The Riemannian update is characterized by
    $a_{n+1}=\operatorname{Retr}_{a_n}
       (-\Delta t\,\grad\mathcal E(a_n))$.
    For this tangent vector, the matrix $W$ in
    Lemma~\ref{lem:retraction-smoothness} is
    \[
        W=\Delta t
          \left(\Id-C_n^{1/2}H(a_n)C_n^{1/2}\right).
    \]
    Since
    $0\preceq C_n^{1/2}H(a_n)C_n^{1/2}\preceq L_\Lambda \Id$
    and $L_\Lambda \geq1$, we have
    $\norm W_{\op}\leq L_\Lambda \Delta t\leq1/2$.
    Lemma~\ref{lem:retraction-smoothness} then gives
    \[
        \mathcal E(a_{n+1})
        \leq\mathcal E(a_n)
          -\Delta t(1- L_\Lambda \Delta t)
           \norm{\grad\mathcal E(a_n)}_{a_n}^2,
    \]
    which proves the claim as $0<\Delta t\leq(2L_\Lambda )^{-1}$.
\end{proof}

\begin{lemma}[Descent of the Bregman update]
\label{lem:KL-descent}
    Fix $P\succ0$ and work in $P$-normalized coordinates.
    Suppose $C_n\preceq\Lambda\Id$, where
    $L_\Lambda :=\beta_P\Lambda\geq1$. If
    $0<\Delta t\leq L_\Lambda^{-1}$, then
    \[
        \mathcal E(a_{n+1})
        \leq\mathcal E(a_n)
             -\frac1{\Delta t}
                 \KL(\rho_{a_{n+1}}\|\rho_{a_n}).
    \]
\end{lemma}

\begin{proof}
    Write $g_n = g(a_n)$ and $M=C_n^{1/2}H(a_n)C_n^{1/2}$, and set
    \[
        B=(1+\Delta t)^{1/2}
              (\Id+\Delta t M)^{-1/2},
        \qquad D=B-\Id.
    \]
    Then $C_{n+1}=C_n^{1/2}B^2C_n^{1/2}$. We couple the
    two Gaussian measures by
    \[
        X=m_n+C_n^{1/2}Z,\qquad
        Y=m_n+\Delta t\,C_n g_n+C_n^{1/2}BZ,
        \qquad Z\sim\N(0,\Id).
    \]
    Gaussian integration by parts yields
    \[
        \E[\nabla V(X)^\top(Y-X)]
        =-\Delta t\,g_n^\top C_ng_n+\Tr(MD).
    \]
    Moreover, since $C_n\preceq\Lambda\Id$,
    \[
        \E[\norm{Y-X}^2]
        \leq\Lambda\left(
             \Delta t^2g_n^\top C_n g_n+\norm D_{\Frob}^2
        \right).
    \]
    The entropy difference is $-\log\det B$. Thus
    \begin{align}
    \label{eq:KL-descent-preliminary}
        \mathcal E(a_{n+1})-\mathcal E(a_n)
        &\leq
        -\Delta t\left(1-\frac{L_\Lambda \Delta t}{2}\right)
             g_n^\top C_n g_n + \Tr(MD)-\log\det B
             +\frac{L_\Lambda}{2} \norm D_{\Frob}^2.
    \end{align}

    To bound the covariance contribution, let
    \[
        b=\sqrt{\frac{1+\Delta t}{1+\Delta t\,\mu}},
        \qquad 0\leq\mu\leq L_\Lambda .
    \]
    We show that
    \begin{equation}
    \label{eq:KL-scalar-descent}
        \mu(b-1)-\log b+\frac{L_\Lambda}{2} (b-1)^2
        \leq-\frac1{2\Delta t}(b^2-1-2\log b).
    \end{equation}
    Since $L_\Lambda \Delta t\leq1$, it suffices to replace $L_\Lambda$
    on the left-hand side by $1/\Delta t$.
    Substituting
    $\Delta t\,\mu=(1+\Delta t)b^{-2}-1$ and rearranging,
    the inequality reduces to $F(b)\leq0$, where
    \[
        F(b):=(b-1)^2+(1+\Delta t)
        \left(\frac{b-1}{b^2}-\log b\right).
    \]
    Since $0\leq\Delta t\,\mu\leq1$, we have
    \[
        \sqrt{\frac{1+\Delta t}{2}}
        \leq b\leq\sqrt{1+\Delta t}.
    \]
    Differentiating gives
    \[
        F'(b)=\frac{b-1}{b^3}p(b),
        \qquad
        p(b):=2b^3-(1+\Delta t)(b+2).
    \]
    Since $p''(b)=12b>0$ and
    \[
        p\left(\sqrt{\frac{1+\Delta t}{2}}\right)
        =-2(1+\Delta t)<0,
        \qquad
        p(\sqrt{1+\Delta t})
        =(1+\Delta t)(\sqrt{1+\Delta t}-2)<0,
    \]
    convexity implies that $p<0$ throughout the interval.
    Thus $F$ attains its maximum at $b=1$, where $F(1)=0$.
    This proves \eqref{eq:KL-scalar-descent}.

    Since $B$ is a function of $M$, the two matrices
    are simultaneously diagonalizable. Let $\mu_i$
    and $b_i$ be their corresponding eigenvalues.
    We apply \eqref{eq:KL-scalar-descent} to each
    eigenvalue in \eqref{eq:KL-descent-preliminary},
    and use $L_\Lambda \Delta t\leq1$, which gives
    \[
        \mathcal E(a_{n+1})-\mathcal E(a_n)
        \leq-\frac{\Delta t}{2}g_n^\top C_n g_n
            -\frac1{2\Delta t}
                \sum_{i=1}^d(b_i^2-1-2\log b_i) = -\frac{1}{\Delta t} \KL(\rho_{a_{n+1}}\|\rho_{a_n}),
    \]
    where the last equality comes from the definition of KL divergence between Gaussians, and this completes the proof.
\end{proof}

\begin{lemma}[Size of a Bregman step]
\label{lem:KL-step-size}
    Let $a_{n+1}$ be obtained from $a_n$ by
    \eqref{upd:KL}. Suppose the eigenvalues of
    $M_n=C_n^{1/2}H(a_n)C_n^{1/2}$ lie in $[0, L_\Lambda]$,
    where $L_\Lambda \geq1$. Then
    \begin{equation}
    \label{eq:KL-gradient-step-comparison}
        \KL(\rho_{a_{n+1}}\|\rho_{a_n})
        \geq
        \frac{\Delta t^2}{2(1+\Delta t L_\Lambda)^2}
        \norm{\grad\mathcal E(a_n)}_{a_n}^2.
    \end{equation}
\end{lemma}

\begin{proof}
    Let $\mu_1,\ldots,\mu_d$ be the eigenvalues
    of $M_n$, and write
    \[
        r_i=\frac{1+\Delta t}{1+\Delta t\,\mu_i}.
    \]
    By definition of Bregman update, $r_i$'s are the eigenvalues of
    $C_n^{-1/2}C_{n+1}C_n^{-1/2}$, so
    \begin{equation}
    \label{eq:KL-step-formula}
        \KL(\rho_{a_{n+1}}\|\rho_{a_n})
        =\frac{\Delta t^2}{2}
            g(a_n)^\top C_ng(a_n)
          +\frac12\sum_{i=1}^d(r_i-1-\log r_i).
    \end{equation}

    For every $r>0$, the integral remainder identity gives
    \[
        r-1-\log r
        =(r-1)^2\int_0^1
        \frac{t}{1+t(r-1)}\,\dd t
        \geq\frac{(r-1)^2}{2\max\{r,1\}},
    \]
    where we used
    $1+t(r-1)\leq\max\{r,1\}$ for $t\in[0,1]$.
    Since
    \[
        r_i-1=\frac{\Delta t(1-\mu_i)}
                       {1+\Delta t\,\mu_i},
    \]
    we obtain
    \[
        r_i-1-\log r_i
        \geq\frac{\Delta t^2(1-\mu_i)^2}
          {2(1+\Delta t\,\mu_i)^2\max\{r_i,1\}}.
    \]
    If $\mu_i\leq1$, then $r_i\geq1$ and
    \[
        (1+\Delta t\,\mu_i)^2r_i
        =(1+\Delta t\,\mu_i)(1+\Delta t)
        \leq(1+\Delta t L_\Lambda)^2.
    \]
    The same upper bound holds when $\mu_i\geq1$,
    since then $r_i\leq1$. Consequently,
    \[
        r_i-1-\log r_i
        \geq\frac{\Delta t^2(1-\mu_i)^2}
                  {2(1+\Delta t L_\Lambda)^2}.
    \]
    Substitution in \eqref{eq:KL-step-formula} gives
    \begin{align*}
        \KL(\rho_{a_{n+1}}\|\rho_{a_n})
        &\geq\frac{\Delta t^2}{2(1+\Delta t L_\Lambda)^2}
        \left[
            g(a_n)^\top C_ng(a_n)
            +\frac12\norm{\Id-M_n}_{\Frob}^2
        \right]\\
        &= \frac{\Delta t^2}{2(1+\Delta t L_\Lambda)^2}
        \norm{\grad\mathcal E(a_n)}_{a_n}^2,
    \end{align*}
    which completes the proof.
\end{proof}

\subsection{Convergence from arbitrary initialization}

\begin{proof}[Proof of Theorem~\ref{thm:deterministic-global}]
    Work in $P$-normalized coordinates with $P=P_{\mathrm{aff}}$.
    By \eqref{eq:star-initial-covariance} and
    \eqref{eq:optimality-conditions},
    \[
        \lambda_{0,\star}C_\star
        \preceq C_0
        \preceq\lambda_{0,\star}^{\max}C_\star,
        \qquad
        \beta_P^{-1}\Id\preceq C_\star
        \preceq\alpha_P^{-1}\Id.
    \]
    Consequently,
    \[
        \frac{\lambda_{0,\star}}{\beta_P}\Id
        \preceq C_0
        \preceq\frac{\lambda_{0,\star}^{\max}}{\alpha_P}\Id.
    \]
    Write $\Lambda=\frac{\max\{1,\lambda_{0,\star}^{\max}\}}{\alpha_P}$ 
    and $L_\Lambda=\beta_P\Lambda$. The step size restrictions and
    Lemma~\ref{lem:prescribed-covariance-descent} ensure that
    $C_n\preceq\Lambda\Id$ for all $n\geq0$.
    For the Riemannian update, iterating
    \eqref{eq:discrete-precision-upper} gives
    \[
            C_n^{-1}
            \preceq\beta_P\left[
                \lambda_{0,\star}^{-1}e^{-n\Delta t}
                +\frac{(e-1)\Delta t(1-e^{-n\Delta t})}
                       {e^{\Delta t}-1}
            \right]\Id \preceq\beta_P\left[
                \lambda_{0,\star}^{-1}e^{-n\Delta t}+e-1
            \right]\Id.
    \]
    Similarly, the Bregman precision recursion gives
    \[
        C_n^{-1}\preceq\beta_P\left[
            1+\lambda_{0,\star}^{-1}(1+\Delta t)^{-n}
        \right]\Id.
    \]
    Since $\Delta t\leq1$ and
    $\log(1+\Delta t)\geq\Delta t/2$, both updates satisfy
    \begin{equation}
    \label{eq:discrete-covariance-recovery}
        \frac1{3\beta_P}\Id\preceq C_n\preceq\Lambda\Id,
        \qquad n\geq n_0 := \left\lceil
            \frac2{\Delta t}\log_+\frac1{\lambda_{0,\star}}
        \right\rceil.
    \end{equation}
    Applying Lemma~\ref{lem:FR-weighted-gradient-domination}
    with the bounds in \eqref{eq:discrete-covariance-recovery} yields
    \[
        \norm{\grad\mathcal E(a_n)}_{a_n}^2
        \geq\frac1{3\kappa_{\mathrm{aff}}}\Delta(a_n),
        \qquad n\geq n_0.
    \]
    Moreover, the one-step descent estimates in
    Lemmas~\ref{lem:Riemannian-descent}, \ref{lem:KL-descent},
    and \ref{lem:KL-step-size}, together with
    $\Delta t L_\Lambda\leq1$, give
    \[
        \Delta(a_{n+1})
        \leq\Delta(a_n)-\frac{\Delta t}{8}
             \norm{\grad\mathcal E(a_n)}_{a_n}^2.
    \]
    Thus the objective is nonincreasing for all $n$, and
    for $n\geq n_0$,
    \[
        \Delta(a_{n+1})
        \leq\left(1-\frac{\Delta t}{24\kappa_{\mathrm{aff}}}\right)
            \Delta(a_n).
    \]
    Iterating this inequality gives
    \[
        \Delta(a_n)
        \leq\exp\left(
            -\frac{(n-n_0)\Delta t}{24\kappa_{\mathrm{aff}}}
        \right)\Delta(a_0),\qquad n\geq n_0.
    \]
    Hence
    \[
        N_{\mathrm{glob}}^s(\varepsilon)
        \leq n_0+
        \left\lceil
            \frac{24\kappa_{\mathrm{aff}}}{\Delta t}
            \log\frac{\Delta(a_0)}{\varepsilon}
        \right\rceil,
    \]
    proving the assertion.
\end{proof}

\subsection{Construction and proof of the fixed-step lower bound}
\label{sec:disc-sharp}

For the construction in Theorem~\ref{thm:disc-global-sharp},
fix $\eta\in(0,1/2]$ and $L_0>0$. 
Let $\varphi\in C_c^\infty(\R)$ be even, with
$0\leq\varphi\leq1$ such that $\varphi (u) = 1$ if $|u| \leq \frac{1}{2}$ and $\varphi (u) = 0$ if $|u| \geq 1$ and set
\[
    w_\kappa:=\frac{(\kappa-1)\|\varphi'\|_\infty}{L_0},
    \qquad
    J_\kappa:=(\kappa-1)w_\kappa\int_\R\varphi(u) \dd u.
\]
Choose sufficiently small $T>0$ and sufficiently large $Y>0$
independent of $\kappa$, and let $N_\kappa := \left\lfloor\frac{T\kappa^2}{\eta}\right\rfloor$.
The initial mean is chosen on the scale of the total integrated excess curvature, \(J_\kappa N_\kappa\), so that the bumps do not change the order of the gradient along the prescribed trajectory.
We set $x_0:=\frac{Y\kappa^4}{\eta}$ and define $x_1,\ldots,x_{N_\kappa}$ recursively by
\begin{equation}
\label{eq:center-recursion}
    x_{j+1}:=x_j-\frac{\eta}{\kappa^2}
    \left[x_j+J_\kappa\left(N_\kappa-j+\frac12\right)\right],
    \qquad 0\leq j<N_\kappa.
\end{equation}
We consider the even potential $V_\kappa$ with curvature bumps, where
$V_\kappa(0)=V_\kappa'(0)=0$, defined by
\begin{equation}
\label{eq:bump-potential}
    V_\kappa''(x):=1+(\kappa-1)\sum_{j=0}^{N_\kappa}
    \left[
       \varphi\left(\frac{x-x_j}{w_\kappa}\right)
       +\varphi\left(\frac{x+x_j}{w_\kappa}\right)
    \right].
\end{equation}

\begin{figure}[!htbp]
\centering
\begin{tikzpicture}
\begin{groupplot}[
    group style={group size=2 by 1, horizontal sep=14mm},
    width=0.375\textwidth,
    height=3.2cm,
    scale only axis,
    xmin=-40, xmax=2.5,
    xtick={-40,-30,-20,-10,0},
    xlabel={$(x-x_0)/w_\kappa$},
    xlabel style={font=\footnotesize},
    ylabel style={font=\footnotesize},
    tick label style={font=\scriptsize},
    title style={font=\footnotesize},
    axis line style={black!60},
    tick style={black!60},
    clip mode=individual,
]
\nextgroupplot[
    title={(a) Curvature bumps},
    ymin=-0.6, ymax=22.8,
    ytick={1,16},
    yticklabels={$1$,$\kappa$},
    ylabel={$V_\kappa''(x)$},
    ylabel shift=-3pt,
]
    \addplot[draw=black!50, line width=0.6pt, fill=black!12] coordinates {
      (-40.000,1.000) (-37.566,1.000) (-37.531,1.000) (-37.495,1.044) (-37.459,1.487) (-37.424,2.636)
      (-37.388,4.355) (-37.352,6.372) (-37.316,8.500) (-37.281,10.628) (-37.245,12.645) (-37.209,14.364)
      (-37.174,15.513) (-37.138,15.956) (-37.102,16.000) (-37.066,16.000) (-36.066,16.000) (-36.031,16.000)
      (-35.995,15.956) (-35.959,15.513) (-35.924,14.364) (-35.888,12.645) (-35.852,10.628) (-35.816,8.500)
      (-35.781,6.372) (-35.745,4.355) (-35.709,2.636) (-35.674,1.487) (-35.638,1.044) (-35.602,1.000)
      (-35.566,1.000) (-28.518,1.000) (-28.482,1.000) (-28.446,1.044) (-28.410,1.487) (-28.375,2.636)
      (-28.339,4.355) (-28.303,6.372) (-28.268,8.500) (-28.232,10.628) (-28.196,12.645) (-28.160,14.364)
      (-28.125,15.513) (-28.089,15.956) (-28.053,16.000) (-28.018,16.000) (-27.018,16.000) (-26.982,16.000)
      (-26.946,15.956) (-26.910,15.513) (-26.875,14.364) (-26.839,12.645) (-26.803,10.628) (-26.768,8.500)
      (-26.732,6.372) (-26.696,4.355) (-26.660,2.636) (-26.625,1.487) (-26.589,1.044) (-26.553,1.000)
      (-26.518,1.000) (-19.407,1.000) (-19.371,1.000) (-19.336,1.044) (-19.300,1.487) (-19.264,2.636)
      (-19.228,4.355) (-19.193,6.372) (-19.157,8.500) (-19.121,10.628) (-19.086,12.645) (-19.050,14.364)
      (-19.014,15.513) (-18.978,15.956) (-18.943,16.000) (-18.907,16.000) (-17.907,16.000) (-17.871,16.000)
      (-17.836,15.956) (-17.800,15.513) (-17.764,14.364) (-17.728,12.645) (-17.693,10.628) (-17.657,8.500)
      (-17.621,6.372) (-17.586,4.355) (-17.550,2.636) (-17.514,1.487) (-17.478,1.044) (-17.443,1.000)
      (-17.407,1.000) (-10.234,1.000) (-10.199,1.000) (-10.163,1.044) (-10.127,1.487) (-10.092,2.636)
      (-10.056,4.355) (-10.020,6.372) (-9.984,8.500) (-9.949,10.628) (-9.913,12.645) (-9.877,14.364)
      (-9.842,15.513) (-9.806,15.956) (-9.770,16.000) (-9.734,16.000) (-8.734,16.000) (-8.699,16.000)
      (-8.663,15.956) (-8.627,15.513) (-8.592,14.364) (-8.556,12.645) (-8.520,10.628) (-8.484,8.500)
      (-8.449,6.372) (-8.413,4.355) (-8.377,2.636) (-8.342,1.487) (-8.306,1.044) (-8.270,1.000)
      (-8.234,1.000) (-1.000,1.000) (-0.964,1.000) (-0.929,1.044) (-0.893,1.487) (-0.857,2.636)
      (-0.821,4.355) (-0.786,6.372) (-0.750,8.500) (-0.714,10.628) (-0.679,12.645) (-0.643,14.364)
      (-0.607,15.513) (-0.571,15.956) (-0.536,16.000) (-0.500,16.000) (0.500,16.000) (0.536,16.000)
      (0.571,15.956) (0.607,15.513) (0.643,14.364) (0.679,12.645) (0.714,10.628) (0.750,8.500)
      (0.786,6.372) (0.821,4.355) (0.857,2.636) (0.893,1.487) (0.929,1.044) (0.964,1.000)
      (1.000,1.000) (2.500,1.000)
    } -- cycle;
    \addplot[only marks, mark=*, mark size=1.4pt, gviblue] coordinates {
      (0.000,16.000) (-9.234,16.000) (-18.407,16.000) (-27.518,16.000) (-36.566,16.000)
    };
    \draw[gviblue, line width=0.7pt, -stealth, shorten <=2pt, shorten >=2pt] (axis cs:0.000,16.7) to[bend right=40] (axis cs:-9.234,16.7);
    \draw[gviblue, line width=0.7pt, -stealth, shorten <=2pt, shorten >=2pt] (axis cs:-9.234,16.7) to[bend right=40] (axis cs:-18.407,16.7);
    \draw[gviblue, line width=0.7pt, -stealth, shorten <=2pt, shorten >=2pt] (axis cs:-18.407,16.7) to[bend right=40] (axis cs:-27.518,16.7);
    \draw[gviblue, line width=0.7pt, -stealth, shorten <=2pt, shorten >=2pt] (axis cs:-27.518,16.7) to[bend right=40] (axis cs:-36.566,16.7);
    \node[anchor=base west, text=gviblue, font=\scriptsize] at (axis cs:-39,19.6)
      {$m_n\approx x_n$, $c_n\approx\kappa^{-1}$};

\nextgroupplot[
    title={(b) Excess-gradient staircase},
    ymin=-4.7, ymax=0.8,
    ytick={-4,-3,-2,-1,0},
    ylabel={$S_\kappa(x)$},
    ylabel shift=-3pt,
]
\addplot[gviblue, line width=1.1pt] coordinates {
    (-40.000,-4.50000)
    (-37.566,-4.50000)
    (-37.483,-4.49994)
    (-37.399,-4.49576)
    (-37.316,-4.47704)
    (-37.233,-4.44020)
    (-37.149,-4.38883)
    (-37.066,-4.33333)
    (-36.983,-4.27778)
    (-36.899,-4.22222)
    (-36.816,-4.16667)
    (-36.733,-4.11111)
    (-36.649,-4.05556)
    (-36.566,-4.00000)
    (-36.483,-3.94444)
    (-36.399,-3.88889)
    (-36.316,-3.83333)
    (-36.233,-3.77778)
    (-36.149,-3.72222)
    (-36.066,-3.66667)
    (-35.983,-3.61117)
    (-35.899,-3.55980)
    (-35.816,-3.52296)
    (-35.733,-3.50424)
    (-35.649,-3.50006)
    (-35.566,-3.50000)
    (-32.042,-3.50000)
    (-28.518,-3.50000)
    (-28.435,-3.49994)
    (-28.351,-3.49576)
    (-28.268,-3.47704)
    (-28.185,-3.44020)
    (-28.101,-3.38883)
    (-28.018,-3.33333)
    (-27.935,-3.27778)
    (-27.851,-3.22222)
    (-27.768,-3.16667)
    (-27.685,-3.11111)
    (-27.601,-3.05556)
    (-27.518,-3.00000)
    (-27.435,-2.94444)
    (-27.351,-2.88889)
    (-27.268,-2.83333)
    (-27.185,-2.77778)
    (-27.101,-2.72222)
    (-27.018,-2.66667)
    (-26.935,-2.61117)
    (-26.851,-2.55980)
    (-26.768,-2.52296)
    (-26.685,-2.50424)
    (-26.601,-2.50006)
    (-26.518,-2.50000)
    (-22.962,-2.50000)
    (-19.407,-2.50000)
    (-19.324,-2.49994)
    (-19.240,-2.49576)
    (-19.157,-2.47704)
    (-19.074,-2.44020)
    (-18.990,-2.38883)
    (-18.907,-2.33333)
    (-18.824,-2.27778)
    (-18.740,-2.22222)
    (-18.657,-2.16667)
    (-18.574,-2.11111)
    (-18.490,-2.05556)
    (-18.407,-2.00000)
    (-18.324,-1.94444)
    (-18.240,-1.88889)
    (-18.157,-1.83333)
    (-18.074,-1.77778)
    (-17.990,-1.72222)
    (-17.907,-1.66667)
    (-17.824,-1.61117)
    (-17.740,-1.55980)
    (-17.657,-1.52296)
    (-17.574,-1.50424)
    (-17.490,-1.50006)
    (-17.407,-1.50000)
    (-13.820,-1.50000)
    (-10.234,-1.50000)
    (-10.151,-1.49994)
    (-10.067,-1.49576)
    (-9.984,-1.47704)
    (-9.901,-1.44020)
    (-9.817,-1.38883)
    (-9.734,-1.33333)
    (-9.651,-1.27778)
    (-9.567,-1.22222)
    (-9.484,-1.16667)
    (-9.401,-1.11111)
    (-9.317,-1.05556)
    (-9.234,-1.00000)
    (-9.151,-0.94444)
    (-9.067,-0.88889)
    (-8.984,-0.83333)
    (-8.901,-0.77778)
    (-8.817,-0.72222)
    (-8.734,-0.66667)
    (-8.651,-0.61117)
    (-8.567,-0.55980)
    (-8.484,-0.52296)
    (-8.401,-0.50424)
    (-8.317,-0.50006)
    (-8.234,-0.50000)
    (-4.617,-0.50000)
    (-1.000,-0.50000)
    (-0.917,-0.49994)
    (-0.833,-0.49576)
    (-0.750,-0.47704)
    (-0.667,-0.44020)
    (-0.583,-0.38883)
    (-0.500,-0.33333)
    (-0.417,-0.27778)
    (-0.333,-0.22222)
    (-0.250,-0.16667)
    (-0.167,-0.11111)
    (-0.083,-0.05556)
    (0.000,0.00000)
    (0.083,0.05556)
    (0.167,0.11111)
    (0.250,0.16667)
    (0.333,0.22222)
    (0.417,0.27778)
    (0.500,0.33333)
    (0.583,0.38883)
    (0.667,0.44020)
    (0.750,0.47704)
    (0.833,0.49576)
    (0.917,0.49994)
    (1.000,0.50000)
    (2.500,0.50000)
};
\addplot[only marks, mark=*, mark size=1.4pt, gviblue] coordinates {
    (-36.566,-4) (-27.518,-3) (-18.407,-2) (-9.234,-1) (0,0)
};
\end{groupplot}
\end{tikzpicture}
\caption{Schematic illustration of the fixed-step sharpness construction
in Theorem~\ref{thm:disc-global-sharp} with $\kappa=16$:
(a) curvature bumps and mean iterates;
(b) the normalized excess gradient
$S_\kappa(x):=[V_\kappa'(x)-x-(V_\kappa'(x_0)-x_0)]/J_\kappa$,
where $S_\kappa(x_j)=-j$.}
\label{fig:sharp-discrete}
\end{figure}
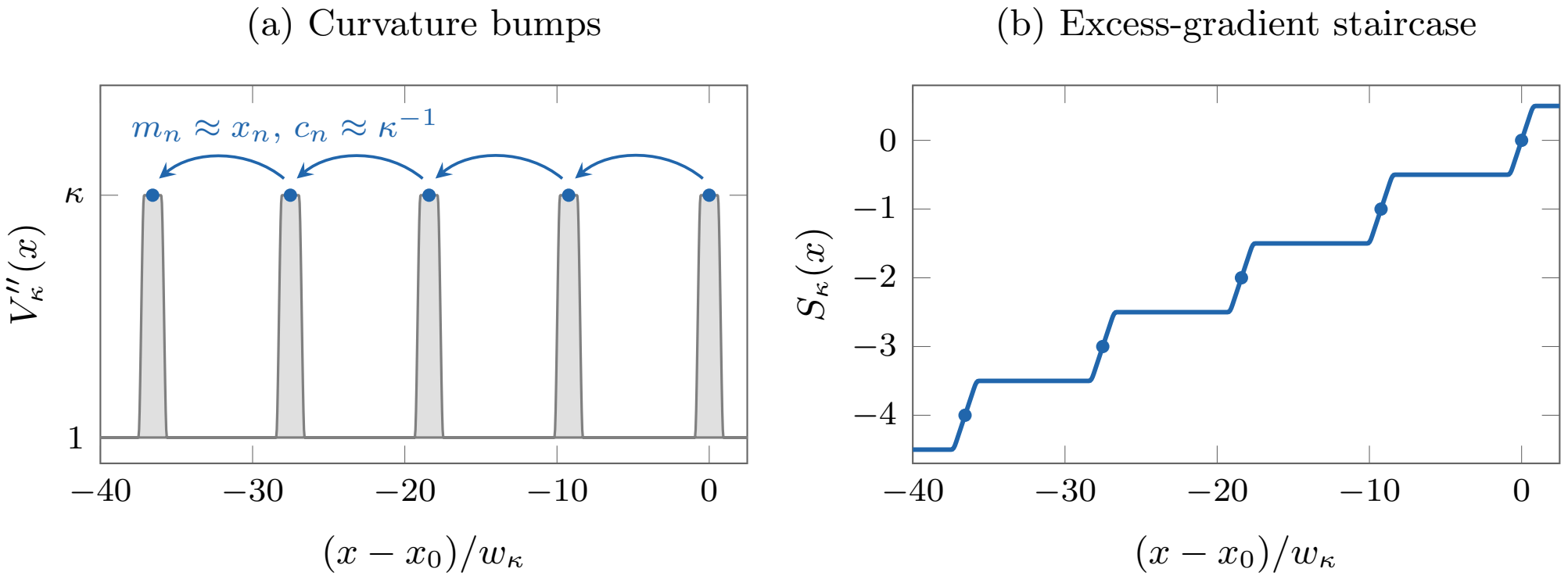

\begin{proof}[Proof of Theorem~\ref{thm:disc-global-sharp}]
By \eqref{eq:center-recursion} and $J_\kappa=\Theta(\kappa^2)$,
\[
\begin{aligned}
    x_j
    &\geq\left(1-\frac{j\eta}{\kappa^2}\right)x_0
      -\frac{\eta J_\kappa}{\kappa^2}
       \sum_{i=0}^{j-1}
       \left(N_\kappa-i+\frac12\right) \geq(1-T)x_0-C\frac{T^2\kappa^4}{\eta},
    \quad 0\leq j\leq N_\kappa.
\end{aligned}
\]
Taking $T$ sufficiently small and then $Y$ sufficiently large
gives
\begin{equation}
\label{eq:disc-bump-separation}
    x_j\geq\frac34x_0,
    \qquad
    x_j-x_{j+1}\geq\frac{3Y}{4}\kappa^2.
\end{equation}
Since $w_\kappa=\Theta(\kappa)$, all bumps in
\eqref{eq:bump-potential} have disjoint supports for
sufficiently large $\kappa$. It follows that
\[
    1\leq V_\kappa''\leq\kappa,
    \qquad
    \|V_\kappa'''\|_\infty
    \leq\frac{(\kappa-1)\|\varphi'\|_\infty}{w_\kappa}
    =L_0.
\]
Both extreme curvatures are attained. In one dimension,
an affine change of variables scales all Hessian values
by the same factor, so
$\kappa_{\mathrm{aff}}=\kappa_\star=\kappa$.
Since $V_\kappa''(x_0)=\kappa$, we initialize both
schemes at
\[
    m_0=x_0,\qquad
    c_0=[V_\kappa''(m_0)]^{-1}=\kappa^{-1},
\]
and use the fixed step size $\Delta t=\eta/\kappa$.

We use the Gaussian averages $g(m,c)$ and $H(m,c)$ defined
in \eqref{eq:gH}, with the potential $V_\kappa$.
Integration of \eqref{eq:bump-potential} gives
\begin{equation}
\label{eq:disc-bump-center-gradient}
    V_\kappa'(x_j)
    =x_j+J_\kappa\left(N_\kappa-j+\frac12\right).
\end{equation}
Indeed, each bump centered in $(0,x_j)$ contributes its
full mass $J_\kappa$, while the bump centered at $x_j$
contributes half. Moreover, for $|x-x_j|\leq w_\kappa/2$, we have $V_\kappa''(x)=\kappa$ and hence $V_\kappa'(x) = V_\kappa'(x_j) + \kappa(x-x_j)$.
Since $1\leq V_\kappa''\leq\kappa$, we have, for every $x\in\R$,
\[
    |V_\kappa'(x)-V_\kappa'(x_j)-\kappa(x-x_j)|
    \leq\kappa
       \left(|x-x_j|-\frac{w_\kappa}{2}\right)_+.
\]

Suppose that $|m-x_j|\leq\frac{w_\kappa}{8}$ and $|\kappa c-1|\leq\frac18$.
For $X\sim\N(m,c)$, the preceding affine identities hold
whenever $|X-m|\leq3w_\kappa/8$. Gaussian tail estimates
therefore give
\[
\begin{aligned}
    &|H(m,c)-\kappa|
    \leq
       2\kappa\exp\left(-\frac{9w_\kappa^2}{128c}\right),\\
    &|g(m,c)+V_\kappa'(x_j)+\kappa(m-x_j)|
    \leq
       \kappa\sqrt{\frac{2c}{\pi}}
       \exp\left(-\frac{9w_\kappa^2}{128c}\right).
\end{aligned}
\]
Since $c\leq9/(8\kappa)$ and $w_\kappa=\Theta(\kappa)$,
there are constants $C,\gamma>0$, which are independent of $\kappa$ and $j$, such that
\begin{equation}
\label{eq:disc-bump-average-error}
    |H(m,c)-\kappa|
    +|g(m,c)+V_\kappa'(x_j)+\kappa(m-x_j)|
    \leq C\kappa e^{-\gamma\kappa^3}.
\end{equation}

We now show that the iterates remain in these neighborhoods.
For the Riemannian update,
\[
    \kappa c_{j+1}
    =\kappa c_j
       \exp\left(\Delta t[1-c_jH(m_j,c_j)]\right),
\]
whereas the Bregman update gives
\[
    \kappa c_{j+1}
    =\frac{(1+\Delta t)\kappa c_j}
           {1+\Delta t\,c_jH(m_j,c_j)}.
\]
In either case, the right-hand side equals one when
$\kappa c_j=1$ and $H(m_j,c_j)=\kappa$.
For $|\kappa c_j-1|\leq1/8$, differentiation and
\eqref{eq:disc-bump-average-error} give
\[
    |\kappa c_{j+1}-1|
    \leq
    \left(1-\frac{\Delta t}{2}\right)
       |\kappa c_j-1|
    +C\Delta t\,e^{-\gamma\kappa^3}
\]
for sufficiently large $\kappa$.
Since $\kappa c_0=1$, summing this inequality yields
\begin{equation}
\label{eq:disc-bump-cov-error}
    |\kappa c_j-1|
    \leq C e^{-\gamma\kappa^3}.
\end{equation}

For the mean update, we use
$m_{j+1}=m_j+\Delta t\,c_jg(m_j,c_j)$ and
\eqref{eq:center-recursion}. As long as the iterate remains
in the stated neighborhood,
\eqref{eq:disc-bump-average-error} gives
\[
    m_{j+1}-x_{j+1}
    =(1-\Delta t\,\kappa c_j)(m_j-x_j) -\frac{\Delta t}{\kappa}
          (\kappa c_j-1)V_\kappa'(x_j)
       +O(\Delta t\,e^{-\gamma\kappa^3}).
\]
By \eqref{eq:disc-bump-center-gradient},
$|V_\kappa'(x_j)|=O(\kappa^4/\eta)$.
Combining this with \eqref{eq:disc-bump-cov-error},
we obtain
\[
    |m_{j+1}-x_{j+1}|
    \leq
    \left(1-\frac{7\Delta t}{8}\right)
       |m_j-x_j|
    +C\kappa^2e^{-\gamma\kappa^3}.
\]
As $m_0=x_0$ and $\Delta t=\eta/\kappa$,
geometric summation gives
\[
    |m_j-x_j|
    \leq C_\eta\kappa^3e^{-\gamma\kappa^3}.
\]

To justify the neighborhood assumptions, suppose that $j\leq N_\kappa$
is the first index at which either
$|m_j-x_j|>w_\kappa/8$ or $|\kappa c_j-1|>1/8$.
Since both bounds hold at $j=0$, all preceding iterates satisfy
the neighborhood assumptions. The error recursions therefore apply up to index $j$, giving
\[
    |m_j-x_j|+|\kappa c_j-1|
    \leq C_\eta\kappa^3e^{-\gamma\kappa^3}
    <\min\left\{\frac{w_\kappa}{8},\frac18\right\}
\]
for sufficiently large $\kappa$, which leads to a contradiction.
Hence the neighborhood assumptions hold for all
$0\leq j\leq N_\kappa$, and
\begin{equation}
\label{eq:disc-bump-shadow}
    |m_j-x_j|+|\kappa c_j-1|
    \leq C_\eta\kappa^3e^{-\gamma\kappa^3},
    \qquad 0\leq j\leq N_\kappa.
\end{equation}

It remains to compare the objective gaps.
Since $V_\kappa$ is even, $g(0,\kappa^{-1})=0$.
Furthermore,
$-\partial_m g(m,\kappa^{-1})
=H(m,\kappa^{-1})\geq1$.
Consequently, by \eqref{eq:disc-bump-separation},
\begin{equation}
\label{eq:disc-bump-gap-lower}
\begin{aligned}
    \Delta(x_j,\kappa^{-1})
    &=\Delta(0,\kappa^{-1})
      -\int_0^{x_j}g(u,\kappa^{-1})\dd u \geq\Delta(0,\kappa^{-1})+\frac{x_j^2}{2} \geq\Delta(0,\kappa^{-1})+\frac9{32}x_0^2.
\end{aligned}
\end{equation}
On the other hand, integrating
\eqref{eq:bump-potential} gives $|V_\kappa'(x)| \leq |x|+J_\kappa(N_\kappa+1)$,
hence
\[
    \Delta(x_0,\kappa^{-1})
    \leq\Delta(0,\kappa^{-1})+\frac{x_0^2}{2} +
       \left[J_\kappa(N_\kappa+1)
             +\sqrt{\frac{2}{\pi\kappa}}\right]x_0 \leq\Delta(0,\kappa^{-1})+2x_0^2,
\]
where we used $J_\kappa(N_\kappa+1)\leq x_0$,
which holds for sufficiently large $Y$ and $\kappa$.
Together with \eqref{eq:disc-bump-gap-lower}, this gives
\[
    \Delta(x_j,\kappa^{-1})
    \geq\frac9{64}\Delta(x_0,\kappa^{-1}).
\]

Finally, on the neighborhoods considered above, we bound the derivatives of the energy functional
\[
    |\partial_m\mathcal E|\leq C_\eta\kappa^4,
    \qquad
    |\partial_c\mathcal E|
    =\frac12|H-c^{-1}|\leq C\kappa.
\]
The segment joining $(m_j,c_j)$ to
$(x_j,\kappa^{-1})$ lies in the same neighborhood.
Using \eqref{eq:disc-bump-shadow}, we obtain
\[
    |\Delta(m_j,c_j)-\Delta(x_j,\kappa^{-1})|
    \leq C_\eta\kappa^4|m_j-x_j|
         +C|\kappa c_j-1| =o(x_0^2)
\]
uniformly for $0\leq j\leq N_\kappa$.
Since \eqref{eq:disc-bump-gap-lower} also gives
$\Delta(a_0)\geq x_0^2/2$, the error is negligible
relative to the initial objective gap. Therefore,
for all sufficiently large $\kappa$,
\[
    \Delta(a_j)\geq\frac9{128}\Delta(a_0),
    \qquad 0\leq j\leq N_\kappa,
\]
which completes the proof.
\end{proof}

\section{Technical details for stochastic Fisher--Rao updates}
\label{app:full-stochastic-statements}

\subsection{Affine equivariance}
\label{app:stochastic-initialization}

\begin{proposition}[Affine equivariance of the sampled updates]
\label{prop:stochastic-affine-equivariance}
    Under an invertible affine change of variables $x=b+Sz$, the inverse-Hessian initialization and both
    sampled updates in Algorithm~\ref{alg:stochastic-Riem} commute with the transformation in
    distribution, for either mean estimator.
\end{proposition}

\begin{proof}
    Transform the potential and Gaussian parameters as in Proposition~\ref{prop:affine-equivariance}, so
    $\widehat V(z)=V(b+Sz)$, $\widehat m=S^{-1}(m-b)$, and $\widehat C=S^{-1}CS^{-\top}$. The chain rule
    gives $\nabla^2\widehat V(z)=S^\top\nabla^2V(b+Sz)S$, so the inverse-Hessian initialization
    transforms as a covariance.

    Conditionally on the current iterate, the transformed samples $\widehat X_j=S^{-1}(X_j-b)$ are
    independent with law $\N(\widehat m,\widehat C)$. The identities
    \begin{equation*}
        \nabla\widehat V(\widehat X_j)=S^\top\nabla V(X_j),\qquad \widehat C^{-1}(\widehat X_j-\widehat m)=S^\top C^{-1}(X_j-m)
    \end{equation*}
    show that both sampled mean estimates transform by $S^\top$, while the sampled Hessian transforms by
    congruence with $S$. The argument in the proof of Proposition~\ref{prop:affine-equivariance}
    therefore applies with the sampled quantities in place of the exact expectations. Coupling the
    batches in this manner at each iteration proves equality in law.
\end{proof}

\subsection{Sampling variance}
\label{app:stochastic-variance}

\begin{proof}[Proof of Proposition~\ref{prop:mean-estimator-variance}]
    Fix $a=(m,C)$ and write $X=m+C^{1/2}Z$, where $Z\sim\N(0,\Id)$, and $M=C^{1/2}H(a)C^{1/2}$. The
    weighted one-sample scores for plain sampling and STL are $-C^{1/2}\nabla V(X)$ and
    $-C^{1/2}\nabla V(X)+Z$, respectively. Their Jacobians with respect to $Z$ are
    $-C^{1/2}\nabla^2V(X)C^{1/2}$ and $\Id-C^{1/2}\nabla^2V(X)C^{1/2}$. By the Gaussian Poincar\'e
    inequality \citep[Proposition~4.1.1]{bakry2014analysis} and independence of the samples,
    \begin{equation*}
        \begin{aligned}
            \E \left[\norm{C^{1/2}(\widehat g_{\mathrm{plain}}-g(a))}^2 \right]&\leq\frac{\norm M_{\Frob}^2+\Psi(a)}{B},\\
            \E \left[\norm{C^{1/2}(\widehat g_{\mathrm{STL}}-g(a))}^2 \right]&\leq\frac{\norm{\Id-M}_{\Frob}^2+\Psi(a)}{B},
        \end{aligned}
    \end{equation*}
    where the second moments of the Jacobians have been decomposed into their squared means and
    variances. By \eqref{eq:FR-metric}, the covariance contribution is
    \begin{equation*}
        \frac12\E \left[\norm{C^{1/2}(\widehat H-H(a))C^{1/2}}_{\Frob}^2 \right]=\frac{\Psi(a)}{2B}.
    \end{equation*}
    Adding the mean and covariance contributions proves \eqref{eq:plain-STL-variance}.

    Gaussian integration by parts gives $\E[Z^\top C^{1/2}\nabla V(X)]=\Tr M$. Since $\E[Z]=0$ and
    $\E[\norm Z^2]=d$, adding $Z$ to the weighted plain score changes its one-sample variance by
    $d-2\Tr M$. The covariance estimator is the same in both cases, so division by $B$ proves the
    variance identity.
\end{proof}

\begin{figure}[!htbp]
\centering
\begin{tikzpicture}

\def\alphac{0.666666667}
\def\betac{2}
\def\qval{1.323303697}
\def\tval{1.329144675}
\def\epsc{0.24}
\pgfmathsetmacro{\rootq}{sqrt(\qval)}

\begin{axis}[
    width=0.72\textwidth,
    height=4.6cm,
    scale only axis,
    xmin=-3,xmax=3,
    ymin=0,ymax=2.28,
    axis lines=left,
    axis line style={black!60},
    tick style={black!60},
    xtick={-\rootq,0,\rootq},
    xticklabels={$-\sqrt q$,$0$,$\sqrt q$},
    ytick={\alphac,1,\betac},
    yticklabels={$\alpha$,$1$,$\beta$},
    xlabel={$x$},
    ylabel={$v_\epsilon''(x)$},
    xlabel style={font=\footnotesize},
    ylabel style={font=\footnotesize},
    tick label style={font=\scriptsize},
    declare function={
        s(\x)=(\x*\x-\tval)/\epsc;
        psi(\u)=ifthenelse(\u<=-1,0,
            ifthenelse(\u>=1,1,
            1/(1+exp(max(-16,min(16,-2*\u/max(0.0001,1-\u*\u)))))));
    },
]

\addplot[draw=none,fill=gvired!10] coordinates {
    (-3,0) (-\rootq,0) (-\rootq,2.28) (-3,2.28)
} \closedcycle;

\addplot[draw=none,fill=gvired!10] coordinates {
    (\rootq,0) (3,0) (3,2.28) (\rootq,2.28)
} \closedcycle;

\addplot[black!45,densely dashed,line width=0.6pt]
    coordinates {(-3,1) (3,1)};

\addplot[black!80,densely dashed,line width=0.8pt] coordinates {
    (-3,\betac) (-\rootq,\betac) (-\rootq,\alphac)
    (\rootq,\alphac) (\rootq,\betac) (3,\betac)
};

\addplot[gviblue,line width=1.05pt,domain=-3:3,samples=401]
    {\alphac+(\betac-\alphac)*psi(s(x))};

\addplot[black!55,line width=0.8pt,domain=-3:3,samples=151]
    {0.52*exp(-x^2/2)};

\node[font=\footnotesize] at (axis cs:-2.08,2.16) {$p/2$};
\node[font=\footnotesize] at (axis cs:0,2.16) {$1-p$};
\node[font=\footnotesize] at (axis cs:2.08,2.16) {$p/2$};

\end{axis}
\end{tikzpicture}
\caption{Sharpness construction for the Hessian variance bound with $\kappa=3$ and $\epsilon=0.24$.
The smooth curvature profile $v_\epsilon''$ (blue) approaches the two-valued limit (black dashed) as $\epsilon\downarrow0$.
The shaded regions indicate the Gaussian tails of total probability $p$, and the gray curve is the rescaled standard Gaussian density.}
\label{fig:sharpness-hessian-variance}
\end{figure}
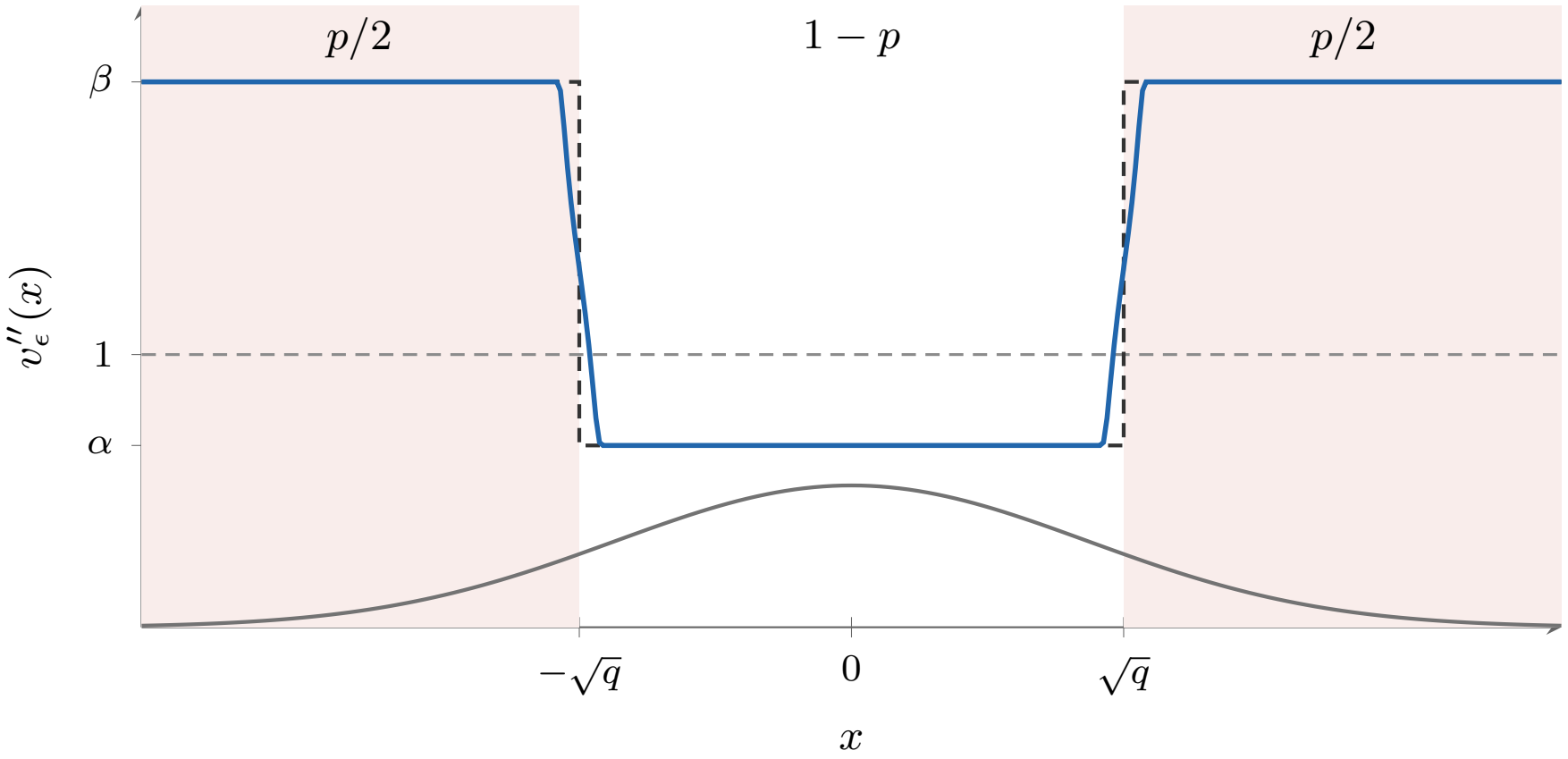

\begin{proof}[Proof of Proposition~\ref{prop:sharp-Hessian-variance}]
    Take $P=P_{\mathrm{aff}}$ and write
    \begin{equation*}
        L=\alpha_P W^{1/2}P^{-1}W^{1/2},\qquad D=W^{1/2}\nabla^2V(X)W^{1/2},\qquad M=\E[D].
    \end{equation*}
    The curvature bounds give $L\preceq D\preceq\kappa_PL$. Since the trace of the product of two
    positive semidefinite matrices is nonnegative,
    \begin{equation*}
        0\leq\Tr\bigl((D-L)(\kappa_PL-D)\bigr)=(\kappa_P+1)\Tr(LD)-\Tr D^2-\kappa_P\Tr L^2.
    \end{equation*}
    Taking expectations, subtracting $\Tr M^2$, and completing the square, we obtain
    \begin{align*}
        \E[\norm{D-M}_{\Frob}^2]&\leq(\kappa_P+1)\Tr(LM)-\kappa_P\Tr L^2-\Tr M^2\\
        &=\frac{(\kappa_P-1)^2}{4\kappa_P}\norm M_{\Frob}^2-\kappa_P\norm{L-\frac{\kappa_P+1}{2\kappa_P}M}_{\Frob}^2
        \leq\frac{(\kappa_P-1)^2}{4\kappa_P}\norm M_{\Frob}^2.
    \end{align*}
    Since $\kappa_P=\kappa_{\mathrm{aff}}$, this proves the
    weighted estimate. For $W=C$, the
    Fisher--Rao gradient formula \eqref{eq:FR-gradient-norm} gives
    $\norm M_{\Frob}^2\leq2d+2\norm{M-\Id}_{\Frob}^2\leq2d+4\norm{\grad\mathcal E(a)}_a^2$, which yields
    \eqref{eq:sharp-Psi-curvature}. At $a=a_\star$, we have $M=\Id$ by \eqref{eq:optimality-conditions},
    hence $\Psi(a_\star)\leq d v_{\mathrm{aff}}$. The covariance contribution $\Psi(a_\star)/(2B)$ and
    \eqref{eq:plain-STL-variance} give the two-sided bound on $\mathsf V_{\mathrm{STL}}(a_\star)$.

    \emph{Sharpness.} We construct a separable potential whose curvature profile is illustrated in Figure~\ref{fig:sharpness-hessian-variance}. Fix $\kappa>1$ and choose
    \begin{equation*}
        \alpha=\frac{\kappa+1}{2\kappa},\qquad \beta=\frac{\kappa+1}{2},\qquad p=\frac1{\kappa+1}.
    \end{equation*}
    These satisfy $\beta/\alpha=\kappa$ and $(1-p)\alpha+p\beta=1$. Let $Z\sim\N(0,\Id_d)$ and choose
    $q>0$ such that $\mathbb P(Z_1^2>q)=p$. Let $\psi$ be a smooth nondecreasing function equal to zero
    on $(-\infty,-1]$ and one on $[1,\infty)$. For $0<\epsilon<q/3$, define $v_\epsilon$ on $\R$ by
    \begin{equation*}
        v_\epsilon''(x)=\alpha+(\beta-\alpha)\psi\left(\frac{x^2-t_\epsilon}{\epsilon}\right),\qquad
        v_\epsilon(0)=v_\epsilon'(0)=0,
    \end{equation*}
    where $t_\epsilon\in[q-\epsilon,q+\epsilon]$ is chosen so that $\E[v_\epsilon''(Z_1)]=1$. Such a
    choice exists by continuity, since
    \begin{equation*}
        \E\left[\psi\left(\frac{Z_1^2-q-\epsilon}{\epsilon}\right)\right]\leq p\leq\E\left[\psi\left(\frac{Z_1^2-q+\epsilon}{\epsilon}\right)\right].
    \end{equation*}
    Set $V_\epsilon(x)=\sum_{i=1}^d v_\epsilon(x_i)$. By construction, $V_\epsilon$ is smooth and even,
    with $\alpha\Id\preceq\nabla^2V_\epsilon\preceq\beta\Id$. Moreover, $\E[\nabla V_\epsilon(Z)]=0$ and
    $\E[\nabla^2V_\epsilon(Z)]=\Id$, so $a_\star=(0,\Id)$ by \eqref{eq:optimality-conditions}.

    The Hessian equals $\alpha\Id$ at the origin and $\beta\Id$ when every coordinate is sufficiently
    large in absolute value. Hence, for any $P\succ0$,
    \begin{equation*}
        \kappa_P\geq\frac{\beta\lambda_{\max}(P)}{\alpha\lambda_{\min}(P)}\geq\kappa,
    \end{equation*}
    while $P=\Id$ gives equality. In particular, $\kappa_I=\kappa_\star=\kappa_{\mathrm{aff}}=\kappa$.
    Since $|t_\epsilon-q|\leq\epsilon$ and $\mathbb P(Z_1^2=q)=0$, we have
    \begin{equation*}
        v_\epsilon''(Z_1)\longrightarrow\alpha+(\beta-\alpha)\mathbf 1_{\{Z_1^2>q\}}
        \qquad\text{almost surely as }\epsilon\downarrow0.
    \end{equation*}
    As $\alpha\leq v_\epsilon''\leq\beta$, dominated convergence gives
    \begin{equation*}
        \Psi(a_\star) =d\,\E[(v_\epsilon''(Z_1)-1)^2]
        \longrightarrow d\left[(1-p)(1-\alpha)^2+p(\beta-1)^2\right]=\frac{d(\kappa-1)^2}{4\kappa}.
    \end{equation*}
\end{proof}

\subsection{One-step descent}
\label{app:stochastic-descent}

\begin{lemma}[Stochastic descent]
\label{lem:sampled-one-step}
    Fix $P\succ0$ and work in $P$-normalized coordinates. Suppose $a=(m,C)$ satisfies
    $C\preceq\alpha_P^{-1}\Id$ and $0<\Delta t\leq\kappa_P^{-1}$. Let $a^+$ be obtained by either sampled
    update and write $M=C^{1/2}H(a)C^{1/2}$. For either mean estimator, the Riemannian update satisfies
    \begin{equation*}
        \E[\Delta(a^+)]\leq\Delta(a)-\Delta t(1-\kappa_P\Delta t)\norm{\grad\mathcal E(a)}_a^2+\kappa_P\Delta t^2\mathsf V(a),
    \end{equation*}
    while the Bregman update satisfies
    \begin{equation*}
        \begin{aligned}
            \E[\Delta(a^+)]\leq{}&\Delta(a)-\Delta t(1-\kappa_P\Delta t)g(a)^\top Cg(a)\\
            &-\Delta t\left(\frac12-\kappa_P\Delta t\right)\norm{\Id-M}_{\Frob}^2+\kappa_P\Delta t^2\left(\mathsf V(a)+\frac{\Psi(a)}{4B}\right).
        \end{aligned}
    \end{equation*}
    The expectations are over the batch drawn at $a$.
\end{lemma}

\begin{proof}
    Write $\widehat M=C^{1/2}\widehat HC^{1/2}$. Both updates can be expressed through the retraction as
    $a^+=\operatorname{Retr}_a(\Delta t\,C\widehat g,C^{1/2}WC^{1/2})$, where
    \begin{equation*}
        W=\begin{cases}
            \Delta t(\Id-\widehat M),&\text{Riemannian},\\
            \log(1+\Delta t)\Id-\log(\Id+\Delta t\,\widehat M),&\text{Bregman}.
        \end{cases}
    \end{equation*}
    The sampled curvature bounds and $C\preceq\alpha_P^{-1}\Id$ give
    $0\preceq\widehat M\preceq\kappa_P\Id$. For $0\leq x\leq\kappa_P$, the identity
    \begin{equation*}
        \log\frac{1+\Delta t}{1+\Delta t\,x}=\int_x^1\frac{\Delta t}{1+\Delta t\,s}\,\dd s
    \end{equation*}
    yields
    \begin{align*}
        \abs{\log\frac{1+\Delta t}{1+\Delta t\,x}} \leq\Delta t|1-x|,\qquad
        \abs{\log\frac{1+\Delta t}{1+\Delta t\,x}-\Delta t(1-x)}\leq\kappa_P\Delta t^2|1-x|.
    \end{align*}
    Applying these bounds to the eigenvalues of $\widehat M$, we obtain
    $\norm W_{\op}\leq\kappa_P\Delta t\leq1$ and
    $\norm W_{\Frob}\leq\Delta t\norm{\Id-\widehat M}_{\Frob}$ for both updates. For the Bregman update
    we also have
    \begin{equation*}
        \norm{W-\Delta t(\Id-\widehat M)}_{\Frob}\leq\kappa_P\Delta t^2\norm{\Id-\widehat M}_{\Frob}.
    \end{equation*}
    This remainder is identically zero for the Riemannian update. By
    Lemma~\ref{lem:retraction-smoothness} with $\Lambda=\alpha_P^{-1}$ and the bound on
    $\norm W_{\Frob}$,
    \begin{align*}
         \Delta(a^+)-\Delta(a) 
        &\leq-\Delta t\,g(a)^\top C\widehat g-\frac12\Tr((\Id-M)W)
        +\kappa_P\Delta t^2\left(\widehat g^\top C\widehat g+\frac12\norm{\Id-\widehat M}_{\Frob}^2\right)\\
        &=-\Delta t\inner{\grad\mathcal E(a)}{\widehat{\grad}\mathcal E(a)}_a+\kappa_P\Delta t^2 \|\widehat{\grad}\mathcal E(a)\|_a^2\\
        &\qquad -\frac12\Tr\left((\Id-M)[W-\Delta t(\Id-\widehat M)]\right).
    \end{align*}
    The sampled gradient is unbiased and
    $\E [\|\widehat{\grad}\mathcal E(a)\|_a^2] =\norm{\grad\mathcal E(a)}_a^2+\mathsf V(a)$. For the
    Riemannian update, the trace remainder vanishes, so taking expectations proves the claimed estimate.

    For the Bregman update, unbiasedness and independence of the samples give
    \begin{equation*}
        \E[\|\Id-\widehat M\|_{\Frob}^2]=\norm{\Id-M}_{\Frob}^2+\frac{\Psi(a)}{B}.
    \end{equation*}
    By the remainder bound and Cauchy--Schwarz,
    \begin{align*}
        -\frac12\E\left[\Tr\left((\Id-M)[W-\Delta t(\Id-\widehat M)]\right)\right]
        &\leq\frac{\kappa_P\Delta t^2}{2}\norm{\Id-M}_{\Frob}\sqrt{\norm{\Id-M}_{\Frob}^2+\frac{\Psi(a)}B}\\
        &\leq\frac{\kappa_P\Delta t^2}{2}\norm{\Id-M}_{\Frob}^2+\frac{\kappa_P\Delta t^2}{4B}\Psi(a),
    \end{align*}
    where the last inequality uses $\sqrt{x(x+y)}\leq x+y/2$ for $x,y\geq0$. Taking expectations in the
    descent estimate and using \eqref{eq:FR-gradient-norm} gives the claimed Bregman estimate.
\end{proof}

\section{Technical details for local convergence}
\label{app:technical-statements}

Throughout this appendix, we work in $C_\star$-normalized coordinates,
so that $a_\star=(0,\Id)$ and, for $Z\sim\N(0,\Id)$, $\E[\nabla V(Z)]=0$ and $\E[\nabla^2V(Z)]=\Id$.

\subsection{Linearization and spectral bounds}
\label{app:local-spectrum}

\begin{lemma}[Gaussian weighted-Hessian moment]
\label{lem:local-weighted-Hessian}
    Under Assumption~\ref{assump:logconcave-smooth},
    for every $X\in\Sym(d)$,
    \begin{equation*}
        \E[(XZ)^\top\nabla^2V(Z)(XZ)]
        \leq\min\left\{\beta_\star,
            32\left(\log(4\beta_\star)
              +\sqrt{d\log(4\beta_\star)}\right)
            \right\}\norm X_{\Frob}^2.
    \end{equation*}
\end{lemma}

\begin{proof}
    Orthogonal invariance allows us to take
    $X=\diag(\lambda_1,\ldots,\lambda_d)$.
    Gaussian integration by parts gives
    \begin{equation}
    \label{eq:local-weighted-Hessian-identity}
        \E[(XZ)^\top\nabla^2V(Z)(XZ)]
        =\norm X_{\Frob}^2
          +\E\left[\Tr(X\nabla^2V(Z))
                  (Z^\top XZ-\Tr X)\right].
    \end{equation}
    Indeed, for $i\ne j$,
    \[
        \E[Z_iZ_j\partial_{ij}V(Z)]
        =\E[(Z_j^2-1)\partial_{ii}V(Z)],
    \]
    and the diagonal terms satisfy the corresponding identity
    after subtracting $\E[\partial_{ii}V(Z)]=1$.
    These integrations by parts are valid for $V\in C^2$
    by mollification and the uniform Hessian bound.

    The Gaussian moment-generating function gives
    \[
            \log\E[e^{s(Z^\top XZ-\Tr X)}]
            =-\frac12\sum_{i=1}^d
                \bigl[\log(1-2s\lambda_i)+2s\lambda_i\bigr]
            \leq\frac{s^2\norm X_{\Frob}^2}
                       {1-2|s|\norm X_{\op}},
    \]
    whenever $2|s|\norm X_{\op}<1$.
    Applying the Chernoff bound to both signs gives the
    Laurent--Massart estimate \citep{laurent2000adaptive}
    for arbitrary real eigenvalues:
    \[
        \mathbb P\left(
            |Z^\top XZ-\Tr X|
            >2\norm X_{\Frob}\sqrt v
                 +2\norm X_{\op}v\right)
        \leq2e^{-v},\qquad v\geq0.
    \]
    Write $t=\log(4\beta_\star)\geq1$. Since
    $|\Tr(X\nabla^2V(Z))|
        \leq\Tr(|X|\nabla^2V(Z))$, $\E[\Tr(|X|\nabla^2V(Z))]=\Tr|X|$, 
    and $\Tr(|X|\nabla^2V(Z))\leq\beta_\star\Tr|X|$,
    truncating the centered quadratic form at
    $2\norm X_{\Frob}\sqrt t+2\norm X_{\op}t$
    and integrating the tail yields
    \begin{equation}
    \label{eq:local-weighted-Hessian-tail}
        \left|\E\left[\Tr(X\nabla^2V(Z))
                  (Z^\top XZ-\Tr X)\right]\right|
        \leq4\Tr|X|
            \left(\norm X_{\Frob}\sqrt t+\norm X_{\op}t\right).
    \end{equation}

    If $X$ has at most $r$ nonzero diagonal entries, let $S$
    be their indices. The chi-square tail bound gives, with
    $A=r+2\sqrt{rt}+2t$,
    \[
        \E\left[\sum_{i\in S}Z_i^2;
                   \sum_{i\in S}Z_i^2>A\right]
        \leq e^{-t}(r+3\sqrt{rt}+4t).
    \]
    On the complementary event,
    $(XZ)(XZ)^\top\preceq AX^2$. Since
    $\E[\nabla^2V(Z)]=\Id$ and $\beta_\star e^{-t}=1/4$,
    \begin{equation}
    \label{eq:local-weighted-Hessian-sparse}
    \begin{aligned}
        \E[(XZ)^\top\nabla^2V(Z)(XZ)]
        &\leq A\norm X_{\Frob}^2
           +\beta_\star\norm X_{\Frob}^2
                \E\left[\sum_{i\in S}Z_i^2;
                   \sum_{i\in S}Z_i^2>A\right]\\
        &\leq3(r+\sqrt{rt}+t)\norm X_{\Frob}^2.
    \end{aligned}
    \end{equation}

    Normalize $\norm X_{\Frob}=1$. If $d\leq2t$,
    \eqref{eq:local-weighted-Hessian-sparse} gives
    $\E[(XZ)^\top\nabla^2V(Z)(XZ)]\leq14t$.
    Otherwise let $X_1$ retain the $\lceil t\rceil$ largest
    diagonal entries of $X$ in absolute value, and put
    $X_2=X-X_1$. Then
    \[
        \E[(X_1Z)^\top\nabla^2V(Z)(X_1Z)]\leq14t,
        \qquad
        \norm{X_2}_{\op}\leq t^{-1/2},
        \qquad \Tr|X_2|\leq\sqrt d\norm{X_2}_{\Frob}.
    \]
    By \eqref{eq:local-weighted-Hessian-identity} and
    \eqref{eq:local-weighted-Hessian-tail},
    \[
        \E[(X_2Z)^\top\nabla^2V(Z)(X_2Z)]
        \leq\norm{X_2}_{\Frob}^2
             +4\sqrt{dt}\left(
                 \norm{X_2}_{\Frob}^2+
                 \norm{X_2}_{\Frob}\right)
        \leq9\sqrt{dt}.
    \]
    Positivity of $\nabla^2V(Z)$ gives
    \begin{align*}
        \E[(XZ)^\top\nabla^2V(Z)(XZ)]
        &\leq2\E[(X_1Z)^\top\nabla^2V(Z)(X_1Z)]
             +2\E[(X_2Z)^\top\nabla^2V(Z)(X_2Z)]\\
        &\leq28t+18\sqrt{dt}
        \leq32(t+\sqrt{dt}).
    \end{align*}
    Restoring $\norm X_{\Frob}$ proves the second bound.
    The first follows directly from
    $\nabla^2V(Z)\preceq\beta_\star\Id$.
\end{proof}

\begin{proof}[Proof of Theorem~\ref{thm:local-linearized-generator}]
    We first derive the quadratic form \eqref{eq:local-quadratic-form-mechanism}.
    For $(u,X)\in\R^d\times\Sym(d)$, consider
    $m_\varepsilon=\varepsilon u$ and
    $C_\varepsilon=\Id+\varepsilon X$. Since
    \[
        C_\varepsilon^{1/2}
        =\Id+\frac{\varepsilon}{2}X
          -\frac{\varepsilon^2}{8}X^2+o(\varepsilon^2),
    \]
    differentiation of the expected potential gives
    \begin{align*}
        &\qquad\left.\frac{\dd^2}{\dd\varepsilon^2}
        \E[V(m_\varepsilon+C_\varepsilon^{1/2}Z)]
        \right|_{\varepsilon=0}\\
        &=\E\left[
            \left(u+\frac12XZ\right)^\top\nabla^2V(Z)
            \left(u+\frac12XZ\right)\right]
          -\frac14\E[\nabla V(Z)^\top X^2Z]\\
        &=\E\left[
            \left(u+\frac12XZ\right)^\top\nabla^2V(Z)
            \left(u+\frac12XZ\right)\right]
          -\frac14\norm X_{\Frob}^2,
    \end{align*}
    where the second equality follows from Gaussian integration by parts.
    The second derivative of $-\frac12\log\det C_\varepsilon$
    is $\frac12\norm X_{\Frob}^2$.
    At the optimizer, the derivative of the Fisher--Rao gradient
    represents $\mathrm D^2\mathcal E(a_\star)$ in the fixed inner
    product \eqref{eq:local-equilibrium-norms}. This proves
    \eqref{eq:local-quadratic-form-mechanism}, as well as
    self-adjointness and positive definiteness of $\mathcal L_\star$.

    To bound its spectrum, we use Lemma~\ref{lem:local-weighted-Hessian}. Weighted Cauchy--Schwarz and $\E[\nabla^2V(Z)]=\Id$ imply
    \begin{equation*}
        \norm{\E[\nabla^2V(Z)XZ]}^2
        \leq\E[(XZ)^\top\nabla^2V(Z)(XZ)].
    \end{equation*}
    Expanding the quadratic form and completing the square,
    \begin{align*}
        Q_\star(u,X)
        ={}&\norm{u+\frac12\E[\nabla^2V(Z)XZ]}^2
          +\frac14\norm X_{\Frob}^2\\
        &+\frac14\left(
            \E[(XZ)^\top\nabla^2V(Z)(XZ)]
            -\norm{\E[\nabla^2V(Z)XZ]}^2\right)\\
        \geq{}&\norm{u+\frac12\E[\nabla^2V(Z)XZ]}^2
             +\frac14\norm X_{\Frob}^2.
    \end{align*}
    Consequently,
    \begin{align*}
        \norm{(u,X)}_\star^2
        &\leq 2\norm{u+\frac12\E[\nabla^2V(Z)XZ]}^2
             +\frac12\norm{\E[\nabla^2V(Z)XZ]}^2
             +\frac12\norm X_{\Frob}^2\\
        &\leq 2Q_\star(u,X)
             +\frac12\E[(XZ)^\top\nabla^2V(Z)(XZ)]
             +\frac12\norm X_{\Frob}^2\\
        &\lesssim\left(1+\min\left\{\beta_\star,
             \log(4\beta_\star)+\sqrt{d\log(4\beta_\star)}
             \right\}\right)Q_\star(u,X).
    \end{align*}
    Similarly,
    \begin{align*}
        Q_\star(u,X)
        &\leq 2\norm u^2
            +\frac12\E[(XZ)^\top\nabla^2V(Z)(XZ)]
            +\frac14\norm X_{\Frob}^2\\
        &\lesssim\left(1+\min\left\{\beta_\star,
             \log(4\beta_\star)+\sqrt{d\log(4\beta_\star)}
             \right\}\right)\norm{(u,X)}_\star^2.
    \end{align*}
    These inequalities give the dimension-dependent bounds.
    Taking $X=0$ in the quadratic form gives
    $Q_\star(u,0)=\norm u^2$, so
    $\gamma_\star\leq1\leq\Lambda_\star$.
    Directly from \eqref{eq:local-quadratic-form-mechanism},
    since $\alpha_\star\leq1\leq\beta_\star$, we obtain
    \[
        \alpha_\star\norm{(u,X)}_\star^2
        \leq Q_\star(u,X)
        \leq\beta_\star\norm{(u,X)}_\star^2.
    \]
    More precisely, the preceding square-completion bound,
    with $\E[(XZ)^\top\nabla^2V(Z)(XZ)]
       \leq\beta_\star\norm X_{\Frob}^2$, gives
    $\norm{(u,X)}_\star^2
    \leq(4+2\beta_\star)Q_\star(u,X)$, and thus,
    \[
        \gamma_\star\geq
        \max\left\{\frac{\beta_\star}{\kappa_\star},
                       \frac1{6\beta_\star}\right\}
        \geq\frac1{\sqrt{6\kappa_\star}}.
    \]
    As $\beta_\star\leq\kappa_\star$, we obtain
    \eqref{eq:local-gap-complexity}.
    The comparison \eqref{eq:local-global-spectral-comparison}
    follows from \eqref{eq:best-fixed-optimizer-comparison}.

    For a non-Gaussian target, we must have $\alpha_\star<1$:
    otherwise $\nabla^2V\succeq\Id$ and
    $\E[\nabla^2V(Z)]=\Id$ would imply
    $\nabla^2V\equiv\Id$. Moreover, for any nonzero $(u, X)$,
    \begin{align*}
        &\qquad Q_\star(u,X)-\alpha_\star\norm{(u,X)}_\star^2\\
        &=\E\left[\left(u+\frac12XZ\right)^\top
            (\nabla^2V(Z)-\alpha_\star\Id)
            \left(u+\frac12XZ\right)\right]
         +\frac{1-\alpha_\star}{4}\norm X_{\Frob}^2.
    \end{align*}
    This expression is positive if $X\neq0$.
    If $X=0$ and $u\neq0$, it equals $(1-\alpha_\star)\norm u^2>0$.
    Minimization over the unit sphere gives $\gamma_\star>\alpha_\star$.
    Finally, for a Gaussian target, $\nabla^2V\equiv\Id$ in these
    coordinates and $\mathcal L_\star=\Id$.
\end{proof}

\begin{proof}[Proof of Remark~\ref{rem:local-BW-comparison}]
    In $C_\star$-normalized coordinates, the Bures--Wasserstein
    tangent norm at $(0,\Id)$ is
    \[
        \norm{(u,X)}_{\mathrm{BW}}^2
        =\norm u^2+\frac14\norm X_{\Frob}^2;
    \]
    see also \citet{takatsu2011wasserstein}.
    Hence
    $\norm\xi_{\mathrm{BW}}^2\leq\norm\xi_\star^2
      \leq2\norm\xi_{\mathrm{BW}}^2$.
    At the optimizer, the two linearized gradient flows have
    the same objective Hessian and differ only in the metric.
    The generalized min--max principle gives
    \[
        \lambda_j^{\mathrm{FR}}
        \leq\lambda_j^{\mathrm{BW},C_\star}
        \leq2\lambda_j^{\mathrm{FR}},
        \qquad j=1,\ldots,d+\frac{d(d+1)}2.
    \]
\end{proof}

\subsection{Linearization of the discrete updates}
\label{app:local-discrete-linearization}

Using the weighted inner product \eqref{eq:local-KL-inner-product},
define the Bregman linearized generator
$\mathcal L_{\star,\Delta t}^{\mathrm{KL}}$ by
\begin{equation}
\label{eq:local-KL-linear-gap}
    \inner{\mathcal L_{\star,\Delta t}^{\mathrm{KL}}\xi}{\eta}_{\star,\Delta t}
    =\inner{\mathcal L_\star\xi}{\eta}_\star,
    \qquad
    \gamma_{\mathrm{KL},\Delta t}
    :=\lambda_{\min}(\mathcal L_{\star,\Delta t}^{\mathrm{KL}}).
\end{equation}

\begin{proposition}[Linearized Fisher--Rao updates]
\label{thm:local-asymptotic-rates}
    The derivatives at the optimizer are
    \[
        \mathrm D\Phi_{\mathrm R,\Delta t}(a_\star)
            =\Id-\Delta t\, \mathcal L_\star,
        \qquad
        \mathrm D\Phi_{\mathrm{KL},\Delta t}(a_\star)
            =\Id-\Delta t\, \mathcal L_{\star,\Delta t}^{\mathrm{KL}}.
    \]
    The Bregman generator is self-adjoint in
    $\inner{\cdot}{\cdot}_{\star,\Delta t}$, with
    \begin{equation}
    \label{eq:local-KL-spectral-comparison}
        \frac{\gamma_\star}{1+\Delta t}
        \leq\gamma_{\mathrm{KL},\Delta t}
        \leq\lambda_{\max}(\mathcal L_{\star,\Delta t}^{\mathrm{KL}})
        \leq\Lambda_\star.
    \end{equation}
    For $0<\Delta t\leq\Lambda_\star^{-1}$, the derivatives
    contract in their respective norms by
    $1-\Delta t\gamma_\star$ and
    $1-\Delta t\gamma_{\mathrm{KL},\Delta t}$.
\end{proposition}

\begin{proof}
    We recall that the Riemannian update is
    $\operatorname{Retr}_a(-\Delta t\grad\mathcal E(a))$.
    Since $\grad\mathcal E(a_\star)=0$ and the retraction
    has identity derivative at the zero tangent vector, its
    derivative at $a_\star$ is $\Id-\Delta t\mathcal L_\star$.

    For the Bregman update, let
    $\mathcal L_\star(u,X)=(v,Y)$. Differentiation of the
    flow at $a_\star$ gives
    \[
        \mathrm Dg(a_\star)[(u,X)]=-v,
        \qquad
        \mathrm DH(a_\star)[(u,X)]=Y-X.
    \]
    The common mean step has derivative $u-\Delta t v$.
    For the covariance step, use
    $C=\Id+\varepsilon X$ and
    $H=\Id+\varepsilon(Y-X)+o(\varepsilon)$ in
    \eqref{upd:KL}:
    \begin{align*}
        C^+
        &=(1+\Delta t)
          \left[(1+\Delta t)\Id
            +\varepsilon(\Delta t Y-(1+\Delta t)X)
            +o(\varepsilon)\right]^{-1}\\
        &=\Id+\varepsilon
          \left(X-\frac{\Delta t}{1+\Delta t}Y\right)
          +o(\varepsilon).
    \end{align*}
    Thus
    \[
        \mathrm D\Phi_{\mathrm{KL},\Delta t}(a_\star)(u,X)
        =\left(u-\Delta t v,
            X-\frac{\Delta t}{1+\Delta t}Y\right),
    \]
    which is equivalent to \eqref{eq:local-KL-linear-gap}.
    The latter identity also proves self-adjointness.
    Finally,
    \[
        \norm\xi_\star^2
        \leq\norm\xi_{\star,\Delta t}^2
        \leq(1+\Delta t)\norm\xi_\star^2,
    \]
    so the Rayleigh principle gives
    \eqref{eq:local-KL-spectral-comparison}. When
    $\Delta t\Lambda_\star\leq1$, both linearized maps have
    nonnegative spectra, proving the contraction factors.
\end{proof}

\subsection{Local neighborhood and convergence}
\label{app:local-objective-proof}

\begin{lemma}[Lower bound for the objective gap]
\label{lem:local-energy-coercivity}
    Let $a=(m,C)$, and let $s_1,\ldots,s_d$ be the
    eigenvalues of $C^{1/2}$. Then
    \begin{equation}
    \label{eq:local-energy-coercivity}
        \Delta(m,C)\geq
        \frac{\alpha_\star}{2}\norm m^2
        +\sum_{i=1}^d\left[
            s_i-1-\log s_i
            +\frac{\alpha_\star}{2}(s_i-1)^2\right].
    \end{equation}
    In particular,
    \begin{equation}
    \label{eq:local-explicit-sublevel-control}
        \Delta(a)\leq\frac1{32}
        \quad\Longrightarrow\quad
        \norm{a-a_\star}_\star^2
        \leq\frac8{\alpha_\star}\Delta(a).
    \end{equation}
    Equality holds in \eqref{eq:local-energy-coercivity}
    for the standard Gaussian target.
\end{lemma}

\begin{proof}
    Let $S=C^{1/2}$. Strong convexity, Gaussian integration
    by parts, and \eqref{eq:optimality-conditions} give
    \begin{align*}
        \Delta(m,C)
        &=\E[V(m+SZ)-V(Z)]-\log\det S\\
        &\geq\Tr(S-\Id)-\log\det S
            +\frac{\alpha_\star}{2}
                (\norm m^2+\norm{S-\Id}_{\Frob}^2).
    \end{align*}
    Diagonalizing $S$ proves \eqref{eq:local-energy-coercivity};
    and the inequality here is an equality for $V(z)=\norm z^2/2$.

    Since $s-1-\log s>1/32$ for $s\geq3/2$,
    $\Delta(a)\leq1/32$ implies $s_i<3/2$ for every $i$.
    Hence
    \[
        \norm{C-\Id}_{\Frob}^2
        =\sum_i(s_i+1)^2(s_i-1)^2
        \leq\frac{25}{4}\norm{S-\Id}_{\Frob}^2.
    \]
    Using \eqref{eq:local-energy-coercivity},
    \[
        \norm{a-a_\star}_\star^2
        \leq\frac{25}{8}
            (\norm m^2+\norm{S-\Id}_{\Frob}^2)
        \leq\frac{25}{4\alpha_\star}\Delta(a)
        \leq\frac8{\alpha_\star}\Delta(a).
    \]
\end{proof}

\begin{lemma}[Variation of the objective Hessian]
\label{lem:local-Hessian-variation}
    For $a=(m,C)$ with
    $\frac12\Id\preceq C\preceq\frac32\Id$,
    \begin{equation}
    \label{eq:averaged-objective-Hessian-modulus}
        \norm{\nabla_\star^2\mathcal E(a)-\mathcal L_\star}_{\star\to\star}
        \leq64\beta_\star\norm{a-a_\star}_\star.
    \end{equation}
    The Hessian is represented in the fixed inner product
    \eqref{eq:local-equilibrium-norms}.
\end{lemma}

\begin{proof}
    Write $y=C^{-1}(x-m)$, and let
    $\xi=(u,U)$ and $\eta=(v,W)$. Gaussian integration by
    parts gives
    \begin{equation}
    \label{eq:local-objective-Hessian-formula}
        \mathrm D^2\mathcal E(a)[\xi,\eta]
        =\E_{\rho_a}[\mathcal K_{\xi,\eta}(X)]
            +\frac12\Tr(C^{-1}UC^{-1}W),
    \end{equation}
    where
    \begin{align*}
        \mathcal K_{\xi,\eta}(x)
        &=u^\top\nabla^2V(x)v
         +\frac12u^\top\nabla^2V(x)Wy
         +\frac12v^\top\nabla^2V(x)Uy\\
        &\qquad +\frac14\left[
            y^\top U\nabla^2V(x)Wy
            -\Tr(C^{-1}U\nabla^2V(x)W)\right].
    \end{align*}

    Throughout the stated covariance band, $y$ is a centered
    Gaussian vector with covariance $C^{-1}$. In particular,
    \[
        \E_{\rho_a}[\norm{Uy}^4]
        \leq3[\Tr(UC^{-1}U)]^2
        \leq12\norm U_{\Frob}^4.
    \]
    Together with $\norm{\nabla^2V(x)}_{\op}\leq\beta_\star$,
    Cauchy--Schwarz gives
    \[
    \begin{aligned}
        \norm{\mathcal K_{\xi,\eta}}_{L^2(\rho_a)}
            &\leq\beta_\star\left[
                \norm u\norm v
                +\frac{\norm u\norm W_{\Frob}
                       +\norm v\norm U_{\Frob}}{\sqrt2}
                +\frac{\sqrt3+1}{2}
                    \norm U_{\Frob}\norm W_{\Frob}
            \right]\\
            &\leq 4\beta_\star\norm{\xi}_\star\norm{\eta}_\star,
    \end{aligned}
    \]
    where the last inequality follows from
        $\left\|
            \begin{pmatrix}
                1&1\\
                1&1+\sqrt3
            \end{pmatrix}
        \right\|_{\op}<4$.
    
    For $\zeta=(w,Y)$, the Gaussian density score is
    \[
        q_\zeta(x)=w^\top y
          +\frac12(y^\top Yy-\Tr(C^{-1}Y)),
        \qquad
        \norm{q_\zeta}_{L^2(\rho_a)}
        \leq2\norm{\zeta}_\star.
    \]
    At fixed $x$,
    \[
        \mathrm Dy[\zeta]=-C^{-1}w-C^{-1}Yy,
        \qquad
        \norm{U\mathrm Dy[\zeta]}_{L^2(\rho_a)}
        \leq5\norm U_{\Frob}\norm{\zeta}_\star.
    \]
    Differentiating $\mathcal K_{\xi,\eta}$ at fixed $x$,
    with $\nabla^2V(x)$ unchanged, gives
    \begin{align*}
        &\mathrm D\mathcal K_{\xi,\eta}[\zeta]
        =\frac12u^\top\nabla^2V(x)W\mathrm Dy[\zeta]
             +\frac12v^\top\nabla^2V(x)U\mathrm Dy[\zeta]\\
        &+\frac14\Big[
            (\mathrm Dy[\zeta])^\top U\nabla^2V(x)Wy
            +y^\top U\nabla^2V(x)W\mathrm Dy[\zeta]
            +\Tr(C^{-1}YC^{-1}U\nabla^2V(x)W)\Big].
    \end{align*}
    Using the bounds on $U\mathrm Dy[\zeta]$ and $Uy$,
    together with $\norm{C^{-1}}_{\op}\leq2$, we obtain
    \[
        \begin{aligned}
            \E_{\rho_a}[|\mathrm D\mathcal K_{\xi,\eta}[\zeta]|]
            &\leq\beta_\star\norm{\zeta}_\star
                \left[
                    \frac52\bigl(\norm u\norm W_{\Frob}
                                 +\norm v\norm U_{\Frob}\bigr)
                    +\frac7{\sqrt2}
                        \norm U_{\Frob}\norm W_{\Frob}
                \right]\\
            &\leq12\beta_\star
                \norm{\xi}_\star\norm{\eta}_\star
                \norm{\zeta}_\star.
        \end{aligned}
    \]
    Differentiating the expectation in
    \eqref{eq:local-objective-Hessian-formula}
    contributes $\E[\mathcal K_{\xi,\eta}q_\zeta]$,
    whose absolute value is at most
    $8\beta_\star\norm{\xi}_\star\norm{\eta}_\star\norm{\zeta}_\star$.
    The derivative of the entropy term is therefore bounded by
    $16\sqrt2\norm{\xi}_\star\norm{\eta}_\star\norm{\zeta}_\star$.
    Since $\beta_\star\geq1$, these bounds yield
    \[
        |\mathrm D^3\mathcal E(a)[\xi,\eta,\zeta]|
        \leq64\beta_\star
            \norm{\xi}_\star\norm{\eta}_\star\norm{\zeta}_\star.
    \]
    Integrating along the segment from $a_\star$ to $a$
    proves \eqref{eq:averaged-objective-Hessian-modulus}.
    Gaussian smoothing justifies these differentiations under
    Assumption~\ref{assump:logconcave-smooth}.
\end{proof}

\begin{proposition}[Quantitative local convergence]
\label{lem:local-quantitative-threshold}
    Under Assumption~\ref{assump:logconcave-smooth}, there is
    a constant $c_0>0$ such that
    \begin{equation*}
        \Delta(a_0)\leq
            c_0\frac{\alpha_\star\gamma_\star^2}{\beta_\star^2} \quad \Longrightarrow\quad \Delta(a_t)\leq e^{-\gamma_\star t}\Delta(a_0),
        \quad t\geq0.
    \end{equation*}
    Under the same initial-gap condition, both updates with exact expectations and
    $\Delta t=(2\Lambda_\star)^{-1}$ satisfy
    \[
        \Delta(a_n)
        \leq\left(1-\frac{\gamma_\star}{8\Lambda_\star}\right)^n
                  \Delta(a_0),\qquad n\geq0.
    \]
    A sufficient condition for both conclusions is
    $\Delta(a_0)\leq c_1\kappa_\star^{-5/2}$ for a
    constant $c_1>0$, and hence also
    $\Delta(a_0)\leq c_1\kappa_{\mathrm{aff}}^{-5}$.
\end{proposition}

\begin{proof}
    We set $R=\frac{\gamma_\star}{256\beta_\star}$ and $\delta=c_0\frac{\alpha_\star\gamma_\star^2}{\beta_\star^2}$
    with $0<c_0\leq2^{-24}$, then $\delta\leq1/32$ and
    $8\delta/\alpha_\star\leq R^2/9$.
    Lemma~\ref{lem:local-energy-coercivity} gives
    \[
        \{a:\Delta(a)\leq\delta\}
        \subseteq\{a:\norm{a-a_\star}_\star\leq R/3\}.
    \]
    Since $\gamma_\star\leq1\leq\beta_\star$, we have
    $R\leq1/256$. The ball of radius $R$ lies in the band
    required by Lemma~\ref{lem:local-Hessian-variation}, and
    \eqref{eq:averaged-objective-Hessian-modulus} implies that, throughout this ball,
    \begin{equation}
    \label{eq:local-Hessian-neighborhood-bands}
        \frac{3\gamma_\star}{4}\Id
        \preceq\nabla_\star^2\mathcal E(a)
        \preceq\frac{5\Lambda_\star}{4}\Id,
        \qquad
        \frac78\Id\preceq C\preceq\frac98\Id.
    \end{equation}

    Write $p=\nabla_\star\mathcal E(a)$. Strong convexity
    along the segment to $a_\star$ yields
    \[
        \Delta(a)
        \leq\inner{p}{a-a_\star}_\star
            -\frac{3\gamma_\star}{8}
                \norm{a-a_\star}_\star^2
        \leq\frac{2}{3\gamma_\star}\norm p_\star^2.
    \]
    In the covariance band above,
    \[
        \norm{\grad\mathcal E(a)}_a^2
        =p_m^\top Cp_m+\frac12\Tr(p_C C p_C C)
        \geq\frac{49}{64}\norm p_\star^2
        \geq\gamma_\star\Delta(a).
    \]
    Here $p=(p_m,p_C)$ denotes the two components of the
    fixed-metric gradient. We have proved
    \begin{equation}
    \label{eq:quantitative-local-gradient-domination}
        \norm{\grad\mathcal E(a)}_a^2
        \geq\gamma_\star\Delta(a),
        \qquad\Delta(a)\leq\delta.
    \end{equation}
    The energy dissipation identity now gives
    $\Delta(a_t)\leq e^{-\gamma_\star t}\Delta(a_0)$; and since
    the gap decreases, the sublevel set is forward invariant.

    For the discrete updates, take
    $\Delta t=(2\Lambda_\star)^{-1}$ and write
    \[
        p_m=-g(a),\qquad p_C=H(a)-C^{-1},
        \qquad S=C^{1/2}p_CC^{1/2}.
    \]
    For either update, its displacement is
    \begin{equation}
    \label{eq:local-discrete-common-step}
        a^+-a
        =\left(-\Delta t\,Cp_m,
            -\Delta t\,C^{1/2}S\phi_s(S)C^{1/2}\right),
    \end{equation}
    where
    \[
        \phi_{\mathrm R}(z)
            =\frac{1-e^{-\Delta t z}}{\Delta t z},
        \qquad
        \phi_{\mathrm{KL}}(z)
            =\frac1{1+\Delta t+\Delta t z},
    \]
    with the first expression extended continuously at zero.
    The upper Hessian bound in
    \eqref{eq:local-Hessian-neighborhood-bands} gives
    $\norm p_\star\leq(5\Lambda_\star/4)
          \norm{a-a_\star}_\star$.
    For $\norm{a-a_\star}_\star\leq R/3$, this implies
    $\Delta t\norm S_{\op}\leq1/8$.
    As $\Lambda_\star\geq1$, both scalar functions satisfy
        $\frac8{13}\leq\phi_s(z)\leq\frac87$
    on the spectrum of $S$.
    Hence, by cyclicity of trace,
    \begin{align*}
        -\inner{p}{a^+-a}_\star
        &=\Delta t\,p_m^\top Cp_m
          +\frac{\Delta t}{2}\Tr(S^2\phi_s(S))
          \geq\frac{\Delta t}{2}
            \norm{\grad\mathcal E(a)}_a^2.
    \end{align*}
    Using $C\preceq(9/8)\Id$ and
    $\phi_s(S)^2\preceq(8/7)\phi_s(S)$ also gives
    \begin{align*}
        \norm{a^+-a}_\star^2
        &\leq\frac98\Delta t^2 p_m^\top Cp_m
           +\frac12\left(\frac98\right)^2\Delta t^2
                    \Tr(S^2\phi_s(S)^2)
        \leq-\frac{3\Delta t}{2}\inner{p}{a^+-a}_\star.
    \end{align*}
    Moreover, directly from \eqref{eq:local-discrete-common-step},
    \[
        \norm{a^+-a}_\star
        \leq\frac{3\Delta t}{2}\norm p_\star
        \leq\frac{15}{16}\norm{a-a_\star}_\star.
    \]
    Thus, when $\Delta(a)\leq\delta$, the entire segment
    from $a$ to $a^+$ lies in the ball of radius $2R/3$.
    Taylor's theorem and
    \eqref{eq:local-Hessian-neighborhood-bands} give
    \begin{align*}
        \mathcal E(a^+)-\mathcal E(a)
        &\leq\inner{p}{a^+-a}_\star
             +\frac{5\Lambda_\star}{8}\norm{a^+-a}_\star^2
        \leq\left(1-\frac{15\Lambda_\star\Delta t}{16}\right)
             \inner{p}{a^+-a}_\star\\
        &=\frac{17}{32}\inner{p}{a^+-a}_\star
         \leq-\frac{\Delta t}{4}
               \norm{\grad\mathcal E(a)}_a^2.
    \end{align*}
    Combining this with
    \eqref{eq:quantitative-local-gradient-domination},
    \[
        \Delta(a^+)
        \leq\left(1-\frac{\Delta t\,\gamma_\star}{4}\right)
            \Delta(a).
    \]
    This also preserves the sublevel by induction and gives
    the stated discrete contraction.

    Finally, the proof of Theorem~\ref{thm:local-linearized-generator}
    gives
    $\gamma_\star\geq\max\{\beta_\star/\kappa_\star,
                                   1/(6\beta_\star)\}$.
    Therefore
    \begin{align*}
        \frac{\alpha_\star\gamma_\star^2}{\beta_\star^2}
        &\geq\max\left\{
            \frac{\beta_\star}{\kappa_\star^3},
            \frac1{36\kappa_\star\beta_\star^3}
        \right\} 
        \geq\left(\frac{\beta_\star}{\kappa_\star^3}\right)^{3/4}
              \left(\frac1{36\kappa_\star\beta_\star^3}\right)^{1/4}
         =\frac1{\sqrt6\,\kappa_\star^{5/2}},
    \end{align*}
    which shows the sufficient threshold.
    The sufficient condition in terms of \(\kappa_{\mathrm{aff}}\) follows from \(\kappa_\star\leq\kappa_{\mathrm{aff}}^2\).
\end{proof}

\begin{proof}[Proof of the sharper assertion in Corollary~\ref{cor:local-continuous-linearized}]
    For $\xi=a-a_\star$, Taylor expansion gives
    \begin{align*}
        &\Delta(a_\star+\xi)
        =\frac12\inner{\mathcal L_\star\xi}{\xi}_\star
              +o(\norm\xi_\star^2),\\
        &\norm{\grad\mathcal E(a_\star+\xi)}_{a_\star+\xi}^2
        =\norm{\mathcal L_\star\xi}_\star^2
              +o(\norm\xi_\star^2).
    \end{align*}
    Self-adjointness implies
    $\norm{\mathcal L_\star\xi}_\star^2
       \geq\gamma_\star\inner{\mathcal L_\star\xi}{\xi}_\star$.
    Thus, for every $\rho<2\gamma_\star$,
    $\norm{\grad\mathcal E(a)}_a^2\geq\rho\Delta(a)$
    holds in a sufficiently small neighborhood of $a_\star$.
    Lemma~\ref{lem:local-energy-coercivity} places a sufficiently
    small energy sublevel inside this neighborhood. The flow
    preserves that sublevel by objective dissipation, and
    integration proves the claim.
\end{proof}

\subsection{Constructions and proofs for local sharp rates}
\label{app:local-joint-proof}

We first construct the shell potential used in
Theorem~\ref{thm:local-joint-sharp}.
Fix a sufficiently large integer $k$ and $1\leq\ell\leq\varepsilon_0 k$,
where $\varepsilon_0>0$ is a sufficiently small numerical constant.
Let $h>0$ satisfy
\begin{equation}
\label{eq:joint-shell-deviation}
    \frac12\left[h-k\log\left(1+\frac hk\right)\right]=\ell.
\end{equation}
For $(x,y)\in\R\times\R^k$, set
$r(y):=\sqrt{k+\norm y^2}$ and $r_0:=\sqrt{2k+h}$.
Let $T\sim\N(0,1)$ and $Y\sim\N(0,\Id_k)$ be independent, denote the
density of $r(Y)$ by $f_r$, and set
\[
    p_{\mathrm{tail}}:=\mathbb P(r(Y)\geq r_0),\qquad
    \omega:=\frac{f_r(r_0)}{p_{\mathrm{tail}}}.
\]
The reciprocal hazard rate \(\omega^{-1}\) determines the shell width, so that the Gaussian mass within the shell is comparable to the tail probability \(p_{\mathrm{tail}}\).
Choose a smooth nonnegative bump $\varphi$ supported on $[-1,1]$,
with unit integral and positive infimum on $[-1/2,1/2]$.
Define a convex, nondecreasing function $\psi$ through
\[
    \psi'(v)=\int_{-\infty}^{\omega v}\varphi(w)\,\dd w,
    \qquad \psi''(v)=\omega\varphi(\omega v),
\]
and consider $U_\sigma(x,y):=\psi(r(y)-r_0+\sigma x)$ for $\sigma\geq0$, which is convex by the convexity of $r$.
The rank-one contribution to its Hessian arising from $\psi''$ is
supported on the shell $|r(y)-r_0+\sigma x|\leq\omega^{-1}$.

By rotational symmetry in $y$,
$\E[\nabla^2U_\sigma(T,Y)]=\diag(\sigma^2 A_\sigma,B_\sigma\Id_k)$, where
\[
    A_\sigma:=\E[\psi''(r(Y)-r_0+\sigma T)],\qquad
    B_\sigma:=\frac1k\E[\Tr(\nabla^2_{yy}U_\sigma(T,Y))].
\]
To normalize the expected Hessian, choose $\sigma>0$ such that
\begin{equation}
\label{eq:joint-shell-tuning}
    \sigma^2 A_\sigma=2\left(1-\frac1{4h}\right)B_\sigma,
    \qquad \omega\sigma\leq1.
\end{equation}
We show below that such a choice exists with
$\sigma^2\asymp h^{-1}$. Define 
\begin{equation}
\label{eq:joint-shell-potential}
    V_{k,\ell}(x,y):=\frac{x^2}{8h}+\frac{\norm y^2}{4}
       +\frac{U_\sigma(x,y)
               -\E[\nabla U_\sigma(T,Y)]^\top(x,y)}{2B_\sigma}.
\end{equation}
This potential is smooth and strongly convex with bounded Hessian.
By \eqref{eq:joint-shell-tuning} and the linear correction,
$\E[\nabla^2V_{k,\ell}(T,Y)]=\Id$ and
$\E[\nabla V_{k,\ell}(T,Y)]=0$. Thus $a_\star=(0,\Id)$.

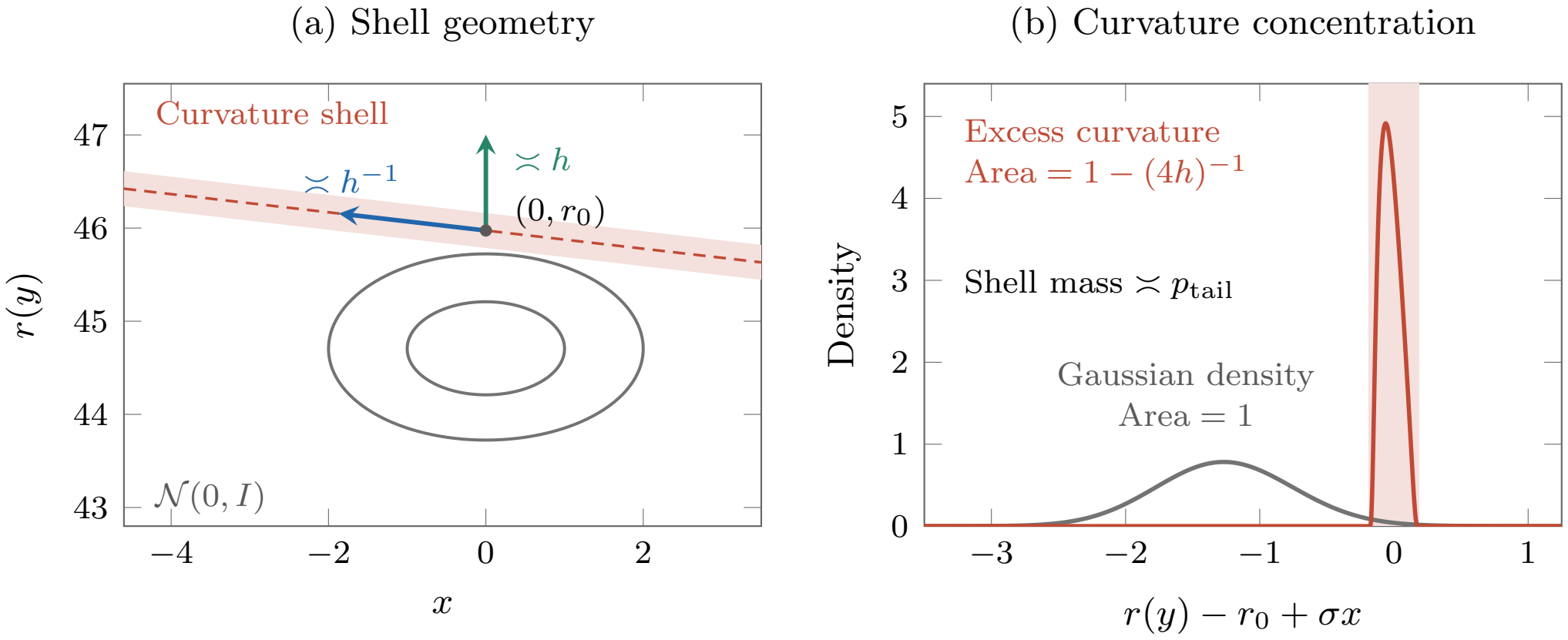
\begin{figure}[!htbp]
\centering
\begin{tikzpicture}
\begin{groupplot}[
    group style={group size=2 by 1,horizontal sep=14mm},
    width=0.375\textwidth,height=3.8cm,scale only axis,
    xlabel style={font=\footnotesize},ylabel style={font=\footnotesize},
    tick label style={font=\scriptsize},title style={font=\footnotesize},
    axis line style={black!60},tick style={black!60},
    clip mode=individual,
]
\nextgroupplot[
    title={(a) Shell geometry},
    xmin=-4.6,xmax=3.5,ymin=42.8,ymax=47.55,
    xtick={-4,-2,0,2},ytick={43,44,45,46,47},
    xlabel={$x$},ylabel={$r(y)$},
]
\addplot[draw=none,fill=gvired!17] coordinates {
    (-4.600000,46.235691) (3.500000,45.444664) (3.500000,45.819120) (-4.600000,46.610147) (-4.600000,46.235691)
} -- cycle;
\addplot[gvired,densely dashed,line width=0.65pt] coordinates {(-4.6,46.422919) (3.5,45.631892)};
\addplot[black!55,line width=0.75pt] coordinates {
    (0.000000,45.209095) (0.048619,45.208493) (0.097124,45.206688) (0.145402,45.203685) (0.193338,45.199490)
    (0.240821,45.194115) (0.287739,45.187571) (0.333982,45.179875) (0.379441,45.171046) (0.424008,45.161104)
    (0.467579,45.150073) (0.510051,45.137980) (0.551322,45.124855) (0.591296,45.110728) (0.629876,45.095634)
    (0.666970,45.079609) (0.702491,45.062692) (0.736352,45.044923) (0.768472,45.026346) (0.798773,45.007005)
    (0.827182,44.986946) (0.853629,44.966219) (0.878049,44.944872) (0.900382,44.922958) (0.920572,44.900529)
    (0.938569,44.877639) (0.954326,44.854343) (0.967804,44.830698) (0.978967,44.806760) (0.987785,44.782587)
    (0.994234,44.758238) (0.998296,44.733771) (0.999957,44.709244) (0.999210,44.684718) (0.996053,44.660250)
    (0.990492,44.635901) (0.982535,44.611728) (0.972200,44.587790) (0.959507,44.564145) (0.944485,44.540850)
    (0.927167,44.517960) (0.907591,44.495530) (0.885804,44.473616) (0.861854,44.452270) (0.835799,44.431542)
    (0.807699,44.411484) (0.777620,44.392142) (0.745635,44.373565) (0.711819,44.355796) (0.676253,44.338879)
    (0.639025,44.322854) (0.600222,44.307760) (0.559941,44.293634) (0.518278,44.280508) (0.475336,44.268415)
    (0.431220,44.257385) (0.386038,44.247442) (0.339901,44.238613) (0.292923,44.230917) (0.245220,44.224373)
    (0.196909,44.218998) (0.148110,44.214804) (0.098945,44.211801) (0.049534,44.209996) (0.000000,44.209394)
    (-0.049534,44.209996) (-0.098945,44.211801) (-0.148110,44.214804) (-0.196909,44.218998) (-0.245220,44.224373)
    (-0.292923,44.230917) (-0.339901,44.238613) (-0.386038,44.247442) (-0.431220,44.257385) (-0.475336,44.268415)
    (-0.518278,44.280508) (-0.559941,44.293634) (-0.600222,44.307760) (-0.639025,44.322854) (-0.676253,44.338879)
    (-0.711819,44.355796) (-0.745635,44.373565) (-0.777620,44.392142) (-0.807699,44.411484) (-0.835799,44.431542)
    (-0.861854,44.452270) (-0.885804,44.473616) (-0.907591,44.495530) (-0.927167,44.517960) (-0.944485,44.540850)
    (-0.959507,44.564145) (-0.972200,44.587790) (-0.982535,44.611728) (-0.990492,44.635901) (-0.996053,44.660250)
    (-0.999210,44.684718) (-0.999957,44.709244) (-0.998296,44.733771) (-0.994234,44.758238) (-0.987785,44.782587)
    (-0.978967,44.806760) (-0.967804,44.830698) (-0.954326,44.854343) (-0.938569,44.877639) (-0.920572,44.900529)
    (-0.900382,44.922958) (-0.878049,44.944872) (-0.853629,44.966219) (-0.827182,44.986946) (-0.798773,45.007005)
    (-0.768472,45.026346) (-0.736352,45.044923) (-0.702491,45.062692) (-0.666970,45.079609) (-0.629876,45.095634)
    (-0.591296,45.110728) (-0.551322,45.124855) (-0.510051,45.137980) (-0.467579,45.150073) (-0.424008,45.161104)
    (-0.379441,45.171046) (-0.333982,45.179875) (-0.287739,45.187571) (-0.240821,45.194115) (-0.193338,45.199490)
    (-0.145402,45.203685) (-0.097124,45.206688) (-0.048619,45.208493) (0.000000,45.209095)
};
\addplot[black!55,line width=0.75pt] coordinates {
    (0.000000,45.722785) (0.096374,45.721581) (0.192529,45.717972) (0.288243,45.711966) (0.383299,45.703579)
    (0.477478,45.692829) (0.570566,45.679744) (0.662347,45.664355) (0.752611,45.646698) (0.841150,45.626817)
    (0.927759,45.604759) (1.012236,45.580577) (1.094386,45.554329) (1.174015,45.526080) (1.250938,45.495896)
    (1.324971,45.463851) (1.395940,45.430022) (1.463674,45.394490) (1.528012,45.357341) (1.588796,45.318664)
    (1.645878,45.278553) (1.699118,45.237104) (1.748383,45.194417) (1.793548,45.150595) (1.834498,45.105743)
    (1.871127,45.059970) (1.903337,45.013385) (1.931042,44.966102) (1.954165,44.918233) (1.972638,44.869895)
    (1.986405,44.821203) (1.995422,44.772276) (1.999652,44.723230) (1.999074,44.674184) (1.993676,44.625256)
    (1.983456,44.576565) (1.968427,44.528226) (1.948612,44.480358) (1.924045,44.433074) (1.894775,44.386490)
    (1.860859,44.340717) (1.822368,44.295865) (1.779386,44.252043) (1.732006,44.209356) (1.680335,44.167907)
    (1.624490,44.127795) (1.564600,44.089119) (1.500804,44.051970) (1.433254,44.016438) (1.362110,43.982608)
    (1.287544,43.950563) (1.209736,43.920380) (1.128877,43.892130) (1.045165,43.865883) (0.958807,43.841701)
    (0.870018,43.819643) (0.779021,43.799761) (0.686043,43.782105) (0.591319,43.766715) (0.495088,43.753630)
    (0.397596,43.742881) (0.299088,43.734493) (0.199818,43.728488) (0.100037,43.724879) (0.000000,43.723675)
    (-0.100037,43.724879) (-0.199818,43.728488) (-0.299088,43.734493) (-0.397596,43.742881) (-0.495088,43.753630)
    (-0.591319,43.766715) (-0.686043,43.782105) (-0.779021,43.799761) (-0.870018,43.819643) (-0.958807,43.841701)
    (-1.045165,43.865883) (-1.128877,43.892130) (-1.209736,43.920380) (-1.287544,43.950563) (-1.362110,43.982608)
    (-1.433254,44.016438) (-1.500804,44.051970) (-1.564600,44.089119) (-1.624490,44.127795) (-1.680335,44.167907)
    (-1.732006,44.209356) (-1.779386,44.252043) (-1.822368,44.295865) (-1.860859,44.340717) (-1.894775,44.386490)
    (-1.924045,44.433074) (-1.948612,44.480358) (-1.968427,44.528226) (-1.983456,44.576565) (-1.993676,44.625256)
    (-1.999074,44.674184) (-1.999652,44.723230) (-1.995422,44.772276) (-1.986405,44.821203) (-1.972638,44.869895)
    (-1.954165,44.918233) (-1.931042,44.966102) (-1.903337,45.013385) (-1.871127,45.059970) (-1.834498,45.105743)
    (-1.793548,45.150595) (-1.748383,45.194417) (-1.699118,45.237104) (-1.645878,45.278553) (-1.588796,45.318664)
    (-1.528012,45.357341) (-1.463674,45.394490) (-1.395940,45.430022) (-1.324971,45.463851) (-1.250938,45.495896)
    (-1.174015,45.526080) (-1.094386,45.554329) (-1.012236,45.580577) (-0.927759,45.604759) (-0.841150,45.626817)
    (-0.752611,45.646698) (-0.662347,45.664355) (-0.570566,45.679744) (-0.477478,45.692829) (-0.383299,45.703579)
    (-0.288243,45.711966) (-0.192529,45.717972) (-0.096374,45.721581) (0.000000,45.722785)
};
\draw[gviblue,-stealth,line width=1.1pt]
    (axis cs:0,45.973694) -- (axis cs:-1.869849,46.156299);
\draw[gvigreen,-stealth,line width=1.1pt]
    (axis cs:0,45.973694) -- (axis cs:0.000000,47.002778);
\node[circle,fill=black!65,inner sep=1.05pt] at (axis cs:0,45.973694) {};
\node[font=\scriptsize,anchor=west] at (axis cs:0.16,46.173694) {$(0,r_0)$};
\node[font=\scriptsize,gviblue,anchor=south] at (axis cs:-1.7,46.213694) {$\asymp h^{-1}$};
\node[font=\scriptsize,gvigreen,anchor=west] at (axis cs:0.16,46.743694) {$\asymp h$};
\node[font=\scriptsize,gvired,anchor=west] at (axis cs:-4.40,47.24) {Curvature shell};
\node[font=\scriptsize,black!65,anchor=west] at (axis cs:-4.40,43.10) {$\mathcal{N}(0,I)$};

\nextgroupplot[
    title={(b) Curvature concentration},
    xmin=-3.5,xmax=1.25,ymin=0,ymax=5.4,
    xtick={-3,-2,-1,0,1},ytick={0,1,2,3,4,5},
    xlabel={$r(y)-r_0+\sigma x$},ylabel={Density},
]
\addplot[draw=none,fill=gvired!17] coordinates {
    (-0.187228,0) (0.187228,0)
    (0.187228,5.4) (-0.187228,5.4)
} -- cycle;
\addplot[black!55,line width=1.05pt] coordinates {
    (-3.500000,0.000023) (-3.468333,0.000031) (-3.436667,0.000042) (-3.405000,0.000057) (-3.373333,0.000076)
    (-3.341667,0.000102) (-3.310000,0.000135) (-3.278333,0.000178) (-3.246667,0.000234) (-3.215000,0.000305)
    (-3.183333,0.000397) (-3.151667,0.000514) (-3.120000,0.000662) (-3.088333,0.000849) (-3.056667,0.001083)
    (-3.025000,0.001376) (-2.993333,0.001739) (-2.961667,0.002188) (-2.930000,0.002740) (-2.898333,0.003415)
    (-2.866667,0.004237) (-2.835000,0.005232) (-2.803333,0.006431) (-2.771667,0.007869) (-2.740000,0.009584)
    (-2.708333,0.011620) (-2.676667,0.014025) (-2.645000,0.016851) (-2.613333,0.020155) (-2.581667,0.023999)
    (-2.550000,0.028449) (-2.518333,0.033574) (-2.486667,0.039446) (-2.455000,0.046141) (-2.423333,0.053734)
    (-2.391667,0.062303) (-2.360000,0.071924) (-2.328333,0.082668) (-2.296667,0.094606) (-2.265000,0.107800)
    (-2.233333,0.122306) (-2.201667,0.138169) (-2.170000,0.155423) (-2.138333,0.174088) (-2.106667,0.194166)
    (-2.075000,0.215646) (-2.043333,0.238494) (-2.011667,0.262656) (-1.980000,0.288056) (-1.948333,0.314597)
    (-1.916667,0.342158) (-1.885000,0.370593) (-1.853333,0.399738) (-1.821667,0.429403) (-1.790000,0.459382)
    (-1.758333,0.489449) (-1.726667,0.519365) (-1.695000,0.548877) (-1.663333,0.577724) (-1.631667,0.605641)
    (-1.600000,0.632362) (-1.568333,0.657623) (-1.536667,0.681170) (-1.505000,0.702760) (-1.473333,0.722167)
    (-1.441667,0.739184) (-1.410000,0.753629) (-1.378333,0.765348) (-1.346667,0.774216) (-1.315000,0.780141)
    (-1.283333,0.783062) (-1.251667,0.782958) (-1.220000,0.779838) (-1.188333,0.773749) (-1.156667,0.764770)
    (-1.125000,0.753012) (-1.093333,0.738616) (-1.061667,0.721750) (-1.030000,0.702604) (-0.998333,0.681392)
    (-0.966667,0.658340) (-0.935000,0.633687) (-0.903333,0.607684) (-0.871667,0.580581) (-0.840000,0.552631)
    (-0.808333,0.524083) (-0.776667,0.495180) (-0.745000,0.466153) (-0.713333,0.437222) (-0.681667,0.408590)
    (-0.650000,0.380445) (-0.618333,0.352953) (-0.586667,0.326265) (-0.555000,0.300508) (-0.523333,0.275789)
    (-0.491667,0.252198) (-0.460000,0.229801) (-0.428333,0.208647) (-0.396667,0.188769) (-0.365000,0.170179)
    (-0.333333,0.152880) (-0.301667,0.136855) (-0.270000,0.122081) (-0.238333,0.108521) (-0.206667,0.096130)
    (-0.175000,0.084859) (-0.143333,0.074649) (-0.111667,0.065441) (-0.080000,0.057171) (-0.048333,0.049774)
    (-0.016667,0.043186) (0.015000,0.037342) (0.046667,0.032179) (0.078333,0.027635) (0.110000,0.023653)
    (0.141667,0.020176) (0.173333,0.017152) (0.205000,0.014533) (0.236667,0.012272) (0.268333,0.010329)
    (0.300000,0.008664) (0.331667,0.007243) (0.363333,0.006036) (0.395000,0.005013) (0.426667,0.004149)
    (0.458333,0.003424) (0.490000,0.002815) (0.521667,0.002308) (0.553333,0.001885) (0.585000,0.001535)
    (0.616667,0.001246) (0.648333,0.001008) (0.680000,0.000813) (0.711667,0.000654) (0.743333,0.000524)
    (0.775000,0.000418) (0.806667,0.000333) (0.838333,0.000264) (0.870000,0.000209) (0.901667,0.000165)
    (0.933333,0.000130) (0.965000,0.000102) (0.996667,0.000079) (1.028333,0.000062) (1.060000,0.000048)
    (1.091667,0.000037) (1.123333,0.000029) (1.155000,0.000022) (1.186667,0.000017) (1.218333,0.000013)
    (1.250000,0.000010)
};
\addplot[gvired,line width=1.05pt] coordinates {
    (-3.500000,0.000000) (-0.187228,0.000000) (-0.184108,0.000000) (-0.180987,0.000006) (-0.177867,0.000862)
    (-0.174746,0.010349) (-0.171626,0.045701) (-0.168505,0.122404) (-0.165385,0.246346) (-0.162264,0.414677)
    (-0.159144,0.619639) (-0.156023,0.851811) (-0.152903,1.102027) (-0.149782,1.362279) (-0.146662,1.625997)
    (-0.143541,1.888018) (-0.140421,2.144426) (-0.137301,2.392344) (-0.134180,2.629734) (-0.131060,2.855219)
    (-0.127939,3.067933) (-0.124819,3.267404) (-0.121698,3.453456) (-0.118578,3.626130) (-0.115457,3.785632)
    (-0.112337,3.932280) (-0.109216,4.066477) (-0.106096,4.188678) (-0.102975,4.299370) (-0.099855,4.399062)
    (-0.096734,4.488268) (-0.093614,4.567501) (-0.090494,4.637267) (-0.087373,4.698059) (-0.084253,4.750355)
    (-0.081132,4.794615) (-0.078012,4.831283) (-0.074891,4.860780) (-0.071771,4.883509) (-0.068650,4.899854)
    (-0.065530,4.910180) (-0.062409,4.914830) (-0.059289,4.914131) (-0.056168,4.908394) (-0.053048,4.897909)
    (-0.049927,4.882954) (-0.046807,4.863787) (-0.043687,4.840655) (-0.040566,4.813790) (-0.037446,4.783410)
    (-0.034325,4.749720) (-0.031205,4.712915) (-0.028084,4.673176) (-0.024964,4.630677) (-0.021843,4.585578)
    (-0.018723,4.538031) (-0.015602,4.488179) (-0.012482,4.436158) (-0.009361,4.382092) (-0.006241,4.326100)
    (-0.003120,4.268293) (0.000000,4.208776) (0.003120,4.147645) (0.006241,4.084992) (0.009361,4.020902)
    (0.012482,3.955455) (0.015602,3.888723) (0.018723,3.820778) (0.021843,3.751681) (0.024964,3.681492)
    (0.028084,3.610266) (0.031205,3.538053) (0.034325,3.464898) (0.037446,3.390845) (0.040566,3.315931)
    (0.043687,3.240191) (0.046807,3.163655) (0.049927,3.086353) (0.053048,3.008307) (0.056168,2.929540)
    (0.059289,2.850070) (0.062409,2.769913) (0.065530,2.689082) (0.068650,2.607589) (0.071771,2.525441)
    (0.074891,2.442648) (0.078012,2.359213) (0.081132,2.275142) (0.084253,2.190438) (0.087373,2.105105)
    (0.090494,2.019148) (0.093614,1.932572) (0.096734,1.845384) (0.099855,1.757598) (0.102975,1.669229)
    (0.106096,1.580302) (0.109216,1.490849) (0.112337,1.400917) (0.115457,1.310566) (0.118578,1.219880)
    (0.121698,1.128966) (0.124819,1.037967) (0.127939,0.947067) (0.131060,0.856503) (0.134180,0.766577)
    (0.137301,0.677677) (0.140421,0.590290) (0.143541,0.505029) (0.146662,0.422655) (0.149782,0.344104)
    (0.152903,0.270503) (0.156023,0.203180) (0.159144,0.143626) (0.162264,0.093403) (0.165385,0.053921)
    (0.168505,0.026036) (0.171626,0.009446) (0.174746,0.002079) (0.177867,0.000168) (0.180987,0.000001)
    (0.184108,0.000000) (0.187228,0.000000) (1.250000,0.000000)
};
\node[font=\scriptsize,anchor=north west,text=gvired,align=left]
    at (axis cs:-3.32,5.16) {Excess curvature\\$\mathrm{Area}=1-(4h)^{-1}$};
\node[font=\scriptsize,anchor=west,align=left]
    at (axis cs:-3.32,2.95) {Shell mass $\asymp p_{\mathrm{tail}}$};
\node[font=\scriptsize,anchor=south,black!65,align=center]
    at (axis cs:-1.55,1.03) {Gaussian density\\$\mathrm{Area}=1$};
\end{groupplot}
\end{tikzpicture}
\caption{Shell construction of Theorem~\ref{thm:local-joint-sharp} for $k=1000$ and $\ell=3$:
(a) shell geometry and sample displacements induced by the
perturbation directions in \eqref{eq:joint-shell-directions},
with their corresponding Rayleigh quotients;
(b) density of the shell coordinate under the optimal Gaussian (gray) and its weighting by the excess
curvature $\partial_{xx}^2V_{k,\ell}-(4h)^{-1}$ (red).}
\label{fig:sharp-local}
\end{figure}

An isotropic covariance perturbation $\Id_k/\sqrt k$ in the
$y$-coordinates induces the sample displacement $y/(2\sqrt k)$
and hence the radial displacement is $\norm y^2/(2\sqrt k\,r(y))$.
To cancel its contribution to the shell coordinate
$r(y)-r_0+\sigma x$ at $x=0$ and $r(y)=r_0$, take
\begin{equation}
\label{eq:joint-shell-directions}
    X_k:=\diag(0,\Id_k/\sqrt k),\qquad
    u:=\left(-\frac{r_0^2-k}{2\sigma\sqrt k\,r_0},\,0\right)
    \in\R\times\R^k.
\end{equation}
At $x=0$ and $r(y)=r_0$, the sample displacement induced
by $(u,X_k)$ is tangent to the shell centerline, whereas
that induced by $(0,X_k)$ is transverse;
see Figure~\ref{fig:sharp-local}.

\begin{proof}[Proof of Theorem~\ref{thm:local-joint-sharp}]
We first establish the properties of the shell potential defined above.
The implicit constants below may depend on the fixed bump $\varphi$,
but not on $k$ or $\ell$.

\emph{Gaussian shell estimates.}
Equation~\eqref{eq:joint-shell-deviation} and
$1\leq\ell\leq\varepsilon_0 k$ give $h\asymp\sqrt{k\ell}$.
The density of $\norm Y^2\sim\chi_k^2$ is
\[
    f_k(v)=\frac{v^{k/2-1}e^{-v/2}}{2^{k/2}\Gamma(k/2)},
    \qquad -\frac{\dd}{\dd v}\log f_k(v)=\frac{v-k+2}{2v}.
\]
At $v=k+h$, the negative logarithmic derivative is comparable to $h/k$.
Log-concavity of $f_k$ gives the upper tail bound
$p_{\mathrm{tail}}\lesssim(k/h)f_k(k+h)$ by integration of the tangent
exponential. Integrating instead over $[k+h,k+h+k/h]$, on which the
negative logarithmic derivative remains of order $h/k$, gives the
reverse bound. By \eqref{eq:joint-shell-deviation} and Stirling's formula,
\[
    f_k(k+h)=\frac{f_k(k)e^{-\ell}}{1+h/k},
    \qquad f_k(k)\asymp k^{-1/2}.
\]
Since $f_r(r_0)=2r_0 f_k(k+h)$, we obtain
\[
    p_{\mathrm{tail}}\asymp e^{-\ell}/\sqrt\ell,
    \qquad \omega\asymp h/\sqrt k,
    \qquad r_0\asymp\sqrt k.
\]
For $v>\sqrt k$, differentiation of $f_r(v)=2v f_k(v^2-k)$ gives
\[
    (\log f_r)''(v)=-v^{-2}
       -\frac{(k-2)(v^2+k)}{(v^2-k)^2}-1<0.
\]
Moreover, $-(\log f_r)'(r_0)\asymp\omega$, and the second derivative
above is bounded on $|v-r_0|\leq3/\omega$. Concavity and Taylor's
theorem therefore give
\begin{equation}
\label{eq:joint-shell-density}
\begin{aligned}
    f_r(r_0+v)&\leq f_r(r_0)e^{v(\log f_r)'(r_0)},
        &&v\in\R,\\
    f_r(r_0+v)&\asymp f_r(r_0),
        &&|v|\leq3/\omega,
\end{aligned}
\end{equation}
where the density is extended by zero below $\sqrt k$.

For $\omega\sigma\leq1$,
\[
    A_\sigma=\int_{-1/\omega}^{1/\omega}
       \psi''(v)\E[f_r(r_0+v-\sigma T)]\,\dd v.
\]
By the exponential bound in \eqref{eq:joint-shell-density} and the
Gaussian exponential moment, $A_\sigma\lesssim f_r(r_0)$.
Restricting to $|v|\leq1/(2\omega)$ and $|T|\leq1$ gives the reverse
bound. The same argument with the indicator of $[-1/\omega,1/\omega]$
in place of $\psi''$ gives
\[
    \mathbb P(|r(Y)-r_0+\sigma T|\leq1/\omega)
    \asymp p_{\mathrm{tail}}.
\]
Since $0\leq\psi'\leq1$ and $\psi'$ vanishes on $(-\infty,-1/\omega]$,
integrating the exponential bound in \eqref{eq:joint-shell-density}
gives $\E[\psi'(r(Y)-r_0+\sigma T)]\lesssim p_{\mathrm{tail}}$.
For the reverse bound, restrict to $|T|\leq1$ and
$\omega^{-1}+\sigma\leq r(Y)-r_0\leq2\omega^{-1}+\sigma$,
on which $\psi'=1$ and $r(Y)\asymp\sqrt k$.

The derivatives of $r$ are $\nabla r(y)=y/r(y)$ and
$\nabla^2r(y)=\Id_k/r(y)-yy^\top/r(y)^3\succeq0$.
The chain rule gives
\begin{equation}
\label{eq:joint-shell-Hessian}
\begin{aligned}
    \nabla^2U_\sigma(x,y)
    ={}&\psi''(r(y)-r_0+\sigma x)
        \begin{pmatrix}\sigma\\y/r(y)\end{pmatrix}
        \begin{pmatrix}\sigma\\y/r(y)\end{pmatrix}^{\!\top}\\
    &+\psi'(r(y)-r_0+\sigma x)\diag(0,\nabla^2r(y)).
\end{aligned}
\end{equation}
Both terms are positive semidefinite. Hereafter, the arguments of
$\psi'$ and $\psi''$ inside expectations are $r(Y)-r_0+\sigma T$.
Taking the trace of the $y$-block of \eqref{eq:joint-shell-Hessian} yields
\[
    B_\sigma=\frac1k\E\left[
        \psi''\frac{\norm Y^2}{r(Y)^2}
        +\psi'\left(\frac{k}{r(Y)}-\frac{\norm Y^2}{r(Y)^3}\right)
        \right].
\]
Since $r(Y)\geq\sqrt k$ and $\omega\lesssim\sqrt k$,
\[
    B_\sigma\lesssim\frac{A_\sigma}{k}
           +\frac{p_{\mathrm{tail}}}{\sqrt k}
         \lesssim\frac{p_{\mathrm{tail}}}{\sqrt k}.
\]
Restricting the second term to the preceding event on which $\psi'=1$
and $r(Y)\asymp\sqrt k$ gives the reverse bound. In summary,
\begin{equation*}
    A_\sigma\asymp\omega p_{\mathrm{tail}},\qquad
    B_\sigma\asymp p_{\mathrm{tail}}/\sqrt k,\qquad
    A_\sigma/B_\sigma\asymp h
\end{equation*}
uniformly for $\omega\sigma\leq1$.
Since $\omega^2/h\asymp\sqrt{\ell/k}$, both a sufficiently small and
a sufficiently large fixed multiple of $h^{-1}$ for $\sigma^2$ lie
in this range when $\varepsilon_0$ is small enough. At these choices,
$\sigma^2 A_\sigma-2(1-1/(4h))B_\sigma$ has opposite signs.
Continuity gives a solution of \eqref{eq:joint-shell-tuning} with
$\sigma^2\asymp h^{-1}$.

On the support of $\psi''$, we have
$(r(Y)-r_0)^2\leq2\omega^{-2}+2\sigma^2T^2$.
The same density bound used for $A_\sigma$, now with the Gaussian
second moment, gives $\E[\psi''T^2]\lesssim A_\sigma$. Together with
$\norm Y^2/r(Y)^3\leq k^{-1/2}$, this yields
\begin{equation}
\label{eq:joint-shell-moments}
    \E[\psi''\,(r(Y)-r_0)^2] \lesssim A_\sigma(\omega^{-2}+\sigma^2),\qquad
    \E\left[\psi'\frac{\norm Y^2}{r(Y)^3}\right]
        \lesssim p_{\mathrm{tail}}/\sqrt k.
\end{equation}

\emph{Curvature and affine conditioning.}
By \eqref{eq:joint-shell-potential} and \eqref{eq:joint-shell-Hessian},
$\nabla^2V_{k,\ell}\succeq\diag((4h)^{-1},\Id_k/2)$, with equality
where $r(y)-r_0+\sigma x\leq-\omega^{-1}$.
This gives $\alpha_\star=(4h)^{-1}$. Since $\psi''\lesssim\omega$,
$\norm{\nabla^2r(y)}_{\op}\leq k^{-1/2}$ and $\sigma^2\asymp h^{-1}$,
we have $\beta_\star\lesssim\omega/B_\sigma$. At $x=0$ and
$\norm y^2=k+h$, the rank-one term in \eqref{eq:joint-shell-Hessian}
has norm comparable to $\omega$, giving the reverse bound. Hence
\begin{equation}
\label{eq:joint-shell-condition}
    \alpha_\star =(4h)^{-1},\qquad
    \beta_\star\asymp\frac{\omega}{B_\sigma}
          \asymp\frac{h}{p_{\mathrm{tail}}},\qquad
    \kappa_\star \asymp\frac{h^2}{p_{\mathrm{tail}}}
          \asymp k\ell^{3/2}e^\ell.
\end{equation}
To estimate $\kappa_{\mathrm{aff}}$, write
$H_0=\diag((4h)^{-1},\Id_k/2)$ for the Hessian in the inactive region.
Since $4h\sigma^2+2\norm y^2/r(y)^2\lesssim1$, weighted
Cauchy--Schwarz gives, for $w=(w_1,w_y)$,
\[
    \left(\sigma w_1+\frac{y^\top w_y}{r(y)}\right)^2
    \leq\left(4h\sigma^2+2\frac{\norm y^2}{r(y)^2}\right)
            w^\top H_0 w\lesssim w^\top H_0w.
\]
Also, $\diag(0,\nabla^2r(y))\preceq2k^{-1/2}H_0$.
Together with \eqref{eq:joint-shell-Hessian}, these inequalities give
\[
    w^\top H_0w\leq w^\top\nabla^2V_{k,\ell}(x,y)w
      \lesssim\frac{h}{p_{\mathrm{tail}}}w^\top H_0w.
\]
Taking $P=H_0^{-1}$ yields $\kappa_{\mathrm{aff}}\lesssim h/p_{\mathrm{tail}}$.
Combining this with $\beta_\star\leq\kappa_{\mathrm{aff}}$ from
\eqref{eq:local-global-spectral-comparison} and
\eqref{eq:joint-shell-condition}, we obtain
$$\kappa_{\mathrm{aff}}\asymp\beta_\star
    \asymp\frac{h}{p_{\mathrm{tail}}}.$$

\emph{Extreme Rayleigh quotients.}
For $(u,X_k)$ in \eqref{eq:joint-shell-directions},
$\norm{X_k}_{\Frob}^2=1$ and $\norm u^2\asymp\sigma^{-2}\asymp h$.
The shell-normal component is
\begin{equation*}
    \begin{pmatrix}\sigma\\Y/r(Y)\end{pmatrix}^{\!\top}
      (2u+X_k(T,Y))
    =\frac{r(Y)^2-k}{\sqrt k\,r(Y)}
       -\frac{r_0^2-k}{\sqrt k\,r_0}.
\end{equation*}
The absolute value of the right-hand side is at most
$2|r(Y)-r_0|/\sqrt k$, since the derivative of
$(v^2-k)/(\sqrt k\,v)$ is bounded by $2/\sqrt k$ for $v\geq\sqrt k$.
Substituting \eqref{eq:joint-shell-Hessian} into
\eqref{eq:local-quadratic-form-mechanism}, we obtain
\begin{align*}
    Q_\star(u,X_k)
     =\frac{\norm u^2}{4h}+\frac38 +\frac1{8B_\sigma}\E\left[\psi''
        \left(\frac{r(Y)^2-k}{\sqrt k\,r(Y)}
              -\frac{r_0^2-k}{\sqrt k\,r_0}\right)^2\right]
        +\frac1{8B_\sigma}\E\left[\psi'\frac{\norm Y^2}{r(Y)^3}\right].
\end{align*}
By \eqref{eq:joint-shell-moments}, the rank-one contribution is at most
a constant times
\[
    \frac{A_\sigma}{kB_\sigma}(\omega^{-2}+\sigma^2)
       \lesssim h^{-1}+k^{-1}.
\]
All remaining terms are bounded uniformly, so $Q_\star(u,X_k)\lesssim1$.
Since $\norm{(u,X_k)}_\star^2\asymp h$, the Rayleigh principle and
$\gamma_\star\geq\alpha_\star$ give
\begin{equation}
\label{eq:joint-shell-gap}
    \gamma_\star^{-1}\asymp h\asymp\sqrt{k\ell},\qquad
    \frac{Q_\star(u,X_k)}{\norm{(u,X_k)}_\star^2}\asymp h^{-1}.
\end{equation}

For the covariance-only direction $(0,X_k)$, restrict the rank-one
contribution to $|T|\leq1$ and $|r(Y)-r_0+\sigma T|\leq1/(2\omega)$.
On this event, $\psi''\gtrsim\omega$ and
$\norm Y^4/(kr(Y)^2)\asymp1$. By \eqref{eq:joint-shell-density},
its probability is comparable to $p_{\mathrm{tail}}$. Thus
\[
    \E\left[\psi''\frac{\norm Y^4}{kr(Y)^2}\right]
       \gtrsim\omega p_{\mathrm{tail}}\asymp A_\sigma.
\]
For the reverse bound, use
$\norm Y^4/(kr(Y)^2)\leq r(Y)^2/k$ and
$r(Y)^2\leq2r_0^2+2(r(Y)-r_0)^2$ in
\eqref{eq:joint-shell-moments}. As $r_0^2\asymp k$ and
$\omega^{-2}+\sigma^2\lesssim1$, the expectation is also
$\lesssim A_\sigma$. The other contributions to $Q_\star(0,X_k)$
are of order one, and $\norm{(0,X_k)}_\star^2=1/2$. Consequently,
\begin{equation}
\label{eq:joint-covariance-quotient}
    \frac{Q_\star(0,X_k)}{\norm{(0,X_k)}_\star^2}
        \asymp\frac{A_\sigma}{B_\sigma}\asymp h,
    \qquad \Lambda_\star\gtrsim h.
\end{equation}

\emph{Proof of (i).}
Fix $\delta\in(0,1)$ and write $L_K=\log(eK)$.
For $d$ between a sufficiently large multiple of $L_K$ (depending
on $\delta$) and $K^{1-\delta}$, take $k=d-1$ and
$\ell=(\delta/4)\log K$. Then $1\leq\ell\leq\varepsilon_0 k$ for large $K$.
By \eqref{eq:joint-shell-condition},
\[
    \kappa_\star\asymp k\ell^{3/2}e^\ell
       \lesssim_\delta K^{1-3\delta/4}(\log K)^{3/2}\leq K.
\]
Since $h\asymp_\delta\sqrt{dL_K}$,
\eqref{eq:joint-shell-gap}--\eqref{eq:joint-covariance-quotient}
and Theorem~\ref{thm:local-linearized-generator} yield
\[
    \gamma_\star^{-1}\asymp_\delta\Lambda_\star
       \asymp_\delta L_K+\sqrt{dL_K}.
\]
For smaller $d$, we adapt the one-dimensional bump construction
of \citet[Theorem~5.7 and Appendix~E.6]{chen2023sampling}.
Set $b=\sqrt{\log K}$ and define $v$ through
\[
    v''(t)=b^{-2}+
       \frac{(1-b^{-2})\varphi(b(t-b))}{\E[\varphi(b(T-b))]}.
\]
Choose the integration constant in $v'$ so that $\E[v'(T)]=0$.
Since $\E[v''(T)]=1$, the optimal Gaussian is standard normal.
Changing variables in the denominator gives
$\E[\varphi(b(T-b))]\asymp b^{-1}e^{-b^2/2}$, hence
\[
    \kappa_\star\asymp b^3 e^{b^2/2}
          \asymp(\log K)^{3/2}\sqrt K\leq K
\]
for sufficiently large $K$. For the coupled mean--variance perturbation,
\[
    Q_\star(-b/2,1)=\frac14\E[(T-b)^2v''(T)]+\frac14\lesssim1,
    \qquad \norm{(-b/2,1)}_\star^2=\frac{b^2}{4}+\frac12,
\]
where the bound uses the support $|T-b|\leq b^{-1}$ of the bump
and the baseline $b^{-2}$. For the variance-only perturbation,
\[
    \frac{Q_\star(0,1)}{\norm{(0,1)}_\star^2}
       =\frac{1+\E[T^2v''(T)]}{2}\asymp b^2.
\]
Adding $d-1$ independent standard Gaussian coordinates preserves
these Rayleigh quotients and the curvature ratio. Since
$d\lesssim_\delta L_K$, Theorem~\ref{thm:local-linearized-generator} gives
\[
    \gamma_\star^{-1}\asymp_\delta\Lambda_\star
    \asymp_\delta L_K
    \asymp_\delta L_K+\sqrt{dL_K}.
\]

In both dimension ranges, the estimates on $\kappa_\star$ give
$\log(e\kappa_\star)\asymp_\delta L_K$.
Alternatively, choosing $\ell$ so that
$k\ell^{3/2}e^\ell=k^{1/(1-\delta)}$ gives
$\ell\asymp_\delta\log k$ and
$d=k+1\asymp_\delta\kappa_\star^{1-\delta}$.
For this family, the preceding spectral estimates yield
\[
    \gamma_\star^{-1}\asymp_\delta\Lambda_\star
    \asymp_\delta L_\star+\sqrt{dL_\star},
    \qquad L_\star=\log(e\kappa_\star).
\]

\emph{Proof of (ii).}
Take $\ell=1$ and $k=\lfloor cK\rfloor$ for a sufficiently small
numerical constant $c>0$. By \eqref{eq:joint-shell-condition},
$p_{\mathrm{tail}}\asymp1$, $h\asymp\sqrt K$,
$\kappa_\star\asymp K$ with $\kappa_\star\leq K$, and
$\beta_\star\asymp\kappa_{\mathrm{aff}}\asymp\sqrt K$.
Equations~\eqref{eq:joint-shell-gap}--\eqref{eq:joint-covariance-quotient}
and $\Lambda_\star\leq\beta_\star$ give
\[
    \gamma_\star^{-1}\asymp\Lambda_\star\asymp\beta_\star
    \asymp\sqrt{\kappa_\star},\qquad
    \kappa_\star\asymp\kappa_{\mathrm{aff}}^2\asymp K.
\]
Adding independent standard Gaussian coordinates embeds this example
in every $d\geq c_{\mathrm{dim}}K$ for a suitable numerical constant
$c_{\mathrm{dim}}$. To see that the extreme eigenvalues are unchanged,
write a tangent covariance matrix in blocks
$X=\left(\begin{smallmatrix}X_{11}&X_{12}\\X_{12}^\top&X_{22}\end{smallmatrix}\right)$
corresponding to the original and added coordinates, and $u=(u_1,u_2)$.
By independence and $\E[\nabla^2V_{k,\ell}]=\Id$, the quadratic form
for the extended potential equals
\[
    Q_\star(u_1,X_{11})+\norm{u_2}^2
       +\tfrac12\norm{X_{22}}_{\Frob}^2+\norm{X_{12}}_{\Frob}^2,
\]
where the first term is that of the original potential. The metric
has the same splitting, so the extension only adds unit eigenvalues.
Extending the reference $H_0^{-1}$ by the identity gives
$\kappa_{\mathrm{aff}}\lesssim\sqrt K$, while
$\kappa_{\mathrm{aff}}\geq\beta_\star\asymp\sqrt K$.
\end{proof}

The spectral sharpness also gives sharpness of the local objective
decay rate. Let $\xi$ be a unit eigenvector of $\mathcal L_\star$
associated with $\gamma_\star$, and initialize the flow at
$a_0=a_\star+\epsilon\xi$. For each fixed $t\geq0$,
differentiability of the flow with respect to its initial condition gives
\[
    a_t-a_\star=\epsilon e^{-\gamma_\star t}\xi+o(\epsilon).
\]
By the second-order expansion of $\mathcal E$ at $a_\star$,
\[
    \lim_{\epsilon\downarrow0}
    \frac{\Delta(a_t)}{\Delta(a_0)}
    =e^{-2\gamma_\star t}.
\]
Hence no uniform local exponential decay estimate can have an
exponent larger than $2\gamma_\star$, even on arbitrarily small
energy sublevels.

\begin{proof}[Proof of Corollary~\ref{cor:local-fixed-step-sharp}]
The constructions above give $\gamma_\star\asymp\tau^{-1}$,
$\Lambda_\star\asymp\tau$, and a covariance-only Rayleigh quotient
of order $\tau$. For the Riemannian update, the spectral radius of
$J_{\mathrm R,\Delta t}=\Id-\Delta t\mathcal L_\star$ is
$\max\{|1-\Delta t\gamma_\star|,|1-\Delta t\Lambda_\star|\}$.
Its minimum is attained at $\Delta t=2/(\Lambda_\star+\gamma_\star)$,
with deficit
\[
    \frac{2\gamma_\star}{\Lambda_\star+\gamma_\star}\asymp\tau^{-2}.
\]
For the Bregman update, the covariance-only quotient gives
$\lambda_{\max}(\mathcal L_{\star,\Delta t}^{\mathrm{KL}})
\gtrsim\tau/(1+\Delta t)$. Stability requires
$\Delta t\lambda_{\max}(\mathcal L_{\star,\Delta t}^{\mathrm{KL}})<2$,
so $\Delta t/(1+\Delta t)\lesssim\tau^{-1}$ and hence
$\Delta t\lesssim\tau^{-1}$ for sufficiently large $\tau$.
Since $\gamma_{\mathrm{KL},\Delta t}\leq\gamma_\star$ by the Rayleigh
principle, every stable step satisfies
\[
    1-\operatorname{spr}(J_{\mathrm{KL},\Delta t})
        \leq\Delta t\gamma_{\mathrm{KL},\Delta t}\lesssim\tau^{-2}.
\]
Conversely, taking $\Delta t=\Lambda_\star^{-1}$ and using
\eqref{eq:local-KL-spectral-comparison} gives
\[
    1-\operatorname{spr}(J_{\mathrm{KL},\Delta t})
       \geq\frac{\gamma_\star}{\Lambda_\star+1}\asymp\tau^{-2}.
\]
Self-adjointness in the respective metrics gives the iteration count
$\Theta(\tau^2\log(1/\varepsilon))$ in the worst initial direction.
For the nonlinear maps, differentiability gives, for each fixed $n$,
\[
    \Phi_{s,\Delta t}^{\,n}(a_\star+\epsilon\xi)-a_\star
        =\epsilon J_{s,\Delta t}^{\,n}\xi+o(\epsilon),
        \qquad\epsilon\downarrow0,
\]
ruling out a better uniform local contraction factor at the same
fixed step.
\end{proof}

\bibliographystyle{abbrvnat}
\bibliography{refs}

\end{document}